\pdfoutput=1
\documentclass[11pt]{amsart}
\usepackage[margin=1.05in]{geometry}
\usepackage{amsmath,amssymb,amsthm,mathtools}
\usepackage[shortlabels]{enumitem}
\usepackage{booktabs,tabularx}
\usepackage{dirtytalk}
\usepackage{float}
\usepackage[colorlinks=true,linkcolor=blue!55!black,citecolor=green!45!black,urlcolor=magenta!65!black,pdftitle={Exotic torsion-free hyperbolic groups from a new model of random groups I: Kaplansky's conjectures, non-soficity and non-residual finiteness}]{hyperref}
\usepackage[expansion=false]{microtype}
\usepackage{placeins}
\DeclareTextSymbolDefault{\textsection}{OMS}% section sign from cmsy (Type 1)
\usepackage{graphicx}
\usepackage{xcolor}

\numberwithin{equation}{section}
\newtheorem{theorem}{Theorem}[section]
\newtheorem{lemma}[theorem]{Lemma}
\newtheorem{proposition}[theorem]{Proposition}
\newtheorem{corollary}[theorem]{Corollary}
\newtheorem*{theoremA}{Theorem A}
\newtheorem*{theoremB}{Theorem B}
\newtheorem*{theoremC}{Theorem C}
\theoremstyle{definition}
\newtheorem{definition}[theorem]{Definition}
\newtheorem{example}[theorem]{Example}
\newtheorem{remark}[theorem]{Remark}
\newtheorem{question}[theorem]{Question}

\setlist{itemsep=2pt,topsep=4pt}
\newcommand{\inv}[1]{\overline{#1}}
\newcommand{\Z}{\mathbb{Z}}
\newcommand{\R}{\mathbb{R}}
\newcommand{\F}{\mathbb{F}}
\newcommand{\one}{\mathbf{1}}
\newcommand{\cP}{\mathcal{P}}
\newcommand{\cA}{\mathcal{A}}
\newcommand{\cC}{\mathcal{C}}
\newcommand{\cD}{\mathcal{D}}
\newcommand{\cR}{\mathcal{R}}
\newcommand{\cU}{\mathcal{U}}
\newcommand{\chain}{\mathsf{c}}
\newcommand{\dmin}{d_{\min}}
\newcommand{\dmax}{d_{\max}}
\newcommand{\pmin}{p_{\min}}
\newcommand{\wmin}{w_{\min}}
\newcommand{\norm}[1]{\lVert #1\rVert}
\newcommand{\Dnorm}{\norm{D}}
\newcommand{\bd}{\partial}
\newcommand{\tP}{\mathbb{P}}
\DeclareMathOperator{\rk}{rk}
\DeclareMathOperator{\Bij}{Bij}
\DeclareMathOperator{\girth}{girth}
\DeclareMathOperator{\dist}{dist}
\DeclareMathOperator{\supp}{supp}
\DeclareMathOperator{\St}{St}
\DeclareMathOperator{\Lk}{Lk}
\newcommand{\Arcs}{\mathord{\operatorname{Arcs}}}
\newcommand{\Stars}{\mathord{\operatorname{Stars}}}
\DeclareMathOperator{\sh}{sh}
\DeclareMathOperator{\Int}{int}
\DeclareMathOperator{\free}{free}
\DeclareMathOperator{\mult}{mult}
\DeclareMathOperator{\len}{len}
\DeclareMathOperator{\area}{area}
\DeclareMathOperator{\per}{per}
\newcommand{\eu}{\mathrm{e}}
\newcommand{\Mod}{\mathcal{M}}      % the labeled configuration model
\newcommand{\bnu}{\boldsymbol{\nu}}  % a sequence (\nu_n) of measures on the configurations
\newcommand{\Hcond}{\mathcal{H}}    % the condition of Theorem A on the parameters
\newcommand{\HcondB}{\mathcal{H}'}  % the condition of Theorem B on the parameters
\makeatletter\newcommand{\tagsright}{\tagsleft@false}\makeatother

\title[Exotic torsion-free hyperbolic groups I]{Exotic torsion-free hyperbolic groups from a new model of random groups I: Kaplansky's conjectures, non-soficity and non-residual finiteness}
\author{Winston Lee}
\address{Department of Mathematical Sciences, Stevens Institute of Technology, Hoboken, NJ 07030}
\email{wlee10@stevens.edu}
\author{Alexei Miasnikov}
\address{Department of Mathematical Sciences, Stevens Institute of Technology, Hoboken, NJ 07030}
\email{amiasnik@stevens.edu}
\date{December 1, 2026}

\newcommand{\pla}{\textup{(\hyperref[par:piecelength]{piece length assumptions})}}
\begin{document}

\begin{abstract}
We show how to generate, with probability tending to $1$, torsion-free hyperbolic groups whose group algebras over fields of positive characteristic have zero divisors or are not directly finite, and which, in the second case, are neither sofic nor residually finite. They come from a new model of random groups defined by graphs, the \emph{labeled configuration model}, generalizing that of the OpenAI zero-divisor papers. We prove that under some mild conditions, with overwhelming probability, the group is torsion-free and non-elementary hyperbolic with a finite two-dimensional classifying space. We extend and apply this criterion to four constructions from the literature, which gives the groups above in every positive characteristic.
\end{abstract}

\maketitle
\tableofcontents

\section{Introduction}\label{sec:intro}

The Kaplansky conjectures for group rings are some of the most famous longstanding problems in algebra~\cite{open-problems}. Recall that the \textit{group ring} $K[G]$ is the set of all formal linear combinations of elements of a group $G$ with coefficients in a given field $K$. The conjectures include the following (assume that $G$ is torsion-free):
\begin{enumerate}[label=(\arabic*),ref=(\arabic*)]
    \item\label{conj:1} The \textit{unit conjecture}: $K[G]$ contains no nontrivial units, i.e., $ab=1$ implies that $a$ and $b$ are both \say{obvious} units (scalar multiples of elements $g\in G$).
    \item\label{conj:2} The \textit{zero divisor conjecture}: $K[G]$ contains no zero divisors, i.e., $ab=0$ implies that $a=0$ or $b=0$.
    \item\label{conj:3} The \textit{idempotent conjecture}: $K[G]$ contains no nontrivial idempotents, i.e., $a^2=a$ implies that $a=0$ or $a=1$.
\end{enumerate}
The fourth conjecture is stated for every group $G$; torsion-freeness is not assumed:
\begin{enumerate}[label=(\arabic*),ref=(\arabic*),resume]
    \item\label{conj:4} The \textit{direct finiteness conjecture}: $K[G]$ is \textit{directly finite}, i.e., $ab=1$ implies that $ba=1$.
\end{enumerate}
Conjectures~\ref{conj:1} and~\ref{conj:2} are due to Higman~\cite[p.~77]{higman-1940} (see also~\cite[p.~112]{San81}); Kaplansky posed~\ref{conj:2} in~\cite[Problem~6]{Kap57} and~\ref{conj:1} alongside it in~\cite{Kap70}. Conjecture~\ref{conj:4} is due to Kaplansky~\cite[p.~122]{Kap69}, and~\ref{conj:3} is commonly attributed to him.

The conjectures imply each other in order, $\ref{conj:1}\implies\ref{conj:2}\implies\ref{conj:3}\implies\ref{conj:4}$, for each individual group ring $K[G]$. The implication $\ref{conj:1}\implies\ref{conj:2}$ uses Connell's theorem~\cite{Con63} that $K[G]$ is prime when $G$ is torsion-free (see also~\cite[Lemma~13.1.2]{Pas85}). The implication $\ref{conj:2}\implies\ref{conj:3}$ is trivial: if $K[G]$ has no zero divisors and $a^2=a$, then $a(a-1)=0$, so $a=0$ or $a=1$. For $\ref{conj:3}\implies\ref{conj:4}$, if $ab=1$, then $(ba)^2=b(ab)a=ba$, so $ba$ is an idempotent, and $ba\ne0$ since $a(ba)b=1$; hence $ba=1$.

It cannot be overstated how many people have worked hard on these conjectures. We will attempt to briefly recount some history, though by no means is this close to comprehensive. Kaplansky himself proved \ref{conj:4} in characteristic zero in~\cite[p.~122]{Kap69}, and \ref{conj:4} was shown to hold over every field for sofic groups by Elek and Szab\'o~\cite[Corollary~4.7]{ES04}. Conjecture~\ref{conj:4} is also known for some groups that are not known to be sofic, such as groups with a finitely generated residually finite normal subgroup and a sofic quotient~\cite{Ber15}, and Higman's group and Deligne's group~\cite[Theorem~1.6 and Corollary~1.8]{FGSP26} (for Deligne's group, see already~\cite[\S4.1]{Ber15}). Conjecture~\ref{conj:2} was proved for elementary amenable groups in~\cite[Theorem~1.4]{KLM88} and over $\mathbb C$ for groups satisfying the Atiyah conjecture (see~\cite{Lin93} and~\cite[Lemma~10.39]{Lue02}). Conjecture~\ref{conj:3} over $\mathbb C$ was shown to follow from the Baum--Connes conjecture~\cite[\S6.3]{Val02} or the Farrell--Jones conjecture~\cite[Theorem~1.12]{BLR08}. The Baum--Connes conjecture holds for hyperbolic groups~\cite{MY02,Laf02} and amenable groups~\cite{HK01}, and the Farrell--Jones conjecture holds for hyperbolic and CAT(0) groups~\cite{BL12} and lattices in virtually connected Lie groups~\cite{KLR16}; hence \ref{conj:3} over $\mathbb C$ holds in all of these classes of groups.

One combinatorial and group-theoretic property that arose from the study of these conjectures is the \textit{unique product property}. A group $G$ satisfies the unique product property (UP) if for all nonempty finite subsets $A,B\subset G$, there exist $a\in A$ and $b\in B$ such that $ab$ has a unique representation in $A\cdot B=\{a\cdot b: a\in A,b\in B\}$. Clearly, any $G$ with the unique product property has no zero divisors over any field (any candidate supports $A,B$ of the zero divisors will have some $ab$ with unique representation, so $ab$ cannot cancel with anything in the product). Strojnowski proved in~\cite{Str80} that the unique product property actually implies the unit conjecture; hence much of the effort towards disproving the conjectures began with producing presentations of non-UP groups.

Rips and Segev produced the first known examples of torsion-free non-UP groups using small cancellation techniques in~\cite{RS87}, and their construction was generalized and shown to be hyperbolic by Steenbock via graphical small cancellation theory in~\cite{Ste15}. In a different direction, Promislow gave an example of a torsion-free virtually abelian non-UP group (henceforth referred to as \textit{Promislow's group} $P$) in~\cite{Pro88}.

Of course, in addition to searching for non-UP groups, efforts were made to directly search for torsion-free groups with nontrivial units and zero divisors. One can very easily assemble group presentations whose generators form the supports of two factors and whose relations force the cancellation required for these factors to be units or zero divisors over fields of positive characteristic (these are the \textit{universal unit/zero divisor groups}), but proving these groups are torsion-free and give nontrivial units/zero divisors is known to be hard (in fact, by the Adian--Rabin theorem~\cite{Adi55,Rab58}, torsion-freeness of finitely presented groups is undecidable in general). We mention the work of Mineyev here~\cite{Min24}, where a \say{taiko} structure was proposed to give sufficient combinatorial conditions for these groups to be torsion-free CAT(0) groups. Although Shin later proved in~\cite{Shi26} that Mineyev's conditions cannot be satisfied, Mineyev's complexes end up appearing later on in this paper (see Remark~\ref{rem:mineyev})!

The conjectures all remained open in positive characteristic until 2021, when Gardam found a counterexample to the unit conjecture~\ref{conj:1} supported in Promislow's group $P$ using a SAT solver~\cite{gardam-2021}. Murray extended Gardam's counterexample to fields of odd characteristic~\cite{Mur21}, and Gardam used the same support to give a counterexample to \ref{conj:1} over~$\mathbb C$~\cite{Gar24}. Since $P$ is virtually abelian, its group rings over fields have no zero divisors~\cite[Theorem~2]{Cli80} (see also~\cite[Theorem~1.4]{KLM88}); hence Gardam's approach could not be directly extended to disprove \ref{conj:2}. However, as Gardam himself stated, his unit counterexample \say{at least removes one psychological impediment} to disproving \ref{conj:2}~\cite[\S2]{gardam-2021}.

On October 6th, 2026, OpenAI released proposed solutions to 372 longstanding open math problems~\cite{openai-2026}, including counterexamples to the zero divisor conjecture~\ref{conj:2}~\cite{OAI1} and the direct finiteness conjecture~\ref{conj:4}~\cite{OAI2} in characteristic 2. Ivanov extended the zero divisor counterexample to all odd characteristics in~\cite{Iva26}, and the direct finiteness counterexample was extended to all odd characteristics in~\cite{BLMM26}. One of the goals of the present paper is to provide a proof unifying all four of these results.

(Additionally, the idempotent conjecture~\ref{conj:3} was claimed to be proven in characteristic 0 for all torsion-free groups by OpenAI~\cite{OAI5}, but the present paper will not cover this result.)

In a broader sense, the goal of the present paper is to show how to generate, with probability tending to~$1$, exotic hyperbolic groups: torsion-free hyperbolic groups whose group algebras over fields of positive characteristic are counterexamples to Kaplansky's conjectures, because they have zero divisors or because they are not directly finite, and which, in the second case, are neither sofic nor residually finite. We obtain these groups from a new model, the \emph{labeled configuration model} $\Mod(\boldsymbol\pi,c)$ of random groups defined by graphs, with parameters $\boldsymbol\pi$ and~$c$. This model is quite general; it covers, as particular cases, the random constructions of~\cite{OAI1} and~\cite{BLMM26b} and, when the non-uniform measures of \hyperlink{thmB}{Theorem~B} and the bounded perturbations of Section~\ref{sec:examples} are allowed, those of~\cite{Iva26,OAI2,BLMM26}. A group of the model is defined by a finite graph $\Gamma_\Phi$ whose edges are labeled by the generators. The \emph{links} of the vertices, that is, the sets of labels of the edges leaving them, are prescribed in advance, in proportions given by the parameter~$\boldsymbol\pi$. The edges are then drawn at random, by a \emph{configuration}~$\Phi$ chosen uniformly among those for which $\Gamma_\Phi$ has girth at least $\lfloor c\log n\rfloor$, where $n$ is the number of vertices. The group $G_\Phi$ is generated by the labels, subject to the relations that the labels of all closed paths in $\Gamma_\Phi$ are trivial. We explain the name of the model: $\Gamma_\Phi$ is a random graph of the configuration model of Bollob\'as~\cite{Bol80}, with half-edges labeled by the generators and their inverses, conditioned on its girth. We define a condition $\Hcond$ on $\boldsymbol\pi$ and~$c$ under which, with overwhelming probability as $n\to\infty$, the group $G_\Phi$ is torsion-free and non-elementary hyperbolic and has a finite aspherical two-dimensional complex $X_\Phi$ as a classifying space (\hyperlink{thmA}{Theorem~A}), and we extend this result to a more general model $\Mod(\boldsymbol\pi,c,\bnu)$, in which the configuration is drawn from a non-uniform measure~$\bnu$ (\hyperlink{thmB}{Theorem~B}). The link distributions of the four constructions from the literature~\cite{OAI1,Iva26,OAI2,BLMM26} satisfy the hypotheses of $\Hcond$ on~$\boldsymbol\pi$. Combined with the cancellation arguments of those papers, this gives hyperbolic groups with the exotic properties above in every positive characteristic (\hyperlink{thmC}{Theorem~C}).

\subsection{The labeled configuration model}\label{ss:intro-model}
Fix a finite set $S$ of $m\ge2$ generators, put $T\coloneqq S\sqcup S^{-1}$, and let $a\mapsto\inv a$ be the involution of $T$ exchanging $s$ and $s^{-1}$. A \emph{link} is a subset of~$T$, and a \emph{link distribution} is a probability measure $\pi$ on the set of links that takes only rational values. For $a\in T$ let $p_a$ be the $\pi$-probability that a link contains~$a$, and for $a\ne b$ let $p_{a,b}$ be the $\pi$-probability that it contains both $a$ and~$b$. Call $\pi$ \emph{balanced} if $p_a=p_{\inv a}$ for all~$a$, and say that $\pi$ \emph{uses every letter} if $p_a>0$ for all~$a$ (Definition~\ref{def:outlabel}).

The parameters of the model are an integer $N\ge1$, balanced link distributions $\pi_1,\dots,\pi_N$ that use every letter, positive rationals $\chi_1,\dots,\chi_N$ with $\chi_1+\dots+\chi_N=1$, and a real number $c>0$. We write $\boldsymbol\pi\coloneqq(\pi_i,\chi_i)_{i\le N}$, and for $N=1$ we identify $\boldsymbol\pi$ with $\pi\coloneqq\pi_1$. An integer $n\ge1$ is \emph{admissible} if all the numbers $\chi_in\pi_i(\tau)$, $i\le N$, $\tau\subseteq T$, are integers. For each admissible~$n$ the model is defined in four steps; the details are in Definitions~\ref{def:graph} and~\ref{def:group} and in Section~\ref{ss:girth}.
\begin{enumerate}[(i)]
\item \emph{Links.} The vertex set $V_n\coloneqq\{1,\dots,n\}$ is partitioned into \emph{parts} $V^{(1)},\dots,V^{(N)}$ with $|V^{(i)}|=\chi_in$, and each vertex $x$ is assigned a link $\tau_n(x)$, in such a way that exactly $\chi_in\pi_i(\tau)$ vertices of $V^{(i)}$ are assigned the link~$\tau$, for all $i$ and~$\tau$. This \emph{link assignment} $\tau_n$ is fixed; it is not random. For $a\in T$ let $V_a$ be the set of vertices whose link contains~$a$, and put $V_a^{(i)}\coloneqq V_a\cap V^{(i)}$. Then $|V_a^{(i)}|=\chi_in\,p_a(\pi_i)$, where $p_a(\pi_i)$ is $p_a$ for the link distribution~$\pi_i$; so $|V_s^{(i)}|=|V_{s^{-1}}^{(i)}|$ for all $s\in S$ and all~$i$, by balance.
\item \emph{Configurations.} A \emph{configuration} is a family $\Phi=(\phi_s)_{s\in S}$ of bijections $\phi_s\colon V_s\to V_{s^{-1}}$ such that $\phi_s(V_s^{(i)})=V_{s^{-1}}^{(i)}$ for all $s$ and~$i$. Let $\Omega_n$ be the set of configurations and $\tP$ the uniform probability measure on~$\Omega_n$; under~$\tP$, the restrictions of the bijections $\phi_s$ to the parts are independent and uniform.
\item \emph{The graph, the group and the complex.} For $\Phi\in\Omega_n$, the graph $\Gamma_\Phi$ has vertex set $V_n$ and, for each $s\in S$ and each $x\in V_s$, an edge from $x$ to $\phi_s(x)$, labeled $s$ in this direction and $s^{-1}$ in the opposite one. Hence the labels of the oriented edges leaving a vertex~$x$, the \emph{outlabels} of~$x$, are the letters of $\tau_n(x)$, and each of them is borne by exactly one edge (Section~\ref{ss:graph}); in this sense $\tau_n(x)$ is the link of $x$ in~$\Gamma_\Phi$, for every~$\Phi$. The group of the configuration is
\[
G_\Phi\coloneqq\langle S\mid\ell(\gamma):\gamma\text{ a closed path in }\Gamma_\Phi\rangle,
\]
where $\ell(\gamma)$ is the label of~$\gamma$. It is the group defined by the labeled graph $\Gamma_\Phi$ in the sense of Rips and Segev~\cite{RS87} and Gromov~\cite{Gro03}. The \emph{cone complex} $X_\Phi$ is the rose $R_S$, with one edge for each $s\in S$, together with a cone on each component of~$\Gamma_\Phi$, attached along the label map $\Gamma_\Phi\to R_S$; its fundamental group is $G_\Phi$ (Proposition~\ref{prop:cone}(b)).
\item \emph{Girth conditioning.} Put $L\coloneqq\lfloor c\log n\rfloor$. The girth of a graph is the least length of a cycle in it, loops and pairs of parallel edges being cycles of length $1$ and~$2$. The random configuration $\Phi$ is uniform among the configurations for which $\Gamma_\Phi$ has girth at least~$L$; that is, its distribution $\mu_n$ is $\tP$ conditioned on $\girth(\Gamma_\Phi)\ge L$. Such configurations exist for all large admissible~$n$ when $\boldsymbol\pi$ and~$c$ satisfy the condition $\Hcond$ defined below (Lemma~\ref{lem:girth-exists}).
\end{enumerate}
We call this the \emph{labeled configuration model} of random groups defined by graphs, with parameters $\boldsymbol\pi$ and~$c$, and denote it by $\Mod(\boldsymbol\pi,c)$. Its random group on $n$ vertices is $G_\Phi$, where $\Phi$ is a random element of $\Omega_n$ with distribution~$\mu_n$. An event holds \emph{with overwhelming probability} (w.o.p.) if its $\mu_n$-probability tends to~$1$ as $n\to\infty$ through admissible values.

The probability space $(\Omega_n,\tP)$ of step~(ii) is the configuration model of Bollob\'as~\cite{Bol80}, with the half-edges at a vertex $x$ labeled by the letters of $\tau_n(x)$ and, within each part, the half-edges labeled $s$ matched uniformly to those labeled~$s^{-1}$. In Gromov's graphical model of random groups~\cite{Gro03}, a given graph is labeled at random; here, conversely, the labels at each vertex are given and the graph is random. The girth conditioning of step~(iv) mimics the absence of short relations in Gromov's density model; it is the conditioning of~\cite{OAI1,OAI2}. This is the model underlying the constructions of zero divisors over $\F_2$~\cite{OAI1} and over every prime field of odd characteristic~\cite{Iva26}, and of group algebras that are not directly finite over $\F_2$~\cite{OAI2} and over every prime field of odd characteristic~\cite{BLMM26}. Those constructions use particular link distributions. Here we allow arbitrary link distributions and impose no bipartition or parity constraints.

The model has a more general form, in which the configuration is not drawn uniformly. Let $\bnu=(\nu_n)$ be a sequence of probability measures, $\nu_n$ on $\Omega_n$ for each admissible~$n$, and let $\nu_n^c$ be $\nu_n$ conditioned on $\girth(\Gamma_\Phi)\ge L$, when this event has positive $\nu_n$-probability. The labeled configuration model $\Mod(\boldsymbol\pi,c,\bnu)$ is defined as $\Mod(\boldsymbol\pi,c)$, with $\nu_n^c$ in place of $\mu_n$ in step~(iv): its random group on $n$ vertices is $G_\Phi$, where $\Phi$ has the distribution~$\nu_n^c$, and an event holds w.o.p.\ if its $\nu_n^c$-probability tends to~$1$ as $n\to\infty$ through admissible values. For the uniform measures $\nu_n=\tP$ it is the model $\Mod(\boldsymbol\pi,c)$.

\subsection{Main results}\label{ss:intro-results}
The condition $\Hcond$ is stated in terms of two matrices attached to a balanced link distribution $\pi$ that uses every letter (Definition~\ref{def:turn}). The \emph{turn matrix} is $W_\pi=(w_\pi(a,b))_{a,b\in T}$, where
\[
w_\pi(a,b)\coloneqq\frac{p_{\inv a,b}}{p_{\inv a}}\quad(b\ne\inv a),\qquad w_\pi(a,\inv a)\coloneqq0.
\]
Thus, for $b\ne\inv a$, $w_\pi(a,b)$ is the $\pi$-proportion of links containing $b$ among those containing~$\inv a$. If a path in $\Gamma_\Phi$ reaches a vertex by reading~$a$, then $\inv a$ is an outlabel of this vertex, and $w_\pi(a,b)$ is the chance that the path can continue by reading~$b$. The \emph{collision matrix} is the entrywise square $M_\pi\coloneqq W_\pi\circ W_\pi$, the matrix with entries $w_\pi(a,b)^2$. We consider the following hypotheses on a link distribution~$\pi$, where $\rho$ denotes the spectral radius:
\begin{enumerate}[label=\textup{(H\arabic*)},leftmargin=*]
\item \emph{Balance:} $p_a=p_{\inv a}>0$ for every $a\in T$, that is, $\pi$ is balanced and uses every letter;
\item \emph{Minimum degree:} every link in $\supp\pi$ has at least $3$ letters;
\item \emph{Collision condition:} $\rho(M_\pi)<1$.
\end{enumerate}
We say that $\boldsymbol\pi$ satisfies one of these hypotheses if each $\pi_i$ does. Section~\ref{sec:criterion} states \hyperlink{H3}{(H3)} in the equivalent form $\rho(J(\hat A_\pi\circ\hat A_\pi))<1$, where $\hat A_\pi$ is the normalized adjacency matrix of the incidence graph of~$\pi$ and $J$ is the permutation matrix of the involution (Definition~\ref{def:incidence} and Lemma~\ref{lem:identities}(1)).

The condition $\Hcond$ also bounds the parameter~$c$. For $\boldsymbol\pi$ satisfying \hyperlink{H1}{(H1)} and \hyperlink{H2}{(H2)}, put $\pmin\coloneqq\min_{i,a}\chi_ip_a(\pi_i)$, let $\dmax$ be the largest number of letters of a link in $\bigcup_i\supp\pi_i$, and put
\[
c_*(\boldsymbol\pi)\coloneqq\min\Bigl\{\frac1{\log(2|T|/\pmin)},\ \frac1{2\log\dmax}\Bigr\}.
\]
This constant takes the place of the constant in~\cite[(2.5)]{OAI1}. We say that the parameters $\boldsymbol\pi$ and~$c$ \emph{satisfy the condition~$\Hcond$} if
\[
\boldsymbol\pi\ \text{satisfies \textup{\hyperlink{H1}{(H1)}\nobreakdash--\hyperlink{H3}{(H3)}}}\qquad\text{and}\qquad 0<c<c_*(\boldsymbol\pi).
\]

Let $\cR_\Phi$ be the set of labels of the fundamental cycles of $\Gamma_\Phi$ with respect to spanning trees of its components, so that $G_\Phi=\langle S\mid\cR_\Phi\rangle$ (Proposition~\ref{prop:cone}(b)); the elements of $\cR_\Phi\cup\cR_\Phi^{-1}$ are the \emph{relators} of this presentation. Our first result is the following criterion. It is proved in Sections~\ref{sec:estimates}--\ref{sec:proofs}.

\begin{theoremA}[Hyperbolicity, asphericity and root separation]
If the parameters $\boldsymbol\pi$ and~$c$ in the model $\Mod(\boldsymbol\pi,c)$ satisfy~$\Hcond$, then there is $\varepsilon_1=\varepsilon_1(\boldsymbol\pi,c)>0$ such that, w.o.p.\ as $n\to\infty$, the random group $G_\Phi$ of the model has the following properties:
\begin{enumerate}[(1)]
\item every word $v$ over $T$ with $v=1$ in $G_\Phi$ is a product in the free group $F(S)$ of at most $|v|/\varepsilon_1$ conjugates of relators; in particular $G_\Phi$ is hyperbolic;
\item no nonempty cyclically reduced word of length at most $\varepsilon_1\lfloor c\log n\rfloor$ is trivial in $G_\Phi$; in particular $G_\Phi\ne1$;
\item $X_\Phi$ is aspherical, hence a finite two-dimensional $K(G_\Phi,1)$, and $G_\Phi$ is torsion-free and non-elementary hyperbolic.
\end{enumerate}
Moreover, if for each admissible $n$ a vertex $x_0\in V_n$, the \emph{root}, is fixed in advance, independently of~$\Phi$, then w.o.p.\ as $n\to\infty$:
\begin{enumerate}[(1)]
\setcounter{enumi}{3}
\item the label of every path in $\Gamma_\Phi$ from $x_0$ to a different vertex is nontrivial in $G_\Phi$.
\end{enumerate}
The same holds, with the same $\varepsilon_1$, if $\lfloor c\log n\rfloor$ is replaced by integers $L_n$ with $c\log n-C_0\le L_n\le c\log n$ for a constant $C_0\ge0$, both in the definition of $\mu_n$ and in~\textup{(2)}.
\end{theoremA}

For $\pi$ uniform on the $k$-element subsets of $T$, $3\le k\le2m$, every entry $w_\pi(a,b)$ with $b\ne\inv a$ equals $(k-1)/(2m-1)$ by symmetry, so $M_\pi$ has constant row sums $(k-1)^2/(2m-1)$, and \hyperlink{H3}{(H3)} reads $(k-1)^2<2m-1$. For $N=1$, \hyperlink{thmA}{Theorem~A} is also Theorem~1 of~\cite{BLMM26b}, whose Sections~9 and~10 extend it to finitely many parts and apply it to the zero-divisor construction of~\cite{OAI1}.

Our second result extends \hyperlink{thmA}{Theorem~A} to the models $\Mod(\boldsymbol\pi,c,\bnu)$. Some of the constructions need it because they forbid certain matchings: for instance, the measure on bipartite configurations used in~\cite{Iva26} never matches two vertices in the same half of a part. The condition on~$\bnu$ bounds the probability that given edges occur together by a product of weights. A \emph{prescription} is a triple $(x,s,y)$ with $s\in S$, $x\in V_s$ and $y\in V_{s^{-1}}$; it \emph{holds} in $\Phi\in\Omega_n$ if $\phi_s(x)=y$, so that the edges of $\Gamma_\Phi$ correspond bijectively to the prescriptions that hold (Definition~\ref{def:prescription}). A \emph{prescription kernel} $\kappa=(\kappa_n)$ assigns, for each admissible~$n$, to each prescription $(x,s,y)$ a weight $\kappa_n(x,s,y)\ge0$, which vanishes unless $x$ and $y$ lie in the same part. For $x,y\in V_n$ and $a\in T$, let $\kappa_n(x,a,y)$ be the weight of the prescription that holds exactly when $\Gamma_\Phi$ has an edge from $x$ to $y$ with label~$a$, namely $(x,a,y)$ if $a\in S$ and $(y,\inv a,x)$ if $a\in S^{-1}$, provided that $x\in V_a$ and $y\in V_{\inv a}$; otherwise put $\kappa_n(x,a,y)\coloneqq0$. The kernel has \emph{constant} $p_0>0$ if, for all large~$n$ (Definition~\ref{def:kernel}):
\begin{enumerate}[label=\textbf{(R\arabic*)},leftmargin=*]
\item $\kappa_n(x,a,y)\le1/(p_0n)$ for all $x,y\in V_n$ and $a\in T$;
\item $\sum_{y\in V_b}\kappa_n(x,a,y)\le\eta_n\,w_{i(x)}(a,b)$ for all $x\in V_n$ and all $a,b\in T$ with $b\ne\inv a$, for a constant $\eta_n\ge1$ depending only on~$n$.
\end{enumerate}
Here $\eta_n\to1$ as $n\to\infty$, $i(x)$ is the index of the part containing~$x$, and $w_i\coloneqq w_{\pi_i}$.

We say that the parameters $\boldsymbol\pi$, $c$ and~$\bnu$ \emph{satisfy the condition~$\HcondB$} if $\boldsymbol\pi$ satisfies \textup{\hyperlink{H1}{(H1)}\nobreakdash--\hyperlink{H3}{(H3)}}, $\nu_n(\girth(\Gamma_\Phi)\ge L)>0$ for all large admissible~$n$, and there is a prescription kernel $\kappa=(\kappa_n)$ with a constant $p_0>0$ such that:
\begin{enumerate}[label=\textbf{(M\arabic*)},leftmargin=*]
\item for all large $n$, any $q$ distinct prescriptions with $L\le q\le p_0n$ hold simultaneously with $\nu_n^c$-probability at most $(p_0n)^{-q}$;
\item for every $C'>0$ and all large $n$, any $q\le C'L$ distinct prescriptions $e_1,\dots,e_q$ hold simultaneously with $\nu_n^c$-probability at most $\eu^{\theta_n(C')L}\kappa_n(e_1)\cdots\kappa_n(e_q)$, for a constant $\theta_n(C')\ge0$ depending only on $n$ and~$C'$, with $\theta_n(C')\to0$ as $n\to\infty$.
\end{enumerate}

\begin{theoremB}[Non-uniform measures]
If the parameters $\boldsymbol\pi$, $c$ and~$\bnu$ in the model $\Mod(\boldsymbol\pi,c,\bnu)$ satisfy~$\HcondB$, then there is $\varepsilon_1>0$, depending only on $\boldsymbol\pi$, $c$ and the constant $p_0$ of~$\HcondB$, such that, w.o.p.\ as $n\to\infty$, the random group $G_\Phi$ of the model has properties \textup{(1)--(3)} of \hyperlink{thmA}{Theorem~A}. Moreover, if for each admissible $n$ a vertex $x_0\in V_n$, the \emph{root}, is fixed in advance, independently of~$\Phi$, then w.o.p.\ as $n\to\infty$ property~\textup{(4)} of \hyperlink{thmA}{Theorem~A} holds. The same holds, with the same $\varepsilon_1$, if $\lfloor c\log n\rfloor$ is replaced by integers $L_n$ with $c\log n-C_0\le L_n\le c\log n$ for a constant $C_0\ge0$, in the definition of $\nu_n^c$, in~$\HcondB$ and in~\textup{(2)}.
\end{theoremB}

\hyperlink{thmB}{Theorem~B} is proved in Section~\ref{sec:general}. It contains \hyperlink{thmA}{Theorem~A}: if $\boldsymbol\pi$ and~$c$ satisfy~$\Hcond$, then $\boldsymbol\pi$, $c$ and the uniform measures $\nu_n=\tP$ satisfy~$\HcondB$, with the kernel that gives a prescription $(x,s,y)$ with $x$ and $y$ in one part $V^{(i)}$ the weight $1/|V_s^{(i)}|$ (Proposition~\ref{prop:blocks}). The condition $\HcondB$ also holds for the uniform measures $\nu_n$ on the \emph{bipartite} configurations (Example~\ref{ex:bipartite}), when $c$ is below an explicit constant (Proposition~\ref{prop:blocks}). There some of the parts are split into two halves that carry the same numbers of vertices with each link, and every bijection $\phi_s$ maps the vertices of each half of such a part to vertices of the other half; the measure $\nu_n^c$ is then the uniform measure on the bipartite configurations of girth at least~$L$, which is the measure used in~\cite[\S4]{Iva26}.

Our third result applies these theorems to four constructions from the literature, which Section~\ref{sec:examples} expresses in terms of the model. Each of them is attached to a prime~$p$ and has $N=2$ parts, $A$ and~$B$. The letters are the points of the projective plane over a finite field $\F_q$, where $q$ is a power of~$p$, together with some extra letters, and a link is a line of the plane together with some or none of the extra letters. The extra letters are distributed so that the links of a vertex of $A$ and of a vertex of $B$ always have $1$ modulo~$p$ letters in common; recall that two lines of the plane meet in $1$ or in $q+1$ points. The cancellation arguments of the four papers rest on these congruences and on the separation of a root, which is part~(4) of \hyperlink{thmA}{Theorem~A}. The four link distributions satisfy \hyperlink{H1}{(H1)}--\hyperlink{H3}{(H3)}, and the random configurations of the four constructions are covered by our results as follows.
\begin{enumerate}[(a)]
\item The zero-divisor construction of~\cite{OAI1}, where $p=2$, is the model $\Mod(\boldsymbol\pi,c)$ with two parts of equal sizes, the link distributions of Example~\ref{ex:openai} and $c=\frac1{100}$, which satisfy~$\Hcond$, except that $L$ is replaced by integers $L_n$ with $c\log n-2\le L_n\le c\log n$, which \hyperlink{thmA}{Theorem~A} allows (Example~\ref{ex:openai-group}).
\item The zero-divisor construction of~\cite{Iva26}, where $p$ is odd, is the model $\Mod(\boldsymbol\pi,c,\bnu)$ for the uniform measures~$\bnu$ on the bipartite configurations, with the part $A$ bipartite. For $c$ below an explicit constant its parameters satisfy~$\HcondB$, except that $\lfloor c\log n\rfloor$ is replaced by integers $L_n$, which \hyperlink{thmB}{Theorem~B} allows (Example~\ref{ex:ivanov}).
\item The constructions of~\cite{OAI2}, where $p=2$, and of~\cite{BLMM26}, where $p$ is odd, give group algebras that are not directly finite. In them a root carries an exceptional link, and the numbers of vertices with given links differ from those of the model by bounded amounts. Such \emph{bounded perturbations} of the model (Definition~\ref{def:perturb}) are covered by Proposition~\ref{prop:perturb}, which follows from the proof of \hyperlink{thmB}{Theorem~B}, when the constant of the girth conditioning is below an explicit bound (Examples~\ref{ex:oai2} and~\ref{ex:blmm}).
\end{enumerate}

\begin{theoremC}[Exotic hyperbolic groups]
Let $p$ be a prime.
\begin{enumerate}[(1)]
\item \textup{(Zero divisors.)} Let $\Phi$ be the random configuration of the construction of~\textup{\cite{OAI1}} if $p=2$, and of the construction of~\textup{\cite{Iva26}} if $p$ is odd. Then, with probability tending to~$1$ as $n\to\infty$, the group $G_\Phi$ is torsion-free and non-elementary hyperbolic, the complex $X_\Phi$ is a finite two-dimensional $K(G_\Phi,1)$, and the group algebra $\F_p[G_\Phi]$ has zero divisors.
\item \textup{(Direct finiteness.)} Let $\Phi$ be the random configuration of the construction of~\textup{\cite{OAI2}} if $p=2$, and of the construction of~\textup{\cite{BLMM26}} if $p$ is odd. Then, with probability tending to~$1$ as $n\to\infty$, the group $G_\Phi$ is torsion-free and non-elementary hyperbolic, the complex $X_\Phi$ is a finite two-dimensional $K(G_\Phi,1)$, the group algebra of $G_\Phi$ over every field of characteristic~$p$ is not directly finite, and $G_\Phi$ is neither sofic nor residually finite.
\end{enumerate}
\end{theoremC}

Part~(1) is proved in Examples~\ref{ex:openai-group} and~\ref{ex:ivanov}, and part~(2) in Corollary~\ref{cor:allp} and Examples~\ref{ex:oai2} and~\ref{ex:blmm}. In part~(2) the group algebra $\F_p[G_\Phi]$ contains elements $\alpha$, $\beta$ and $\gamma$ with $\alpha\beta=1$, $\alpha\gamma=0$ and $\gamma\ne0$ (Proposition~\ref{prop:certificate}). Hence $\beta\alpha\ne1$, and $\alpha$ is a zero divisor. The group is then not sofic, since group algebras of sofic groups over fields are directly finite~\cite[Corollary~4.7]{ES04}, and not residually finite, since residually finite groups are sofic~\cite[\S4.G]{Gro99}. So the groups of part~(2) have all the properties named in the title.

The link distributions and the cancellation arguments of \hyperlink{thmC}{Theorem~C} are those of~\cite{OAI1,Iva26,OAI2,BLMM26}; the hyperbolicity of the groups follows from \hyperlink{thmA}{Theorem~A}, \hyperlink{thmB}{Theorem~B} and Proposition~\ref{prop:perturb}. The generic groups $G_p$ of our paper~\cite{BLMM26}, that is, those obtained with probability tending to~$1$ in its construction, are torsion-free and hyperbolic, and for every odd prime~$p$ the group algebra $\F_p[G_p]$ is not directly finite; hence they are also not sofic (see Example~\ref{ex:blmm} in Section~\ref{sec:examples}). After~\cite{BLMM26}, Mghirbi and Douglas proved in~\cite{MD26} that OpenAI's characteristic-two groups~\cite{OAI1,OAI2}, including the zero-divisor groups, are hyperbolic with probability $1-o(1)$. They also proved, with a construction of their own for odd~$p$, that for every prime~$p$ there is a torsion-free hyperbolic group with a finite two-dimensional classifying space whose group algebra over $\F_p$ is not directly finite. Using different methods, Sandhu and Thom also constructed non-sofic torsion-free hyperbolic groups in~\cite{ST26}. Other groups with some of these properties are known. The first non-sofic group was constructed in~\cite{OAI3}, and the first torsion-free hyperbolic group that is not residually finite in~\cite{OAI4}. Jaikin-Zapirain~\cite[Theorem~1.1]{JZ26} constructed, for every prime~$p$, a hyperbolic group $G_p$ such that $\F_p[G_p]$ is not directly finite.

Section~\ref{sec:examples} also gives exotic groups directly from the links, with no cancellation argument: for explicit link distributions on three and on nine generators, w.o.p.\ as $n\to\infty$, the random group of the model is torsion-free and non-elementary hyperbolic and does not have the unique product property (Examples~\ref{ex:upp} and~\ref{ex:rs}), or is not left-orderable (Example~\ref{ex:lo}).

\subsection{Organization of the paper}\label{ss:intro-organization}
Section~\ref{sec:model} defines the model and, in Section~\ref{sec:criterion}, recalls the hypotheses and \hyperlink{thmA}{Theorem~A}. Section~\ref{sec:estimates} proves the estimates for the random graph: a switching bound, the existence of large girth, and expansion. Section~\ref{sec:diagrams} introduces a triangulated presentation, whose group is the free product of $G_\Phi$ and a free group, and decomposes van Kampen diagrams over it into stars, which correspond to closed, cyclically non-backtracking paths in the graph or, for the star of a root face, to a non-backtracking path starting at the root. Section~\ref{sec:local}, the probabilistic core and the only place where \hyperlink{H3}{(H3)} is used, proves a local isoperimetric inequality. Section~\ref{sec:global} globalizes this inequality by the local-global principle of Gromov, Papasoglu and Ollivier, and Section~\ref{sec:proofs} deduces \hyperlink{thmA}{Theorem~A}. Section~\ref{sec:general} proves \hyperlink{thmB}{Theorem~B} and shows that it applies to the uniform measure on bipartite configurations. Section~\ref{sec:examples} expresses the four constructions in terms of the model. It extends \hyperlink{thmA}{Theorem~A} to bounded perturbations of the link assignment, which two of them need, gives one criterion for the failure of direct finiteness in every positive characteristic, and proves \hyperlink{thmC}{Theorem~C}; its Sections~\ref{ss:up} and~\ref{ss:leftorder} contain the examples without the unique product property and without left orders. Section~\ref{sec:scope} lists open questions. Appendix~\ref{app:connected}, which is not needed for the proofs of Theorems~\hyperlink{thmA}{A}, \hyperlink{thmB}{B} and~\hyperlink{thmC}{C}, describes the model further: it shows that the parts are connected w.o.p.\ as $n\to\infty$ when their link distributions are indecomposable.

\section{The random model}\label{sec:model}

This section defines the random model we will work with for the rest of the paper, the \emph{labeled configuration model} of random groups defined by graphs. The idea is to construct a directed graph $\Gamma_\Phi$ labeled by a set $T=S\sqcup S^{-1}$ with a fixed number of vertices $n$ and a fixed set of \textit{links}, i.e., sets of outlabels. We randomly \say{match} the links together to form a \textit{configuration} $\Phi$, and let the resulting graph be $\Gamma_\Phi$ (see Figure~\ref{fig:config}). The group $G_\Phi$ is taken to be the group generated by $S$ with relations given by closed paths in $\Gamma_\Phi$. We provide the full details on the construction below.

\subsection{Alphabet, words and graphs}\label{ss:words}

Fix a finite set $S$ with $m\coloneqq |S|\ge2$, put $T\coloneqq S\sqcup S^{-1}$, and let $a\mapsto\inv a$ be the involution of $T$ exchanging $s$ and $s^{-1}$. A word $a_1\cdots a_h$ over $T$ is \emph{reduced} if $a_{i+1}\ne\inv{a_i}$ for all $i<h$, and \emph{cyclically reduced} if moreover $h\ge1$ and $a_1\ne\inv{a_h}$. Let $F(S)$ be the free group on $S$ and $R_S$ the rose with one edge for each $s\in S$.

We consider graphs $\Gamma$ which are finite and may have loops and multiple edges. Each edge $e$ has two orientations, $e$ and $\inv e$. A \emph{$T$-labeled graph} assigns to each oriented edge a letter $\ell(e)\in T$ with $\ell(\inv e)=\inv{\ell(e)}$. A path $e_1\cdots e_h$ has length $h$ and label $\ell(e_1)\cdots\ell(e_h)$; it is \emph{non-backtracking} if $e_{i+1}\ne\inv{e_i}$ for all $i<h$, and a closed path is \emph{cyclically non-backtracking} if moreover $e_1\ne\inv{e_h}$. Loops and pairs of parallel edges are cycles of length $1$ and $2$, respectively. The \emph{girth} of $\Gamma$ is the shortest length of a cycle in $\Gamma$, and $\infty$ if $\Gamma$ is a forest. The \emph{cycle rank} of $\Gamma$ is $\rk\Gamma\coloneqq |E(\Gamma)|-|V(\Gamma)|+\#\{\text{components of }\Gamma\}$. The distance between two vertices $x$ and $y$ is the length of the shortest path connecting $x$ to $y$, and the distance between vertices of different components is $\infty$.

\emph{Links.} We also regard $\Gamma$ as a metric space, in which each edge is a copy of $[0,1]$ whose endpoints are attached to its end vertices (so a loop is a circle of length $1$). Let $\dist(y,y')$ be the length of a shortest path from $y$ to $y'$ in this space ($\infty$ if there is none); on vertices, this is the distance above. The \emph{link} of a vertex $x$ is the sphere of radius $\frac14$ about $x$,
\[
\Lk(x)\coloneqq \{y\in\Gamma:\dist(x,y)=\tfrac14\},
\]
as in Gromov's link condition~\cite[\S4.2.C]{Gro87}. A point $y\in\Lk(x)$ lies in the interior of an edge, at distance $\frac14$ from one of its ends at $x$, and determines the oriented edge $e_y$ leaving $x$ whose initial segment of length $\frac14$ ends at $y$. A loop at $x$ contains two points of $\Lk(x)$, one for each of its orientations. The map $y\mapsto e_y$ is a bijection from $\Lk(x)$ onto the set of oriented edges leaving $x$; when we treat $\Lk(x)$ as a set of edges, it is through this bijection. In particular $|\Lk(x)|=\deg x$, a loop counting twice, and if $\Gamma$ has no loops or multiple edges, sending $y$ to the terminal vertex of $e_y$ is a bijection from $\Lk(x)$ to the set of neighbors of $x$. The labels $\ell(e_y)$, $y\in\Lk(x)$, are the \emph{outlabels} of $x$. When they are pairwise distinct, as in $\Gamma_\Phi$ and its subgraphs, $y\mapsto\ell(e_y)$ is a bijection from $\Lk(x)$ onto the set of outlabels of $x$, and we identify $\Lk(x)$ with this subset of $T$.

\subsection{Link distributions, the incidence graph, and the turn matrix}

By Section~\ref{ss:words}, the link of a vertex of $\Gamma_\Phi$ is identified with the set of its outlabels, a subset of $T$. Accordingly, we also call any subset $\tau\subseteq T$ a \emph{link}. Links allow us to specify local properties of a graph and can be thought of as neighborhoods of vertices. \textit{Link distributions} allow us to prescribe what links can appear in our graph:

\begin{definition}[Link distributions]\label{def:outlabel}
A \emph{link distribution} is a discrete probability measure $\pi$ on the subsets of $T$ taking only rational values. Put $p_a\coloneqq \pi\{\tau:a\in\tau\}$ (the frequency of links containing $a$), and, for $a\ne b$, $p_{a,b}\coloneqq \pi\{\tau:a,b\in\tau\}$ (the frequency of links containing both $a$ and $b$). Let $\dmin$ and $\dmax$ be the least and largest $|\tau|$ with $\pi(\tau)>0$. Call $\pi$ \emph{balanced} if $p_a=p_{\inv a}$ for all $a$. Say that $\pi$ \emph{uses every letter} if $p_a>0$ for all $a$, and then put $\pmin\coloneqq \min_ap_a$.
\end{definition}

To get our desired hyperbolicity results, we need to specify the probabilities of certain word labels occurring in $\Gamma_\Phi$. We offer two perspectives on this: the incidence graph description of Definition~\ref{def:incidence} is favorable for the theoretical desire to work with an actual adjacency matrix; meanwhile, the turn matrix of Definition~\ref{def:turn} (the definition used in the OpenAI account of this model) is somewhat nicer for computations. The two matrices end up conjugate to each other (after a permutation) by Lemma~\ref{lem:identities}.

\begin{definition}[Incidence graph]\label{def:incidence}
The \emph{incidence graph} $L_\pi$ of a link distribution $\pi$ is the weighted graph with vertex set $T$ in which two distinct letters $a$ and $b$ are joined by an edge of weight $p_{a,b}$ if $p_{a,b}>0$, that is, if some link in $\supp\pi$ contains both. Its \emph{adjacency matrix} $A_\pi$ has the entries $A_\pi(a,b)\coloneqq p_{a,b}$ for $a\ne b$ and $A_\pi(a,a)\coloneqq0$. If $\pi$ uses every letter, give each vertex $a$ of $L_\pi$ the weight $p_a$; the \emph{normalized adjacency matrix} of $L_\pi$ is
\[
\hat A_\pi\coloneqq D_\pi^{-1/2}A_\pi D_\pi^{-1/2},\qquad D_\pi\coloneqq\operatorname{diag}(p_a)_{a\in T},
\]
so that $\hat A_\pi(a,b)=p_{a,b}/\sqrt{p_ap_b}$ for $a\ne b$ and $\hat A_\pi(a,a)=0$. (The normalization uses the vertex weights $p_a$, not the weighted degrees $\sum_bp_{a,b}$.) Let $J$ be the permutation matrix of the involution $a\mapsto\inv a$, so that $(JX)(a,b)=X(\inv a,b)$ for every $T\times T$ matrix $X$.
\end{definition}

The entrywise square $\hat A_\pi\circ\hat A_\pi$ has the entries $p_{a,b}^2/(p_ap_b)$, the product of the conditional probabilities that a link containing $a$ contains $b$ and that a link containing $b$ contains $a$.

\begin{definition}[Turn matrix, collision matrix, word weights]\label{def:turn}
Let $\pi$ be balanced and use every letter. The \emph{turn matrix} $W_\pi=(w_\pi(a,b))_{a,b\in T}$, whose entries are the \emph{turn probabilities} of~$\pi$, is
\[
w_\pi(a,b)\coloneqq \frac{p_{\inv a,b}}{p_{\inv a}}\quad(b\ne\inv a),\qquad w_\pi(a,\inv a)\coloneqq 0,
\]
and the \emph{collision matrix} is its entrywise (Hadamard) square $M_\pi\coloneqq W_\pi\circ W_\pi$, the matrix with entries $w_\pi(a,b)^2$. The \emph{weight} of a word $v=a_1\cdots a_h$ ($h\ge1$) is $P(v)\coloneqq \prod_{i=1}^{h-1}w_\pi(a_i,a_{i+1})$. Let $\wmin$ be the least positive entry of $W_\pi$. We write $w$ for $w_\pi$.
\end{definition}

If a path reaches a vertex $x$ by reading $a$, then $\inv a$ is an outlabel of $x$. Thus, for $b\ne\inv a$, $w(a,b)$ is the chance that the path can continue by reading $b$, and $P(v)$ is the chance that a non-backtracking path that has read $a_1$ can continue to read the whole word $v=a_1\cdots a_h$.

We now give some useful identities and inequalities for later.

\begin{lemma}[Identities]\label{lem:identities}
Let $\pi$ be balanced and use every letter.
\begin{enumerate}[(1)]
\item $w(a,b)=\sqrt{p_b/p_a}\,\hat A_\pi(\inv a,b)$ for all $a,b$; that is,
\[
W_\pi=D_\pi^{-1/2}J\hat A_\pi D_\pi^{1/2},\qquad M_\pi=D_\pi^{-1}J(\hat A_\pi\circ\hat A_\pi)D_\pi.
\]
In particular $\rho(M_\pi)=\rho(J(\hat A_\pi\circ\hat A_\pi))$, where $\rho$ denotes the spectral radius.
\item $\sum_{v\in T^h}P(v)^2=\one^{\mathsf T}M_\pi^{\,h-1}\one$ for $h\ge1$, where $\one$ is the all-ones vector;
\item $0\le w\le1$, $w(a,\inv a)=0$, and $p_a\,w(a,b)=p_b\,w(\inv b,\inv a)$ for all $a,b$.
\item $\sum_bw(a,b)=\mathbb E_\pi\bigl[\,|\tau|-1\bigm|\inv a\in\tau\,\bigr]\ge\dmin-1$.
\end{enumerate}
\end{lemma}

\begin{proof}
(1) If $b\ne\inv a$, then $\hat A_\pi(\inv a,b)=p_{\inv a,b}/\sqrt{p_ap_b}$, since $p_{\inv a}=p_a$ by balance, so $\sqrt{p_b/p_a}\,\hat A_\pi(\inv a,b)=p_{\inv a,b}/p_{\inv a}=w(a,b)$; if $b=\inv a$, both sides vanish. Since $(JX)(a,b)=X(\inv a,b)$, this is the identity for $W_\pi$, and squaring the entries gives the identity for $M_\pi$. Conjugate matrices have the same spectral radius.
(2) Expanding the matrix product, $\one^{\mathsf T}M_\pi^{\,h-1}\one=\sum_{a_1,\dots,a_h\in T}\prod_{j=1}^{h-1}w(a_j,a_{j+1})^2=\sum_{v\in T^h}P(v)^2$. (3) The bound $w\le1$ holds since $p_{\inv a,b}\le p_{\inv a}$. If $b\ne\inv a$, both sides of the identity equal $p_{\inv a,b}$ by balance; if $b=\inv a$, both vanish. (4) Since $w(a,\inv a)=0$ and a link $\tau\ni\inv a$ contains exactly $|\tau|-1$ letters $b\ne\inv a$,
\[
\sum_bw(a,b)=\frac1{p_{\inv a}}\sum_{b\ne\inv a}p_{\inv a,b}=\frac1{p_{\inv a}}\sum_{\tau\ni\inv a}\pi(\tau)\,(|\tau|-1)=\mathbb E_\pi\bigl[\,|\tau|-1\bigm|\inv a\in\tau\,\bigr],
\]
an average of the numbers $|\tau|-1$ with $\inv a\in\tau$ and $\pi(\tau)>0$, each at least $\dmin-1$. 
\end{proof}

\subsection{Configurations}\label{ss:graph}

The definitions given before will allow us to specify what links we want in our graph $\Gamma_\Phi$. Configurations tell us how we connect the links together to form the graph. Note that this is where all of the randomness of our model comes from: the links and their frequencies are known and fixed by us in all subsequent applications, but the way they are connected together is probabilistic. This is a variation of the known configuration model of Bollob\'as~\cite[proof of Theorem~1]{Bol80}, which was originally used to generate random undirected graphs with arbitrary degree sequences, in particular random regular graphs, by pairing the half-edges uniformly at random.

\begin{figure}[H]
\centering
\includegraphics{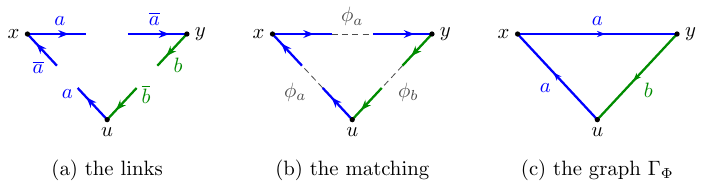}
\caption{A configuration on three vertices with $S=\{a,b\}$: (a)~the link assignment $\tau_3(x)=\{a,\inv a\}$, $\tau_3(y)=\{\inv a,b\}$, $\tau_3(u)=\{a,\inv b\}$, with a half-edge at each vertex for each letter of its link; (b)~the bijections $\phi_a\colon V_a=\{x,u\}\to V_{\inv a}=\{y,x\}$ and $\phi_b\colon V_b=\{y\}\to V_{\inv b}=\{u\}$, which match each half-edge labeled $s\in S$ with one labeled $\inv s$; (c)~the resulting graph $\Gamma_\Phi$.}\label{fig:config}
\end{figure}

\begin{definition}[Configurations]\label{def:config}
Let $\pi$ be a balanced link distribution that uses every letter. Call $n\ge1$ \emph{admissible} if all the numbers $n\pi(\tau)$, $\tau\subseteq T$, are integers. Put $V_n\coloneqq \{1,\dots,n\}$ and fix a \emph{link assignment}, that is, a map $\tau_n\colon V_n\to\{\text{subsets of }T\}$ such that $|\{x\in V_n:\tau_n(x)=\tau\}|=n\pi(\tau)$ for all $\tau$. For $a\in T$ let $V_a\coloneqq \{x\in V_n:a\in\tau_n(x)\}$; thus $|V_a|=np_a$, and $|V_s|=|V_{s^{-1}}|$ by balance. Define the \emph{configuration space} $\Omega_n$ as the set of families $\Phi=(\phi_s)_{s\in S}$ of bijections $\phi_s\colon V_s\to V_{s^{-1}}$, so that
\[
\Omega_n\cong\prod_{s\in S}\Bij\bigl(V_s,V_{s^{-1}}\bigr);
\]
its elements are the \emph{configurations}. For $\Phi\in\Omega_n$, the graph $\Gamma_\Phi$ has vertex set $V_n$ and an edge $(s,x)$ for each $s\in S$ and $x\in V_s$, joining $x$ to $\phi_s(x)$ and labeled $s$ in this direction (Figure~\ref{fig:config}).
\end{definition}

 Distinct edges with the same label have distinct origins and, since $\phi_s$ is injective, distinct termini. So, in the language of Stallings foldings, $\Gamma_\Phi$ is \emph{folded}~\cite[Definition~2.3]{KM02}; equivalently, its label map to $R_S$ is an immersion~\cite[\S3.1]{Sta83}.

 \begin{definition}[Prescriptions]\label{def:prescription}
A \emph{prescription} is a triple $(x,s,y)$ with $s\in S$, $x\in V_s$ and $y\in V_{s^{-1}}$; it \emph{holds} in $\Phi\in\Omega_n$ if $\phi_s(x)=y$.
\end{definition}

The edges of $\Gamma_\Phi$ correspond bijectively to the prescriptions that hold.

For later applications, it will be helpful to work with configurations that are forced to partition the vertex set into disjoint \textit{parts}. For example, the zero-divisor constructions in Section~\ref{sec:examples} use two parts, one for the support of each factor.

\begin{definition}[Configurations with multiple parts]\label{def:graph}
Let $N\ge1$, let $\pi_1,\dots,\pi_N$ be balanced link distributions that use every letter, and let $\chi_1,\dots,\chi_N$ be positive rationals with $\chi_1+\dots+\chi_N=1$; write $\boldsymbol\pi\coloneqq (\pi_i,\chi_i)_{i\le N}$. Call $n\ge1$ \emph{admissible} if all the numbers $\chi_in\pi_i(\tau)$, $i\le N$, $\tau\subseteq T$, are integers. Partition $V_n$ into \emph{parts} $V^{(1)},\dots,V^{(N)}$ with $|V^{(i)}|=\chi_in$, and fix a link assignment $\tau_n$ such that $|\{x\in V^{(i)}:\tau_n(x)=\tau\}|=\chi_in\pi_i(\tau)$ for all $i$ and $\tau$. With $V_a$ as in Definition~\ref{def:config}, let $V^{(i)}_a\coloneqq V_a\cap V^{(i)}$; thus $|V^{(i)}_a|=\chi_inp_a(\pi_i)$, where $p_a(\pi_i)$ is $p_a$ of $\pi_i$, and $|V^{(i)}_s|=|V^{(i)}_{s^{-1}}|$ by balance. For a vertex $x$ let $i(x)$ be the index of its part, and let $V_a(x)\coloneqq V^{(i(x))}_a$ be the set of vertices with outlabel $a$ in the part of $x$. Here the configuration space $\Omega_n$ is the set of families $\Phi=(\phi_s)_{s\in S}$ of bijections $\phi_s\colon V_s\to V_{s^{-1}}$ with $\phi_s(V^{(i)}_s)=V^{(i)}_{s^{-1}}$ for all $s$ and $i$, so that
\[
\Omega_n\cong\prod_{i=1}^N\prod_{s\in S}\Bij\bigl(V^{(i)}_s,V^{(i)}_{s^{-1}}\bigr),
\]
and the graph $\Gamma_\Phi$ is defined as in Definition~\ref{def:config}; it is the disjoint union of the subgraphs $\Gamma^{(i)}_\Phi$ spanned by the parts. For $N=1$ this is Definition~\ref{def:config}, and we identify $\boldsymbol\pi$ with $\pi\coloneqq\pi_1$.
\end{definition}

We define the probability space to be the finite set $\Omega_n$ with the uniform probability measure $\tP$, under which the restrictions of the bijections $\phi_s$ to the parts are independent and uniform. We take uniform distributions for now to make the subsequent proofs more readable, and note that the arguments work for certain classes of non-uniform probability measures on $\Omega_n$ (see Section~\ref{sec:general}).

\subsection{Groups defined by random configurations}

\begin{figure}[htbp]
\centering
\includegraphics{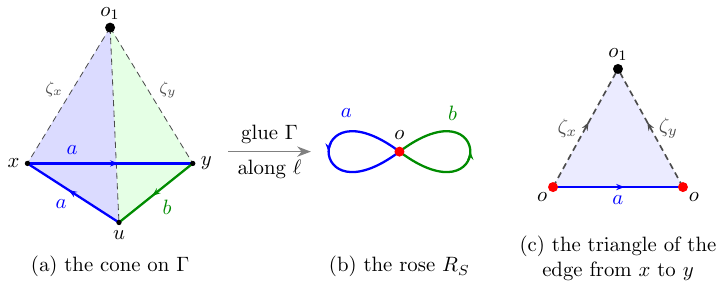}
\caption{The cone complex $X_\Phi$ (Definition~\ref{def:group}) for $S=\{a,b\}$ when $\Gamma_\Phi$ is a small connected graph $\Gamma$, so that $k=1$ and $\Gamma_1=\Gamma$. (a)~The cone on $\Gamma$, with cone point $o_1$; each edge of $\Gamma$ spans a triangle with $o_1$, and each vertex $x$ spans a cone edge $\zeta_x$. (b)~The rose $R_S$, with one vertex $o$ and one petal for each letter of $S$. (c)~In $X_\Phi$ the base $\Gamma$ of the cone is glued to $R_S$ by the label map $\ell$, so every vertex of $\Gamma$ becomes $o$ and every edge of $\Gamma$ becomes the petal of its label. The edge from $x$ to $y$ labeled $a$ gives the triangle shown, attached along the petal $a$, followed by $\zeta_y$ and by $\zeta_x$ backwards. Thus $X_\Phi$ has two vertices $o$ and $o_1$, the edges are the petals and the cone edges $\zeta_x,\zeta_y,\zeta_u$, and there is one triangle for each edge of $\Gamma$.}\label{fig:cone}
\end{figure}

\begin{definition}[The group and the cone complex]\label{def:group}
Let $G_\Phi\coloneqq \langle S\mid\ell(\gamma):\gamma\text{ a closed path in }\Gamma_\Phi\rangle$. Let $\Gamma_1,\dots,\Gamma_k$ be the components of $\Gamma_\Phi$. The \emph{cone complex} $X_\Phi$ is $R_S$ together with, for each $j\le k$, a cone on $\Gamma_j$ with cone point $o_j$, attached along the label map $\Gamma_j\to R_S$ (Figure~\ref{fig:cone}).
\end{definition}

The group $G_\Phi$ is the group defined by the labeled graph $\Gamma_\Phi$ in the sense of Rips and Segev~\cite{RS87}, Gromov~\cite{Gro03} and Gruber~\cite[Definition~1.1]{Gru15}.

The vertices of $X_\Phi$ are the vertex $o$ of $R_S$ and the cone points $o_1,\dots,o_k$; so $X_\Phi$ has exactly two vertices if $\Gamma_\Phi$ is connected. Its edges are the petals of $R_S$ and, for each $j$ and each vertex $x$ of $\Gamma_j$, a cone edge $\zeta_x$ from $o$ to $o_j$. For each edge of $\Gamma_\Phi$ from $x$ to $x'$ with label $a$, the complex $X_\Phi$ has a triangle attached along the petal $a$, followed by $\zeta_{x'}$ and by $\zeta_x$ backwards (Figure~\ref{fig:cone}). Choose a spanning tree and a base vertex in each $\Gamma_j$, and for each vertex $x$ of $\Gamma_j$ let $\eta_x$ be the tree path from the base vertex of $\Gamma_j$ to $x$. An edge $e$ outside these trees, oriented from $x$ to $x'$, has the \emph{fundamental cycle} $\gamma_e\coloneqq \eta_x\,e\,\inv{\eta_{x'}}$, where $\inv{\eta_{x'}}$ is the reverse of $\eta_{x'}$. Let $\cR_\Phi$ be the finite set of labels of fundamental cycles. By Proposition~\ref{prop:cone}(b), $\pi_1(X_\Phi)\cong G_\Phi=\langle S\mid \cR_\Phi\rangle$.

\begin{remark}[Mineyev's complexes]\label{rem:mineyev}
An orientable even product structure $\Pi$ of Mineyev~\cite[\S2]{Min24}, of the kind searched for by Garg and Mineyev~\cite{GM25}, gives a $T$-labeled graph $\Gamma=\Gamma_A\sqcup\Gamma_B$, formed by its horizontal graphs~\cite[\S2.4]{GM25} with the colors of $\Pi$ as letters; the structures satisfying the conditions $\mathsf T_1$--$\mathsf T_3$ of~\cite[\S2.9]{GM25} give graphs in which every vertex of $\Gamma_A$ shares exactly one outlabel with every vertex of $\Gamma_B$ and no two distinct vertices share two. Matching Mineyev's middle edges, his edges $a_x$ and $b_y$, and his triangles~\cite[\S3]{Min24} with the petals, the cone edges $\zeta_x^{-1}$ and $\zeta_y$, and the triangles of our cone complex $X_\Gamma$ of $\Gamma$ identifies his complex $Y_\Pi$ with $X_\Gamma$ with the cone points of the components of $\Gamma_A$ identified, and those of $\Gamma_B$, and his complex $\bar Y_\Pi$ with the presentation complex of the triangulated presentation of $\Gamma$ (Section~\ref{ss:triangular}). Hence his group $G_\Pi\cong\pi_1(Y_\Pi)$~\cite[Lemma~4]{Min24} is isomorphic to $G_\Gamma*F_{k_A+k_B-2}$, where $G_\Gamma\coloneqq\langle S\mid\ell(\gamma):\gamma\text{ a closed path in }\Gamma\rangle$ is the group defined by $\Gamma$, which is the fundamental group of $X_\Gamma$ as in Proposition~\ref{prop:cone}(b), and $k_A$ and $k_B$ are the numbers of components of $\Gamma_A$ and $\Gamma_B$; if both are connected, then $Y_\Pi=X_\Gamma$ and $G_\Pi\cong G_\Gamma$.
\end{remark} 

\subsection{Girth conditioning}\label{ss:girth}

We define a new probability measure on $\Omega_n$ that forces the girth to be large. This mimics the absence of short relations in Gromov's density model. This measure is the conditioning of~\cite{OAI1,OAI2}, with $c_*(\boldsymbol\pi)$ in place of the constant in~\cite[(2.5)]{OAI1}.

Put $\pmin\coloneqq \min_{i,a}\chi_ip_a(\pi_i)$ and $\dmax\coloneqq \max_i\dmax(\pi_i)$; for $N=1$ these are $\pmin$ and $\dmax$ of $\pi$ (Definition~\ref{def:outlabel}). If $\dmax\ge2$, put
\begin{equation}\label{eq:cstar}
c_*(\boldsymbol\pi)\coloneqq \min\Bigl\{\frac1{\log(2|T|/\pmin)},\ \frac1{2\log\dmax}\Bigr\}.
\end{equation}
Fix $c>0$, put $L=L_n\coloneqq \lfloor c\log n\rfloor$ and $\Omega_n^c\coloneqq \{\Phi\in\Omega_n:\girth(\Gamma_\Phi)\ge L\}$, and, when $\Omega_n^c\ne\emptyset$, let $\mu_n$ be the uniform probability measure on $\Omega_n^c$, that is, $\tP$ conditioned on $\girth(\Gamma_\Phi)\ge L$. Since $\girth(\Gamma_\Phi)=\min_i\girth(\Gamma^{(i)}_\Phi)$, the parts remain independent under $\mu_n$. If $\boldsymbol\pi$ satisfies \hyperlink{H1}{(H1)} and \hyperlink{H2}{(H2)} below and $0<c<c_*(\boldsymbol\pi)$, then $\Omega_n^c\ne\emptyset$ for all large admissible $n$ (Lemma~\ref{lem:girth-exists}). We call this the \emph{labeled configuration model} of random groups defined by graphs, with parameters $\boldsymbol\pi$ and~$c$, and denote it by $\Mod(\boldsymbol\pi,c)$. Its random group on $n$ vertices is $G_\Phi$, where $\Phi$ is a random element of $\Omega_n$ with distribution~$\mu_n$. An event holds \emph{with overwhelming probability} (w.o.p.) if its $\mu_n$-probability tends to $1$ as $n\to\infty$ through admissible values.

\begin{remark}\label{rem:Llimit}
Since $\eu^{L/c}\le n<\eu^{(L+1)/c}$, the number of vertices is exponential in $L$, and $n\to\infty$ if and only if $L\to\infty$. So all results stated w.o.p.\ as $n\to\infty$ can also be read as $L\to\infty$: the $\mu_n$-probability tends to $1$ as $L\to\infty$, uniformly over the admissible $n$ with $\lfloor c\log n\rfloor=L$.
\end{remark}

\subsection{The condition \texorpdfstring{$\Hcond$}{H} and Theorem A}\label{sec:criterion}

The hypotheses on $\pi$ are:
\begin{itemize}
\item[\hypertarget{H1}{\textbf{(H1)}}] \emph{Balance:} $\pi$ is balanced and uses every letter;
\item[\hypertarget{H2}{\textbf{(H2)}}] \emph{Minimum degree:} $\dmin\ge3$;
\item[\hypertarget{H3}{\textbf{(H3)}}] \emph{Collision condition:} $\rho(J(\hat A_\pi\circ\hat A_\pi))<1$, where $\rho$ denotes the spectral radius.
\end{itemize}
We say that $\boldsymbol\pi$ satisfies one of these hypotheses if each $\pi_i$ does, and that the parameters $\boldsymbol\pi$ and~$c$ of the model \emph{satisfy the condition~$\Hcond$} if $\boldsymbol\pi$ satisfies \textup{\hyperlink{H1}{(H1)}--\hyperlink{H3}{(H3)}} and $0<c<c_*(\boldsymbol\pi)$. Some comments on the hypotheses: balance is clearly necessary for $\Omega_n\ne\emptyset$. Using every letter removes redundant generators that do not appear in any relator. In \hyperlink{H3}{(H3)}, $\hat A_\pi$ is the normalized adjacency matrix of the incidence graph $L_\pi$ and $J$ is the permutation matrix of the involution (Definition~\ref{def:incidence}). By Lemma~\ref{lem:identities}(1), \hyperlink{H3}{(H3)} is equivalent to $\rho(M_\pi)<1$, the form in which the proofs use it and the examples verify it.

In this notation, \hyperlink{thmA}{Theorem~A} says that if $\boldsymbol\pi$ and~$c$ satisfy~$\Hcond$, then, w.o.p.\ as $n\to\infty$, the random group $G_\Phi$ of $\Mod(\boldsymbol\pi,c)$ satisfies a linear isoperimetric inequality with a constant independent of~$n$, has no nontrivial relation of length at most $\varepsilon_1\lfloor c\log n\rfloor$, and is torsion-free and non-elementary hyperbolic, with the finite two-dimensional $K(G_\Phi,1)$ complex $X_\Phi$; moreover, the label of every path in $\Gamma_\Phi$ from a root $x_0$ fixed in advance to a different vertex is nontrivial in $G_\Phi$. Sections~\ref{sec:estimates}--\ref{sec:proofs} prove it.

We give some further equivalent forms of \hyperlink{H3}{(H3)} which are used in the subsequent proofs.

\begin{lemma}[Forms of \hyperlink{H3}{(H3)}]\label{lem:H3forms}
For a nonnegative $T\times T$ matrix $M$ the following are equivalent:
\begin{enumerate}[(1)]
\item $\rho(M)<1$;
\item there are $\delta>0$ and $h_0$ with $\one^{\mathsf T}M^{h-1}\one\le \eu^{-2\delta h}$ for all $h\ge h_0$, where $\one\in\R^T$ is the all-ones vector;
\item there are $\phi\colon T\to(0,\infty)$ and $\rho_0<1$ with $M\phi\le\rho_0\phi$ entrywise.
\end{enumerate}
Since $M_\pi$ is conjugate to $J(\hat A_\pi\circ\hat A_\pi)$ \textup{(}Lemma~\ref{lem:identities}(1)\textup{)}, \hyperlink{H3}{(H3)} is equivalent to each of \textup{(1)--(3)} for $M=M_\pi$.
\end{lemma}

\begin{proof}
Let $\norm{\cdot}$ be the maximum row sum norm, so that $\one^{\mathsf T}M^k\one\le|T|\norm{M^k}$, and recall Gelfand's formula $\rho(M)=\lim_k\norm{M^k}^{1/k}$.

\textup{((1)$\implies$(2))} Choose $\rho_0$ with $\rho(M)<\rho_0<1$. By Gelfand's formula, $\norm{M^k}\le\rho_0^k$ for large $k$, so $\one^{\mathsf T}M^{h-1}\one\le|T|\rho_0^{h-1}\le\rho_0^{h/2}$ for large $h$, which is~(2) with $\delta\coloneqq -\frac14\log\rho_0$.

\textup{((2)$\implies$(3))} By~(2), the series $\phi\coloneqq \sum_{k\ge0}M^k\one$ converges, and $\phi\ge\one$. Then $M\phi=\phi-\one\le(1-1/\max \phi)\phi$ entrywise, since $\one\ge \phi/\max \phi$; this is~(3).

\textup{((3)$\implies$(1))} Since $0\le M\phi\le\rho_0\phi$, we have $\rho_0\ge0$. Since $M$ is nonnegative, iterating gives $M^k\phi\le\rho_0^k\phi$. So $\norm{M^k}\le\rho_0^k\max \phi/\min \phi$, and $\rho(M)\le\rho_0<1$ by Gelfand's formula.
\end{proof}

We note that the proof of \hyperlink{thmA}{Theorem~A} has striking similarities with Ollivier's proof~\cite{Oll04} of the classical result of Gromov that \say{almost all groups are hyperbolic} in the Gromov density model for density $d<\frac{1}{2}$. To give the reader a roadmap for this proof:
\begin{enumerate}
    \item Section~\ref{sec:diagrams} defines abstract van Kampen diagrams for $G_\Phi$ (or more accurately, a free extension of $G_\Phi$) and proves some bounds for diagrams of our specific groups.
    \item Section~\ref{sec:local} shows that diagrams of a bounded size w.o.p.\ satisfy a linear isoperimetric inequality. Much of the same machinery from~\cite[\S2.2]{Oll04} is used here, such as the constraint graph, but this proof requires \hyperlink{H3}{(H3)} (in particular, the squared decay form of Lemma~\ref{lem:H3forms}(2)) to help \say{kill} more diagrams by showing that the probabilities of certain pieces in the diagram decay exponentially.
    \item Section~\ref{sec:global} turns this linear isoperimetric inequality on bounded diagrams (w.o.p.) into a linear isoperimetric inequality on all diagrams (w.o.p.). The proof here actually uses a theorem straight out of Ollivier's paper: the local-global principle of Gromov~\cite[\S6.8]{Gro87}, in the combinatorial form of Papasoglu~\cite{Pap96} and Ollivier~\cite[App.~A, Proposition~42]{Oll04} (Theorem~\ref{thm:localglobal})!
    \item Section~\ref{sec:proofs} finishes the proof of \hyperlink{thmA}{Theorem~A}. As part of this proof, the linear isoperimetric inequality on all diagrams gives hyperbolicity and asphericity (which implies torsion-freeness).
\end{enumerate}

For the sake of exposition, we discuss the OpenAI link distribution for zero divisors in characteristic 2~\cite[\S2]{OAI1} and how it satisfies \textup{\hyperlink{H1}{(H1)}--\hyperlink{H3}{(H3)}} above. We save the details of the full proof of existence for a zero-divisor counterexample for Section~\ref{sec:examples}.

\begin{example}[The OpenAI zero-divisor link distributions]\label{ex:openai}
Let $q=128$ and $f=(q+1)/(q^2+q+1)$. In~\cite[\S2]{OAI1}, $T$ is the disjoint union of the set of the $q^2+q+1$ points of the projective plane over $\F_q$ and a set $E$ of three extra letters; each extra letter is paired by the involution with an ordinary point, and the other points are paired among themselves. The graphs $\Gamma_A$ and $\Gamma_B$ of~\cite[\S2]{OAI1} have link distributions $\pi_A$ and $\pi_B$: under $\pi_B$, a link is a uniformly chosen line together with, with probability $f$ independently of the line, all three letters of $E$; under $\pi_A$, it is a uniformly chosen line together with each of the three pairs of letters of $E$ with probability $f/2$, and with no extra letter otherwise. The distribution $\pi_B$ satisfies \hyperlink{H1}{(H1)} and \hyperlink{H2}{(H2)}, with $\dmin=q+1$. Its turn probability $w(a,b)$ equals $1/(q+1)$ if $\inv a$ and $b$ are both ordinary, $f$ if exactly one is extra, and $1$ if both are extra. Let $\phi(a)=5$ if $\inv a$ is extra and $\phi(a)=1$ otherwise. If $\inv a$ is ordinary, at most three of the $q^2+q=q(q+1)$ ordinary successors $b$ have $\phi(b)=5$, and the three extra successors have $\phi(b)=1$. If $\inv a$ is extra, then $\phi(a)=5$ and the two other extra successors contribute $2$. Hence
\[
(M_{\pi_B}\phi)(a)\le\frac q{q+1}+\frac{12}{(q+1)^2}+3f^2\quad\text{or}\quad(M_{\pi_B}\phi)(a)\le2+(q^2+q+13)f^2,
\]
respectively, and both are less than $\frac{149}{150}\phi(a)$; this is~\cite[Lemma~2.1]{OAI1}. So \hyperlink{H3}{(H3)} holds by Lemma~\ref{lem:H3forms}(3). For $\pi_A$, \hyperlink{H1}{(H1)} and \hyperlink{H2}{(H2)} hold for the same reasons, and the turn probabilities are the same except that the value $1$ becomes $\frac12$, so the same $\phi$ works. So \hyperlink{thmA}{Theorem~A} applies to $\pi_A$ and to $\pi_B$. The zero-divisor group of~\cite{OAI1}, which combines the two, is the case of two parts (Example~\ref{ex:openai-group}).
\end{example}

\FloatBarrier
\section{Estimates for the random graph}\label{sec:estimates}

This section proves the properties of the random graph $\Gamma_\Phi$ used later. We prove the existence of configurations of large girth (Lemma~\ref{lem:girth-exists}) via a switching method of McKay~\cite{McK81} (Lemma~\ref{lem:switch}). We then show a bound on the probability that a new prescription holds if we already know $k$ prescriptions hold in $\Gamma_\Phi$ (Lemma~\ref{lem:cond-presc}). Finally, we show that the graph locally expands, which gives us a bound on the diameter of $\Gamma_\Phi$ (Lemma~\ref{lem:expansion}). 

Throughout Sections~\ref{sec:estimates}--\ref{sec:proofs} we assume \hyperlink{H1}{(H1)} and \hyperlink{H2}{(H2)} and fix $0<c<c_*(\boldsymbol\pi)$, where $c_*(\boldsymbol\pi)=\min\{1/\log(2|T|/\pmin),\,1/(2\log\dmax)\}$ and $L=\lfloor c\log n\rfloor$ (Section~\ref{ss:girth}). Hypothesis \hyperlink{H3}{(H3)} is used only in Section~\ref{sec:local}. Constants depend only on $\boldsymbol\pi$ and $c$ unless stated otherwise. Recall that $V_a(x)$ is the set of vertices with outlabel $a$ in the part of a vertex $x$ (Definition~\ref{def:graph}); thus $|V_a(x)|\ge n\pmin$.

We say a cycle is \emph{short} if it has length less than $L$, and an edge is \emph{short} if it lies on a short cycle.

\subsection{Switching}

We use the switching method of McKay~\cite{McK81}, which McKay, Wormald and Wysocka~\cite{MWW04} applied to determine the asymptotic distribution of the numbers of cycles of length up to order $\log n$ in random regular graphs.

\begin{figure}[H]
\centering
\includegraphics{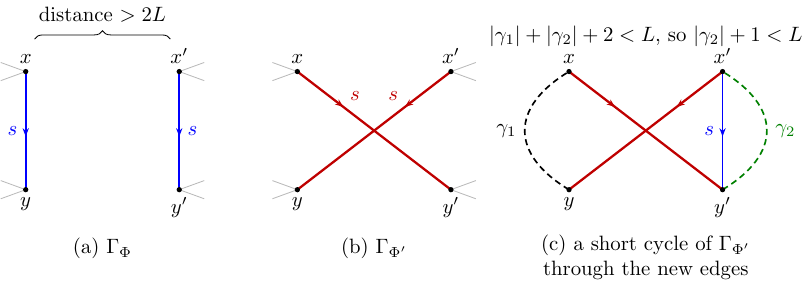}
\caption{The switching of Lemma~\ref{lem:switch}. (a)~Two edges labeled $s$ of $\Gamma_\Phi$ whose endpoint sets are at distance more than $2L$; gray stubs indicate the other edges at their endpoints. (b)~The switch $\Phi'$ replaces them by the new edges from $x$ to $y'$ and from $x'$ to $y$ (red), and changes nothing else. (c)~A short cycle of $\Gamma_{\Phi'}$ through a new edge must contain both new edges, since a path from $\{x,y\}$ to $\{x',y'\}$ outside them would be too short; so it consists of the new edges, a path $\gamma_1$ from $y$ to $x$ and a path $\gamma_2$ from $y'$ to $x'$ (green), all avoiding the old edges, and $|\gamma_1|+|\gamma_2|+2<L$; dashed lines are paths whose existence follows from this argument. Then $\gamma_2$ and the old edge from $x'$ to $y'$ (blue) form a cycle of $\Gamma_\Phi$ of length $|\gamma_2|+1<L$.}\label{fig:switch}
\end{figure}

\begin{lemma}[Switching]\label{lem:switch}
Let $\Phi\in\Omega_n$ and $s\in S$, and let $(x,s,y)$ and $(x',s,y')$ hold in $\Phi$, with $x$ and $x'$ in the same part and $\dist(\{x,y\},\{x',y'\})>2L$ in $\Gamma_\Phi$. Let $\Phi'$ agree with $\Phi$ except that $\phi'_s(x)=y'$ and $\phi'_s(x')=y$ (Figure~\ref{fig:switch}). Then $\Phi'\in\Omega_n$, and if the edge $(s,x')$ of $\Gamma_\Phi$ is not short, then every short cycle of $\Gamma_{\Phi'}$ is a cycle of $\Gamma_\Phi$ avoiding the edges $(s,x)$ and $(s,x')$ of $\Gamma_\Phi$.
\end{lemma}

\begin{proof}
The distance condition gives $x\ne x'$, so $\phi'_s$ is a bijection, and $\Phi'\in\Omega_n$ since $x,x',y,y'$ lie in one part. Let $\Gamma_0$ be $\Gamma_\Phi$ without the edges $(s,x)$ and $(s,x')$; it is also $\Gamma_{\Phi'}$ without its \emph{new} edges $(s,x)$ and $(s,x')$. A cycle of $\Gamma_{\Phi'}$ avoiding the new edges lies in $\Gamma_0$. Suppose that a short cycle $\gamma$ of $\Gamma_{\Phi'}$ contains a new edge. Removing the new edges from $\gamma$ leaves one or two paths in $\Gamma_0$, of total length less than $L$, joining in pairs the endpoints $x,y'$ and $x',y$ of the new edges in $\gamma$. Since these paths are shorter than $L$, the distance condition shows that none of them joins $\{x,y\}$ to $\{x',y'\}$. Hence $\gamma$ contains both new edges, and one of the paths joins $y'$ to $x'$. This path is simple, being part of $\gamma$, and avoids the edge $(s,x')$ of $\Gamma_\Phi$, since it lies in $\Gamma_0$. With that edge it forms a short cycle of $\Gamma_\Phi$, contrary to the hypothesis.
\end{proof}

\subsection{The girth-conditioned distribution}

Recall that $\tP$ is the uniform probability measure on $\Omega_n$ (Section~\ref{ss:graph}) and that $\Omega_n^c=\{\Phi\in\Omega_n:\girth(\Gamma_\Phi)\ge L\}$, where $L=\lfloor c\log n\rfloor$ (Section~\ref{ss:girth}).

\begin{lemma}\label{lem:girth-exists}
For all large admissible $n$, $\tP(\Omega_n^c)\ge\eu^{-o(n)}$; in particular, $\Omega_n^c\ne\emptyset$.
\end{lemma}

\begin{proof}
Throughout the proof we assume that $n$ is large; in particular $L\le c\log n\le n\pmin/2$. Let $\sh(\Phi)$ be the number of short edges of $\Gamma_\Phi$.

A cycle of length $k$ is traced by a sequence $(u_0,a_1,u_1,\dots,a_k,u_k=u_0)$ of vertices and letters. There are at most $(2m)^kn^k$ such sequences, and the $k$ edges of the cycle are distinct prescriptions. If $k<L$, then $k$ distinct prescriptions hold simultaneously with $\tP$-probability at most $(n\pmin-k)^{-k}$. Indeed, given that the earlier ones hold, the next one $(x,s,y)$ holds with probability at most $1/(n\pmin-k)$, since $\phi_s(x)$ is then uniform over at least $|V_s(x)|-k\ge n\pmin-k$ vertices. Hence
\[
\mathbb E_{\tP}\sh\le\sum_{k<L}k(2m)^kn^k(n\pmin-k)^{-k}\le L^2\Bigl(\frac{2|T|}{\pmin}\Bigr)^L\le L^2n^{c\log(2|T|/\pmin)}=o(n).
\]
The first inequality holds since every short edge is one of the $k$ edges of a cycle of some length $k<L$. The second holds since there are fewer than $L$ terms, each at most $L(2|T|/\pmin)^L$, because $k<L\le n\pmin/2$ gives $n/(n\pmin-k)\le2/\pmin$, and $4m=2|T|$. The third holds since $L\le c\log n$, and the last since moreover $c\log(2|T|/\pmin)<1$ by~\eqref{eq:cstar}.
Put $K_n\coloneqq2\,\mathbb E_{\tP}\sh$. Then $K_n\le2L^2n^{c\log(2|T|/\pmin)}$, so $K_n\log n=o(n)$, since $L\le c\log n$ and $c\log(2|T|/\pmin)<1$. By Markov's inequality, $\sh(\Phi)\le K_n$ with $\tP$-probability at least $\frac12$.

Let $\Phi$ satisfy $\sh(\Phi)\le K_n$. If $\sh(\Phi)>0$, let $(x,s,y)$ be the prescription of a short edge. Since degrees are at most $\dmax$, the number of vertices at distance at most $2L$ from $\{x,y\}$ is $O(\dmax^{2L})$. Each of these vertices is an endpoint of at most two edges labeled $s$. So all but at most
\begin{equation}\label{eq:rn}
N_n=O(\dmax^{2L})=O(n^{2c\log\dmax})=o(n)
\end{equation}
of the $|V_s(x)|\ge n\pmin$ edges labeled $s$ in the part of $x$ are at distance more than $2L$ from $\{x,y\}$, with $N_n$ independent of $\Phi$, $s$, $x$ and $y$; here $N_n=o(n)$ since $L\le c\log n$ and $2c\log\dmax<1$ by~\eqref{eq:cstar}. The number $\sh(\Phi)\le K_n$ of short edges does not increase in the procedure below. Since $n$ is large, $N_n+K_n<n\pmin$ by~\eqref{eq:rn}, so some edge $(x',s,y')$ labeled $s$ in the part of $x$ is at distance more than $2L$ from $\{x,y\}$ and is not short. For the switched configuration $\Phi'$, Lemma~\ref{lem:switch} shows that every short cycle of $\Gamma_{\Phi'}$ is a cycle of $\Gamma_\Phi$ avoiding its edge $(s,x)$. So the short edges of $\Phi'$ are short edges of $\Phi$ other than $(s,x)$. Repeating this, with each choice made by a fixed rule, we reach some $\Phi^*\in\Omega_n^c$ after at most $\sh(\Phi)\le K_n$ switchings.

A switching replaces $\phi_s(x)=y$ and $\phi_s(x')=y'$ by $\phi_s(x)=y'$ and $\phi_s(x')=y$, so the switching determined by $s$, $x$ and $x'$ undoes it. Hence at most $\sum_{j\le K_n}(mn^2)^j\le(mn^2)^{K_n+1}$ configurations $\Phi$ with $\sh(\Phi)\le K_n$ give the same $\Phi^*$. Therefore $\frac12|\Omega_n|\le(mn^2)^{K_n+1}|\Omega_n^c|$, that is, $\tP(\Omega_n^c)\ge\frac12(mn^2)^{-K_n-1}=\eu^{-o(n)}$, since $K_n\log n=o(n)$.
\end{proof}

Recall that $\mu_n$ is the uniform probability measure on $\Omega_n^c$, that is, $\tP$ conditioned on $\girth(\Gamma_\Phi)\ge L$ (Section~\ref{ss:girth}). Under $\tP$, a prescription $(x,s,y)$ with $y$ in the part of $x$ holds with probability $1/|V_s(x)|$, since $\phi_s(x)$ is uniform on $V_{s^{-1}}(x)$, a set of $|V_s(x)|$ vertices. Lemma~\ref{lem:cond-presc} shows that this stays nearly true under $\mu_n$: given that $k$ other prescriptions hold, $(x,s,y)$ holds with $\mu_n$-probability at most $1/(|V_s(x)|-k-N_n)$. Its parts~(a) and~(b), which bound the $\mu_n$-probability that given edges lie in $\Gamma_\Phi$, are used in Lemmas~\ref{lem:expansion}(a) and~\ref{lem:embed}, respectively.

\begin{lemma}[Conditioned prescriptions]\label{lem:cond-presc}
Let $\mathcal S$ be a set of $k$ prescriptions that hold with positive $\mu_n$-probability, and let $e=(x,s,y)\notin\mathcal S$ be a prescription with $|V_s(x)|>k+N_n$, where $N_n$ is as in~\eqref{eq:rn}. Then
\[
\mu_n(e\text{ holds}\mid\mathcal S\text{ holds})\le\frac1{|V_s(x)|-k-N_n}.
\]
Consequently:
\begin{enumerate}[(a)]
\item if $q+N_n\le n\pmin/2$, any $q$ distinct prescriptions hold simultaneously with probability at most $(2/(n\pmin))^q$;
\item for each $C'>0$ and large $n$, distinct prescriptions $e_i=(x_i,s_i,y_i)$, $1\le i\le q\le C'L$, hold simultaneously with probability at most $\eu^{o(L)}\prod_i|V_{s_i}(x_i)|^{-1}$, where $o(L)$ depends only on $\boldsymbol\pi,c,C'$.
\end{enumerate}
\end{lemma}

\begin{proof}
Let $\Omega_{\mathcal S}\subseteq\Omega_n^c$ be the set of configurations in which $\mathcal S$ holds, and $\Omega_{\mathcal S,e}\subseteq\Omega_{\mathcal S}$ those in which $e$ holds too. Let $\Phi\in\Omega_{\mathcal S,e}$. The $|V_s(x)|$ edges labeled $s$ in the part of $x$ are the prescriptions $(x',s,y')$ with $x'$ in that part that hold in $\Phi$. At most $k$ of them lie in $\mathcal S$, and at most $N_n$ of them have an endpoint at distance at most $2L$ from $\{x,y\}$, by the definition of $N_n$ in~\eqref{eq:rn}: $O(\dmax^{2L})$ vertices lie at distance at most $2L$ from $\{x,y\}$, and each is an endpoint of at most two edges labeled $s$. So at least $|V_s(x)|-k-N_n$ prescriptions $(x',s,y')\notin\mathcal S$ hold in $\Phi$ and satisfy $\dist(\{x,y\},\{x',y'\})>2L$. For each of them, the switch $\Phi'$ of Lemma~\ref{lem:switch} moves $e$ to $(x,s,y')$: $\phi'_s(x)=y'$ and $\phi'_s(x')=y$. By that lemma $\Phi'$ has girth at least $L$, because $\Gamma_\Phi$ does, and $\Phi'$ satisfies $\mathcal S$, since only $e$ and $(x',s,y')$ stop holding. So each $\Phi\in\Omega_{\mathcal S,e}$ gives at least $|V_s(x)|-k-N_n$ configurations in $\Omega_{\mathcal S}$, one for each choice of where to move $e$, and no configuration arises twice, since $\Phi'$ determines $y'=\phi'_s(x)$, $x'=\phi'^{-1}_s(y)$, and hence $\Phi$. Therefore $|\Omega_{\mathcal S,e}|\,(|V_s(x)|-k-N_n)\le|\Omega_{\mathcal S}|$, and the claim follows since $\mu_n$ is uniform on $\Omega_n^c$.

For~(a) and~(b) write the probability as $\prod_i\mu_n(e_i\text{ holds}\mid e_1,\dots,e_{i-1}\text{ hold})$, which is $0$ if some conditioning event is null. In~(a) each factor is at most $(n\pmin-(i-1)-N_n)^{-1}\le2/(n\pmin)$, since $(i-1)+N_n\le n\pmin/2$. In~(b) each factor is at most $(|V_{s_i}(x_i)|-C'L-N_n)^{-1}=(1+o(1))|V_{s_i}(x_i)|^{-1}$, since $C'L+N_n=o(n)$ by~\eqref{eq:rn}, and $(1+o(1))^q=\eu^{o(L)}$ since $q\le C'L$.
\end{proof}

\subsection{Expansion and diameter}

For $U\subseteq V_n$, the \emph{boundary} $\bd U$ of $U$ is the set of vertices not in $U$ that are adjacent to a vertex of $U$. For $j\ge0$ let $B_j(U)$ be the set of vertices at distance at most $j$ from $U$, and write $B_j(u)\coloneqq B_j(\{u\})$ for a vertex $u$; thus $B_{j+1}(U)=B_j(U)\sqcup\bd B_j(U)$. Lemma~\ref{lem:expansion}(a) says that $\Gamma_\Phi$ is an expander on small sets: for a constant $C$, every set $U$ of at most $n/C$ vertices satisfies $|\bd U|\ge|U|/4$. So a ball grows exponentially in its radius until it has more than $n/C$ vertices, and every component has diameter $O(\log n)=O(L)$; this is~(b). Part~(a) is used later only in the proof of Lemma~\ref{lem:connected}, where it shows that every component has more than $n/C$ vertices. Part~(b) is used in Lemma~\ref{lem:chords}, where it bounds the length of chords, which determines the constant $\lambda$ in~\eqref{eq:epsone}, and in Section~\ref{ss:proofA4}, where it bounds the length of a geodesic from the root.

\begin{lemma}[Expansion and diameter]\label{lem:expansion}
There are $C\ge1$ and $d_0>0$, depending only on $\boldsymbol\pi$ and $c$, such that w.o.p.\ as $n\to\infty$:
\begin{enumerate}[(a)]
\item every $U\subseteq V_n$ with $1\le|U|\le n/C$ satisfies $|\bd U|\ge\frac14|U|$;
\item every component of $\Gamma_\Phi$ has diameter at most $d_0L$.
\end{enumerate}
\end{lemma}

\begin{proof}
(a) Choose $C\ge1$, depending only on $\boldsymbol\pi$, so large that $2/C<\pmin/2$ and that the terms $O(1/C)$ and $O(C^{-1/4})$ below, whose implied constants depend only on $\boldsymbol\pi$, are at most $1$ and $\frac12$, respectively. Suppose that $|U|=k\le n/C$ and $|\bd U|<\frac14k$, a \emph{failure} of size $k$, and choose $U'\supseteq U\cup\bd U$ with $|U'|=\lceil\frac54k\rceil$, which is possible since $|U\cup\bd U|<\frac54k$. Every edge with an endpoint in $U$ has both endpoints in $U'$. Degrees are at least $3$ by \hyperlink{H2}{(H2)}, and there are no loops since $\girth(\Gamma_\Phi)\ge L\ge2$; so there are at least $q\coloneqq \lceil\frac32k\rceil$ such edges. If $|U'|<L$, the subgraph spanned by $U'$ is a forest with at most $|U'|-1<q$ edges, a contradiction. So $\frac54k+1>|U'|\ge L$, that is, $k>\frac45(L-1)$, and $k\ge48$ for large $n$. Count the choices of $U'$ and of $q$ distinct prescriptions with both endpoints in $U'$, and bound the probability of each $q$-set by Lemma~\ref{lem:cond-presc}(a), which applies for large $n$ because $q\le2k\le2n/C$ and $2/C<\pmin/2$, so that $q+N_n\le n\pmin/2$ by~\eqref{eq:rn}. This gives
\begingroup\tagsright
\begin{align}
\mu_n(\text{a failure of size }k)
&\le\binom n{|U'|}\binom{m|U'|^2}q\Bigl(\frac2{n\pmin}\Bigr)^q\tag{1}\label{eq:fail1}\\
&\le\Bigl(\frac{\eu n}{|U'|}\Bigr)^{|U'|}\Bigl(\frac{2\eu m|U'|^2}{qn\pmin}\Bigr)^q\tag{2}\label{eq:fail2}\\
&\le\Bigl(\frac{\eu n}k\Bigr)^{|U'|}\Bigl(\frac{16\eu m}{3\pmin}\cdot\frac kn\Bigr)^q\tag{3}\label{eq:fail3}\\
&\le\Bigl(\frac{\eu n}k\Bigr)^{5k/4+1}\Bigl(O\Bigl(\frac kn\Bigr)\Bigr)^{3k/2}\tag{4}\label{eq:fail4}\\
&=\frac{\eu n}k\Bigl(\eu^{5/4}\Bigl(\frac nk\Bigr)^{5/4}O\Bigl(\Bigl(\frac kn\Bigr)^{3/2}\Bigr)\Bigr)^k\tag{5}\label{eq:fail5}\\
&=\frac{\eu n}k\Bigl(O\Bigl(\Bigl(\frac kn\Bigr)^{1/4}\Bigr)\Bigr)^k.\tag{6}\label{eq:fail6}
\end{align}
\endgroup
Line~\eqref{eq:fail1} is this bound. Line~\eqref{eq:fail2} uses $\binom n{|U'|}\le(\eu n/|U'|)^{|U'|}$ and $\binom{m|U'|^2}q\le(\eu m|U'|^2/q)^q$, and line~\eqref{eq:fail3} uses $k\le|U'|\le2k$ and $q\ge\frac32k$. Line~\eqref{eq:fail4} uses $|U'|\le\frac54k+1$ with $\eu n/k\ge1$, and $q\ge\frac32k$ with $(16\eu m/(3\pmin))(k/n)=O(k/n)\le O(1/C)\le1$, by the choice of $C$. Lines~\eqref{eq:fail5} and~\eqref{eq:fail6} collect the powers of $n/k$.

\textbf{Case: $k\le\sqrt n$.} Then $(k/n)^{1/4}\le n^{-1/8}$, so the base of the power on the right is $O(n^{-1/8})\le n^{-1/16}$ for large $n$, and the right side is at most $\eu n\cdot n^{-k/16}\le\eu n^{-2}$, since $k\ge48$.

\textbf{Case: $\sqrt n<k\le n/C$.} Then $(k/n)^{1/4}\le C^{-1/4}$, so the base is $O(C^{-1/4})\le\frac12$ by the choice of $C$, and the right side is at most $(\eu n/k)2^{-k}\le\eu\sqrt n\,2^{-\sqrt n}$.

Summing over the at most $n$ values of $k$, a failure exists with probability at most $n\cdot\eu n^{-2}+n\cdot\eu\sqrt n\,2^{-\sqrt n}=o(1)$.

\begin{figure}[H]
\centering
\includegraphics{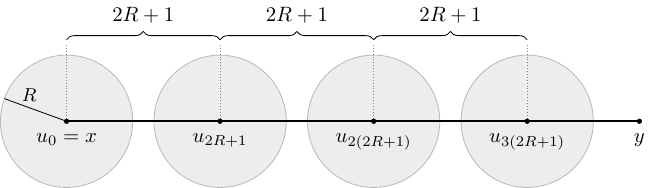}
\caption{The proof of Lemma~\ref{lem:expansion}(b), drawn with four balls. The vertices $u_0=x$, $u_{2R+1}$, $u_{2(2R+1)}$ and $u_{3(2R+1)}$ lie on a geodesic from $x$ to $y$ (thick), so any two of them are at distance at least $2R+1$, and the balls of radius $R$ about them (shaded) are pairwise disjoint. By~(a), each ball has more than $n/C$ vertices, so there are fewer than $C$ balls.}\label{fig:balls}
\end{figure}

(b) Assume~(a). Put $R\coloneqq \lceil\log n/\log(5/4)\rceil$ and let $u$ be a vertex. By~(a), $|B_{j+1}(u)|=|B_j(u)|+|\bd B_j(u)|\ge\frac54|B_j(u)|$ as long as $|B_j(u)|\le n/C$, so $|B_R(u)|>n/C$, since $(5/4)^R\ge n$. Now let $x$ and $y$ be vertices of one component at distance $d$, and let $x=u_0,u_1,\dots,u_d=y$ be a geodesic between them. Consider the balls $B_R(u_0),B_R(u_{2R+1}),B_R(u_{2(2R+1)}),\dots$, one about $u_i$ for each multiple $i$ of $2R+1$ with $i\le d$; there are $\lfloor d/(2R+1)\rfloor+1>d/(2R+1)$ of them. Since the path is a geodesic, $\dist(u_i,u_{i'})=|i-i'|$ for all $i,i'$, so any two centers are at distance at least $2R+1$, and the balls are pairwise disjoint (Figure~\ref{fig:balls}). Each has more than $n/C$ vertices, so there are fewer than $C$ balls. Hence $d/(2R+1)<C$, and so
\[
d<(2R+1)C\le\Bigl(\frac{2\log n}{\log(5/4)}+3\Bigr)C\le\Bigl(\frac4{c\log(5/4)}+3\Bigr)CL\eqqcolon d_0L,
\]
since $R\le\log n/\log(5/4)+1$, and $\log n\le2L/c$ and $L\ge1$ for large $n$.
\end{proof}

\section{Diagrams over a triangulated presentation}\label{sec:diagrams}

This section introduces a triangulated presentation $\cP_\Phi$ built from $\Gamma_\Phi$, whose group is the free product of $G_\Phi$ and a free group (Proposition~\ref{prop:cone}(a)), and its extension $\cP_\Phi^+$ by root relators (which is used to force nontriviality). It decomposes van Kampen diagrams over them into stars, which correspond to closed, cyclically non-backtracking paths in $\Gamma_\Phi$ or, for the star of the root face, to a non-backtracking path starting at the root.

In this section $\Gamma=\Gamma_\Phi$ for a fixed $\Phi$ with $\girth(\Gamma)\ge3$, so $\Gamma$ has no loops or multiple edges. We also fix a vertex $x_0\in V_n$, the \emph{root}; in the probabilistic statements of later sections it is chosen for each $n$, independently of $\Phi$. This section is largely an attempt to recast the arguments of~\cite{OAI1} in terms of van Kampen diagrams in the sense of Ollivier~\cite{Oll04}.

\subsection{The triangulated presentation}\label{ss:triangular}

Let $Z\coloneqq \{z_x:x\in V_n\}$ be a set of new letters. For an oriented edge $e$ of $\Gamma$ from $x$ to $x'$ with label $a$ put $r_e\coloneqq z_x^{-1}\,a\,z_{x'}$, so that $r_{\inv e}=r_e^{-1}$. Fix an orientation $e^+$ of each edge and let $\cP_\Phi\coloneqq \langle S\cup Z\mid r_{e^+}\ (e\in E(\Gamma))\rangle$. Since $x\ne x'$, the three letters of $r_e$ are distinct and no two are mutually inverse. Let $X_{\cP}$ be the presentation complex of $\cP_\Phi$, and $G_{\cP}$ its fundamental group, the group presented by $\cP_\Phi$.

The presentation $\cP_\Phi$ is read off from the cone complex $X_\Phi$ (Definition~\ref{def:group}), with the letter $z_x$ for the cone edge $\zeta_x$: the boundary of the triangle of an edge from $x$ to $x'$ with label $a$ reads $a\,z_{x'}z_x^{-1}$, a cyclic permutation of $r_e$. Let $q\colon X_\Phi\to X_{\cP}$ collapse the vertices of $X_\Phi$ to the vertex of $X_{\cP}$, send the petal of each $s\in S$ to the loop of $s$ and each cone edge $\zeta_x$ to the loop of $z_x$, and map the triangle of each edge $e$ onto the $2$-cell of $r_{e^+}$. Then $q$ maps each open edge and each open $2$-cell homeomorphically onto one of $X_{\cP}$, and it is bijective on edges and on $2$-cells; so $X_{\cP}$ is $X_\Phi$ with its vertices identified. These vertices are $o,o_1,\dots,o_k$, and identifying them enlarges the fundamental group. So $\cP_\Phi$ is not a presentation of $G_\Phi$: by Proposition~\ref{prop:cone}, $\pi_1(X_\Phi)\cong G_\Phi$, whereas $G_{\cP}$ is the free product of $G_\Phi$, generated by $S$, and a free group of rank~$k$. We use $\cP_\Phi$ through the consequence that a word over $T$ is trivial in $G_\Phi$ if and only if it is trivial in $G_{\cP}$, so that diagrams over $\cP_\Phi$ can be used for the words over $T$ that are trivial in $G_\Phi$ (Section~\ref{sec:proofs}).

\begin{proposition}\label{prop:cone}
Let $\Phi\in\Omega_n$, with $\cP_\Phi$, $X_{\cP}$ and $G_{\cP}$ defined as above, which makes sense for every $\Phi$. Let $Z_0\subseteq Z$ be the set of letters $z_u$ for the base vertices $u$ of $\Gamma_1,\dots,\Gamma_k$ (Section~\ref{sec:model}).
\begin{enumerate}[(a)]
\item The identity on $S\cup Z_0$ induces an isomorphism $G_\Phi*F(Z_0)\to G_{\cP}$. In particular, a word over $T$ is trivial in $G_\Phi$ if and only if it is trivial in $G_{\cP}$.
\item The inclusion of $R_S$ induces an isomorphism $G_\Phi\to\pi_1(X_\Phi,o)$, and $G_\Phi=\langle S\mid \cR_\Phi\rangle$.
\end{enumerate}
\end{proposition}

\begin{proof}
For a path $\gamma=e_1\cdots e_h$ in $\Gamma_\Phi$ from $x$ to $x'$, the letters of $Z$ between consecutive factors cancel in
\begin{equation}\label{eq:telescope}
z_x\,r_{e_1}\cdots r_{e_h}\,z_{x'}^{-1}=\ell(\gamma)\quad\text{in }F(S\cup Z).
\end{equation}
Let $\Upsilon\colon F(S\cup Z)\to F(S)$ fix $S$ and send $z_x$ to $\ell(\eta_x)^{-1}$, where $\eta_x$ are the tree paths of Section~\ref{sec:model}. For an edge $e$ from $x$ to $x'$, $\Upsilon(r_e)=\ell(\eta_xe\inv{\eta_{x'}})$, which is $\ell(\gamma_e)^{\pm1}$ if $e$ is not in the spanning trees and freely trivial otherwise.

(a) By~\eqref{eq:telescope}, the label of every closed path in $\Gamma_\Phi$ is trivial in $G_{\cP}$, so the identity on $S\cup Z_0$ induces a homomorphism $\iota\colon G_\Phi*F(Z_0)\to G_{\cP}$. Conversely, sending each $s\in S$ to $s$ and each $z_x$ to $\ell(\eta_x)^{-1}z_u$, where $u$ is the base vertex of the component of $x$, defines a homomorphism from $F(S\cup Z)$ to $G_\Phi*F(Z_0)$. For an edge $e$ from $x$ to $x'$, both in the component with base vertex $u$, it sends $r_e$ to $z_u^{-1}\,\ell(\eta_xe\inv{\eta_{x'}})\,z_u$, which is trivial since $\eta_xe\inv{\eta_{x'}}$ is a closed path; so it induces a homomorphism $\bar\iota\colon G_{\cP}\to G_\Phi*F(Z_0)$. Since $\eta_u$ has length $0$ for every base vertex $u$, the composite $\bar\iota\circ\iota$ fixes $S\cup Z_0$. By~\eqref{eq:telescope} for $\gamma=\eta_x$, we have $z_x=\ell(\eta_x)^{-1}z_u$ in $G_{\cP}$, so $\iota\circ\bar\iota$ fixes $S\cup Z$. Hence $\iota$ is an isomorphism, with inverse $\bar\iota$. Since $G_\Phi$ embeds in $G_\Phi*F(Z_0)$, the last assertion follows.

(b) The complex $X_\Phi$ is $R_S$ with the cone on each $\Gamma_j$ attached along the label map $\Gamma_j\to R_S$ (Definition~\ref{def:group}). Since $\Gamma_j$ is connected, the Seifert--van Kampen theorem shows that attaching this cone divides the fundamental group by the normal closure of the image of $\pi_1(\Gamma_j)$, that is, of the labels of the closed paths in $\Gamma_j$. So the inclusion of $R_S$ induces an isomorphism $G_\Phi\to\pi_1(X_\Phi,o)$. By~\eqref{eq:telescope}, after applying $\Upsilon$, labels of closed paths lie in the normal closure of $\cR_\Phi$; hence $G_\Phi=\langle S\mid \cR_\Phi\rangle$.
\end{proof}

Proposition~\ref{prop:cone}(a) also shows that $G_\Phi$ sits isometrically in $G_{\cP}$, for the word metrics of the generating sets $S$ of $G_\Phi$ and $S\cup Z_0$ of $G_{\cP}$. Indeed, the projection of $G_\Phi*F(Z_0)$ onto $G_\Phi$ fixes $S$ and kills $Z_0$, so deleting the letters $z_u^{\pm1}$ from a word over $T\cup Z_0^{\pm1}$ that represents an element of $G_\Phi$ gives a word over $T$ that represents the same element. Hence every geodesic word for an element of $G_\Phi$ is a word over $T$, and the Cayley graph of $G_\Phi$ with respect to $S$ is a convex, isometrically embedded subgraph of the Cayley graph of $G_{\cP}$ with respect to $S\cup Z_0$. In particular, $G_\Phi$ is hyperbolic if $G_{\cP}$ is, since a geodesic triangle in the first Cayley graph is one in the second, with the same distances. We do not use this: Section~\ref{ss:proofA12} proves directly that $G_\Phi$ is hyperbolic.

For $y\in V_n-\{x_0\}$, the word $z_y^{-1}z_{x_0}$ is a \emph{root relator}; its two letters are distinct. Let $\cP_\Phi^+$ be $\cP_\Phi$ with the root relators added. We use $\cP_\Phi^+$ only through its diagrams, not through its group, in which all $z_y$ are equal, so that each $r_e$ makes its label trivial.

The root relators are used only for root separation, \hyperlink{thmA}{Theorem~A}(4). If the label of a path from $x_0$ to some $y\ne x_0$ is trivial in $G_\Phi$, then $z_y^{-1}z_{x_0}$ is the boundary word of a reduced disk diagram over $\cP_\Phi$, whose boundary consists of two edges, bearing $z_y$ and $z_{x_0}$; since $\cP_\Phi$ has no root relators, no face of this disk bears one. Gluing to this disk, along its boundary, one new face bearing the root relator $z_y^{-1}z_{x_0}$ gives a spherical diagram over $\cP_\Phi^+$ in which exactly one face bears a root relator; it is still reduced, since no other face bears a root relator. Section~\ref{ss:proofA4} derives a contradiction from this reduced spherical diagram.

\subsection{Diagrams}

\begin{figure}[H]
\centering
\includegraphics{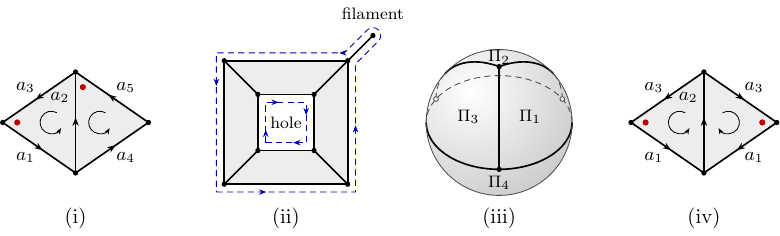}
\caption{The items of Definition~\ref{def:diagram}, over a presentation with relators $a_1a_2a_3$ and $a_2^{-1}a_4a_5$. Faces are shaded, a red dot in a corner marks the marked vertex of its face, and a circular arrow gives the orientation of its face. (i)~A diagram with two faces: read from its marked vertex in its orientation, the boundary of the left face spells $a_1a_2a_3$ and that of the right face spells $a_2^{-1}a_4a_5$. (ii)~A diagram with one hole and one filament (letters omitted). Its boundary cycles (dashed) run around the outside, traversing the filament twice, and around the hole; so $|\bd D|=6+4=10$. (iii)~A spherical diagram with four faces (decorations omitted) on the sphere $S^2$: the north pole is joined to three points of the equator, the face $\Pi_4$ is the southern hemisphere, and dashed edges lie on the back of the sphere. (iv)~A reducible pair: both faces bear $a_1a_2a_3$, with opposite orientations, and their common edge, labeled $a_2$, is second in both readings from the marked vertices.}\label{fig:diagrams}
\end{figure}

\begin{definition}[Diagrams~{\cite[\S1.3]{Oll04}}]\label{def:diagram}
Let $\langle\cA\mid\cR\rangle$ be a presentation. Figure~\ref{fig:diagrams} illustrates items (i)--(iv).
\begin{enumerate}[(i)]
\item A \emph{(maybe filamentous) diagram} is a finite connected planar combinatorial $2$-complex $D\subset\R^2$ whose oriented edges carry letters of $\cA^{\pm}$, opposite orientations carrying inverse letters, and each of whose $2$-cells (\emph{faces}) $\Pi$ carries a relator $r_\Pi\in\cR$, a marked vertex and an orientation, such that $\bd \Pi$, read from the marked vertex in that orientation, spells $r_\Pi$. Only the interior of a face is required to be an open disk.
\item The \emph{holes} of $D$ are the bounded components of $\R^2-D$, and $D$ is \emph{$0$-hole} if it has none. The \emph{boundary words} of $D$ are the labels of the boundary cycles of $D$; an edge with the complement on both sides (a \emph{filament}) is read twice. We write $|\bd D|$ for their total length.
\item A \emph{spherical diagram} carries the same decorations on a cell structure of $S^2$; then $|\bd D|\coloneqq 0$.
\item Two distinct faces form a \emph{reducible pair} if they share an edge, bear the same relator with opposite orientations, and the common edge has the same position in that relator, counted from their marked vertices. The diagram $D$ is \emph{reduced} if it has no reducible pair. We write $|D|$ for the number of faces of $D$.
\end{enumerate}
\end{definition}

We use two standard facts~\cite[Ch.~V]{LS77}. (vK) The van Kampen lemma~\cite{vK33}: for every $N\ge0$, a word is a product in the free group on $\cA$ of at most $N$ conjugates of relators and their inverses if and only if it is the boundary word of a $0$-hole, maybe filamentous, diagram with at most $N$ faces; in particular, a word represents $1$ in $\langle\cA\mid\cR\rangle$ if and only if it is the boundary word of such a diagram. (Min) Among such diagrams with a given boundary word, any with the fewest faces is reduced; call it a \emph{minimal} diagram. We fix an orientation of $\R^2$ (or of $S^2$), read face boundaries \emph{positively}, that is, counterclockwise, and call a face \emph{positive} if its orientation is the positive one.

\subsection{Stars}\label{ss:stars}

This subsection groups the faces of a diagram over $\cP_\Phi^+$ into stars, one around each vertex at which a face is marked, and assigns to each star a path in $\Gamma$, its trace. Stars allow us to get much more detailed combinatorial information from our diagrams over $\cP_\Phi$ and $\cP_\Phi^+$ than was possible under $G_\Phi$.

\begin{definition}[Root faces, $T$-diagrams]\label{def:Tdiagram}
A \emph{root face} of a diagram over $\cP_\Phi^+$ is a face bearing a root relator. A \emph{$T$-diagram} is a reduced diagram over $\cP_\Phi^+$, with any number of holes or spherical, that has at most one root face and all of whose boundary words are words over $T$.
\end{definition}

\begin{figure}[H]
\centering
\includegraphics{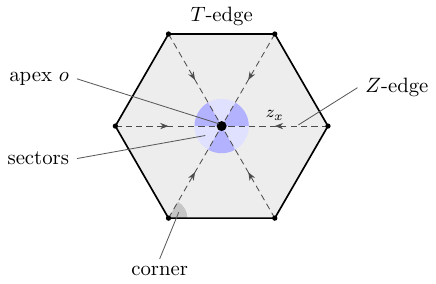}
\caption{An example of a star $\St(o)$.}\label{fig:hexagon}
\end{figure}

In this subsection and the next, $D$ is a $T$-diagram. Diagrams over $\cP_\Phi$ are those without root faces. Reversing the orientation of $\R^2$ or $S^2$ if necessary, we assume that the root face, if any, is positive. Edges labeled by letters of $T$ are \emph{$T$-edges}, the others \emph{$Z$-edges}. A $Z$-edge bears some $z_x$ in exactly one of its orientations; the terminal vertex of that orientation is its \emph{head}, and the other endpoint its \emph{tail}. The edges at a vertex cut a small disk around it into \emph{sectors}; a sector inside a face is a \emph{corner} of that face (Figure~\ref{fig:hexagon}).

\begin{definition}[Apexes and stars]\label{def:stars}
An \emph{apex} of $D$ is a vertex that is the marked vertex of some face. The \emph{star} of an apex $o$ is the union $\St(o)$ of $o$, the open faces with marked vertex $o$ and the open $Z$-edges at $o$. A \emph{star} of $D$ is a set $f=\St(o)$ for an apex $o$, and the star containing the root face, if any, is the \emph{root star}. Let $\Stars(D)$ be the set of stars of $D$, so that $|\Stars(D)|$ is the number of stars of $D$.
\end{definition}

By Lemma~\ref{lem:stars}(a) below, the faces and edges in $\St(o)$ are exactly the faces and edges of $D$ whose closures contain $o$. So $\St(o)$ is the open star of $o$ in $D$, the union of the open cells whose closures contain $o$, as for a vertex of a simplicial complex; hence the name. Figure~\ref{fig:hexagon} shows an apex and its star.

A face other than the root face bears some $r_{e^+}$ and is a \emph{triangle}. A triangle $\Pi$ \emph{lies over} $e_\Pi\coloneqq e^+$ if it is positive, and over $e_\Pi\coloneqq \inv{e^+}$ otherwise. If $e_\Pi$ runs from $x$ to $x'$ with label $a$, then $\bd \Pi$, read positively from the marked vertex $o$, spells $r_{e_\Pi}=z_x^{-1}az_{x'}$; so the first and last edges of $\Pi$ bear $z_x$ and $z_{x'}$ toward $o$. Similarly, since the root face is positive, its boundary, read positively from its marked vertex $o$, spells its relator $z_y^{-1}z_{x_0}$ for some $y\ne x_0$; so its first and last edges bear $z_y$ and $z_{x_0}$ toward $o$. Hence we have the following observation:
\begin{equation}\label{eq:corners}
\begin{minipage}{0.86\textwidth}
a corner contains a head if and only if it is the marked corner of its face, and then both its edge-ends are heads; every other corner consists of the tail of a $Z$-edge and an end of the $T$-edge of its face, or is the unmarked corner of the root face, which consists of two tails.
\end{minipage}
\end{equation}

\begin{figure}[htbp]
\centering
\includegraphics{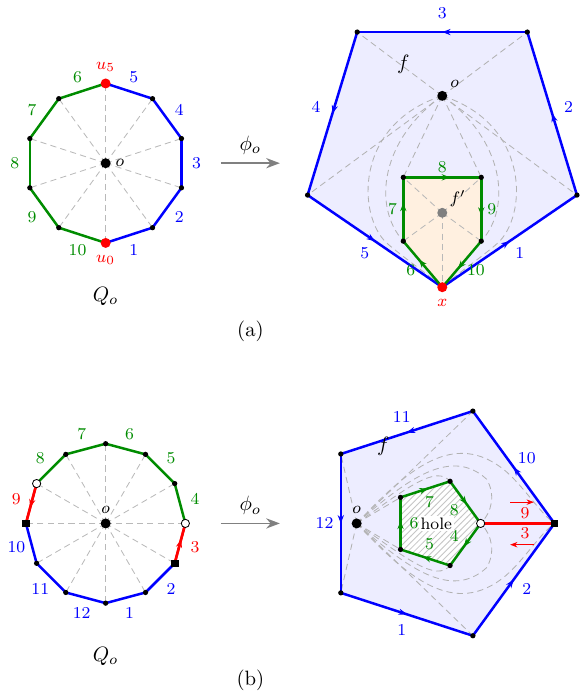}
\caption{Two stars $f=\St(o)$ whose closures are not embedded disks (Lemma~\ref{lem:stars}(c)), drawn with few facets; in fact every star other than the root star has at least $\girth(\Gamma)$ facets. Left: the disk $Q_o$ with its $Z$-edges and the facets $\xi_1,\dots,\xi_k$ of $f$, numbered in order; right: its image under $\phi_o$. (a)~$\phi_o$ identifies the vertices $u_0$ and $u_5$ of $\bd Q_o$ with one vertex $x$ of $D$. The path $\bd_o$ runs around the outer loop $\xi_1\cdots\xi_5$ and then around the inner loop $\xi_6\cdots\xi_{10}$, and the closure of $f$ is pinched at $x$. The inner loop bounds a second star $f'$, whose facets are paired with $\xi_{10},\dots,\xi_6$, and the two $Z$-edges of $f$ ending at $x$ pass on either side of $f'$. (b)~$\phi_o$ identifies $u_2$ with $u_9$ (squares) and $u_3$ with $u_8$ (circles), so that $\xi_3$ and $\xi_9$ lie on one $T$-edge, traversed in opposite directions, with $f$ on both of its sides. The closure of $f$ is an annulus, and the bounded region inside it is a hole of $D$.}\label{fig:nonembedded}
\end{figure}

\begin{lemma}[Basic facts about stars]\label{lem:stars}
Let $D$ be a $T$-diagram.
\begin{enumerate}[(a)]
\item If $o$ is an apex, then every sector at $o$ is a marked corner and every edge-end at $o$ is a head.
\item Let $o$ be an apex. The faces with a corner at $o$ are distinct. Let $\Pi_1,\dots,\Pi_k$ be the triangles among them, in positive cyclic order around $o$, starting just after the root face if it has marked vertex $o$. Then $e_{\Pi_1},\dots,e_{\Pi_k}$ are the successive edges of a path $\gamma_o$ in $\Gamma$. If the root face has marked vertex $o$ and bears $z_y^{-1}z_{x_0}$, then $k\ge1$ and $\gamma_o$ is a non-backtracking path from $x_0$ to $y$. Otherwise $\gamma_o$ is closed and cyclically non-backtracking, and $k\ge\girth(\Gamma)$.
\item Let $\bd_o$ be the closed path in $D$ formed by the $T$-edges of $\Pi_1,\dots,\Pi_k$. The star $\St(o)$ is open. There are a closed disk $Q_o$ and a continuous map $\phi_o\colon Q_o\to D$ that maps the interior of $Q_o$ homeomorphically onto $\St(o)$ and $\bd Q_o$ along $\bd_o$ (Figure~\ref{fig:nonembedded}).
\item If faces $\Pi$ and $\Pi'$ lie on the two sides of a $T$-edge, then they are distinct triangles, the letters of $e_\Pi$ and $e_{\Pi'}$ are mutually inverse, and $e_\Pi$ and $e_{\Pi'}$ are distinct edges of $\Gamma$, even up to orientation.
\end{enumerate}
\end{lemma}

\begin{figure}[htbp]
\centering
\includegraphics{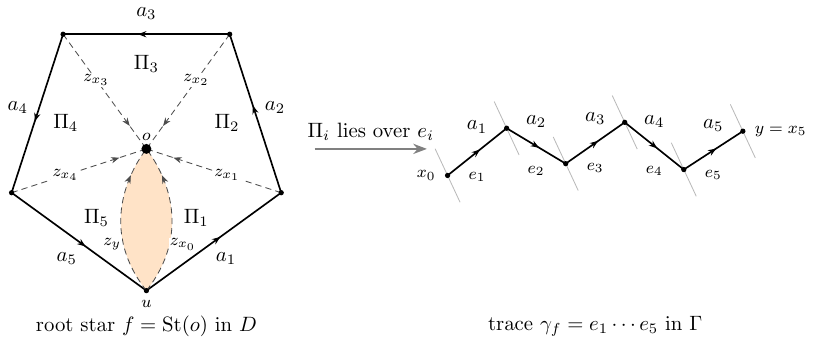}
\caption{The root star $f=\St(o)$ (Lemma~\ref{lem:stars}, Definition~\ref{def:facets}), drawn with $k=5$ triangles. The root face (shaded) bears $z_y^{-1}z_{x_0}$; it is a $2$-gon whose two $Z$\protect\nobreakdash-edges have their heads at the apex $o$ and their tails at its unmarked vertex~$u$. The edge $e_i$ runs from $x_{i-1}$ to $x_i$ with label $a_i$, and $x_5=y$. Turning positively around $o$ from the root face, one meets the triangles $\Pi_1,\dots,\Pi_5$, which lie over $e_1,\dots,e_5$. So the trace $\gamma_f$ is a non-backtracking path from the root $x_0$ to $y$ in $\Gamma$ (right; gray: other edges of $\Gamma$), and the $T$-edges of $\Pi_1,\dots,\Pi_5$ form the closed path $\bd_o$, which begins and ends at $u$ and reads $a_1\cdots a_5$.}\label{fig:rootstar}
\end{figure}

\begin{proof}
(a) Start from the marked corner at $o$, whose edge-ends are heads by~\eqref{eq:corners}, and turn around~$o$. A sector adjacent to a head is a corner: otherwise a $Z$-edge would be on the boundary. By~\eqref{eq:corners} this corner is marked, so its other edge-end is a head as well. Inductively, all sectors at $o$ are marked corners.

(b) By~(a), every face with a corner at $o$ has its unique marked corner there; so these faces are distinct. Turning positively around $o$, one enters each of them across the first edge of its positive reading and leaves it across the last; so the last edge of each is the first edge of the next. If the root face has marked vertex $o$ and bears $z_y^{-1}z_{x_0}$, then $k\ge1$; otherwise the root face would follow itself, and its last edge, which bears $z_{x_0}$ toward $o$, would be its first edge, which bears $z_y\ne z_{x_0}$. Hence, as Figures~\ref{fig:star} and~\ref{fig:rootstar} show, $\gamma_o\coloneqq e_{\Pi_1}\cdots e_{\Pi_k}$ is a path, from $x_0$ to $y$ in this case and closed otherwise. If $e_{\Pi_{i+1}}=\inv{e_{\Pi_i}}$ (indices mod $k$ unless the root face has marked vertex $o$), then $\Pi_i$ and $\Pi_{i+1}$ bear the same relator with opposite orientations, and the shared edge, last in the positive reading of $\Pi_i$ and first in that of $\Pi_{i+1}$, has the same position in both their own readings, exactly one of which is reversed. So $\Pi_i$ and $\Pi_{i+1}$ would form a reducible pair. Thus $\gamma_o$ is non-backtracking, and cyclically non-backtracking if it is closed; in that case $k\ge\girth(\Gamma)$.

(c) The $Z$-edges at $o$ are distinct, because all their ends at $o$ are heads. Gluing the faces with marked vertex $o$ cyclically around a vertex gives a closed disk $Q_o$, whose boundary circle consists of the $T$-edges of the triangles. The characteristic maps of these faces combine to $\phi_o$, which is injective on the interior of $Q_o$ because the open faces and the open $Z$-edges at $o$ are disjoint and embedded. By~(a), every point of $\St(o)$ has a neighborhood in $\St(o)$. So $\St(o)$ is open, and $\phi_o$ maps the interior of $Q_o$ homeomorphically onto it by invariance of domain.

(d) The root face has no $T$-edge, and a triangle traverses its unique $T$-edge once; so $\Pi$ and $\Pi'$ are distinct triangles. Read positively, $\Pi$ and $\Pi'$ traverse the edge in opposite directions, so their letters are mutually inverse, and $e_\Pi\ne e_{\Pi'}$. If $e_{\Pi'}=\inv{e_\Pi}$, the two faces bear the same relator with opposite orientations, and the common edge carries the middle letter of both: a reducible pair.
\end{proof}

For the subsequent combinatorial arguments, the term \say{edge} would be hilariously overloaded if we did not introduce some distinction between edges of the different graphs we are dealing with. This leads us to define \textit{facets}, which, simply put, are the boundary edges of our stars.

\begin{definition}[Facets and traces]\label{def:facets}
Every face lies in the star of its marked vertex, and distinct stars are disjoint. The \emph{facets} of a star $f=\St(o)$ are the occurrences of edges in $\bd_o$; there are $|\bd f|\coloneqq k$ of them, and $|\bd f|\ge\girth(\Gamma)$ by Lemma~\ref{lem:stars}(b) unless $f$ is the root star. A choice of \emph{first face} $\Pi_1$ orders the facets linearly as $\xi_1,\dots,\xi_k$, the $T$-edge occurrences of $\Pi_1,\dots,\Pi_k$, respectively; for the root star, the first face is the triangle following the root face, as in Lemma~\ref{lem:stars}(b). The \emph{trace} of $f$ is the path $\gamma_f\coloneqq \gamma_o$ in $\Gamma$, and we put $\gamma_f(\xi_i)\coloneqq e_{\Pi_i}$; thus $f$ maps onto its trace, each facet $\xi_i$ going to the edge $e_{\Pi_i}$, which carries the same letter. Two facets on the same $T$-edge are \emph{paired}, and an unpaired facet is \emph{free}.
\end{definition}

 Put
\[
\Dnorm\coloneqq \sum_{f\in\Stars(D)}|\bd f|,\qquad \free(D)\coloneqq \#\{\text{free facets}\}.
\]
Thus $\Dnorm$ is the number of triangles of $D$, which is $|D|$ if $D$ has no root face and $|D|-1$ otherwise. Distinct free facets lie on distinct $T$-edges, each with a component of the complement of $D$ on its other side, since the root face has no $T$-edge; so $\free(D)\le|\bd D|$, and $\free(D)=0$ if $D$ is spherical.

Figures~\ref{fig:star}, \ref{fig:rootstar} and~\ref{fig:nonembedded} give some nice visual examples to help the reader digest these definitions:

\begin{figure}[htbp]
\centering
\includegraphics{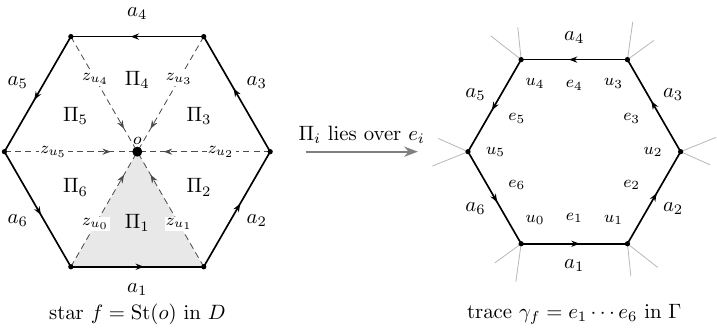}
\caption{A star $f=\St(o)$ other than the root star (Lemma~\ref{lem:stars}, Definition~\ref{def:facets}), drawn with $k=6$ faces; in fact $k\ge\girth(\Gamma)$ (Lemma~\ref{lem:stars}(b)), which is at least $L$ under $\mu_n$. The edge $e_i$ runs from $u_{i-1}$ to $u_i$ in $\Gamma$ with label $a_i$ (indices mod $6$), and the face $\Pi_i$ bears the relator $r_{e_i}=z_{u_{i-1}}^{-1}a_iz_{u_i}$, read positively from its marked vertex~$o$. The $Z$-edges (dashed) have their heads at the apex $o$, consecutive faces share a $Z$-edge, and the $T$-edges of $\Pi_1,\dots,\Pi_6$ form the closed path $\bd_o$, which reads $a_1\cdots a_6$. The edges $e_1,\dots,e_6$ form the trace $\gamma_f$, a closed, cyclically non-backtracking path in $\Gamma$ (gray: other edges of $\Gamma$). With $\Pi_1$ (shaded) as first face, the facet $\xi_i$ is the $T$-edge of $\Pi_i$, and $\gamma_f(\xi_i)=e_i$.}\label{fig:star}
\end{figure}

\begin{figure}[H]
\centering
\includegraphics{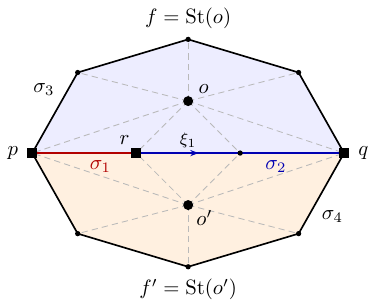}
\caption{A $T$-diagram with two stars, $f=\St(o)$ and $f'=\St(o')$, which share an interior arc from $p$ to $q$; it is drawn with few facets. The breakpoints (squares) are $p$ and $q$, which have degree $3$ in $D_T$, and $r$, where the first facet $\xi_1$ of $f$ begins; the first facet of $f'$ begins at $q$. They cut the interior arc into the interior segments $\sigma_1$ and $\sigma_2$. The other two arcs, $\sigma_3$ and $\sigma_4$, are segments that are not interior.}\label{fig:arcs}
\end{figure}

\FloatBarrier
\begin{definition}[Arcs and segments]\label{def:arcs}
The \emph{$T$-skeleton} of $D$ is the graph formed by its $T$-edges and their endpoints, and the \emph{core of the $T$-skeleton} is the $T$-skeleton of $D$ minus the filaments: the graph $D_T$ formed by the $T$-edges lying on at least one face, together with their endpoints. Following Gruber~\cite[\S2.2]{Gru15}, an \emph{arc} is an embedded path in $D_T$ whose interior vertices have degree $2$ in $D_T$ and whose endpoints, which may coincide, do not. An edge of $D_T$ is \emph{interior} if it lies on two faces, and an arc is \emph{interior} if all its edges are; $\Arcs(D)$ denotes the set of interior arcs. A vertex of $D_T$ is a \emph{breakpoint} if its degree in $D_T$ is not $2$ or the first facet of some star begins there. The \emph{segments} are the paths into which the breakpoints cut $D_T$; a segment is \emph{interior} if all its edges are (Figure~\ref{fig:arcs}). An \emph{interval} of a star is a nonempty set of consecutive facets in its linear order.
\end{definition}

The following lemma gives us a rough estimate on the number of segments in a diagram.

\begin{lemma}[Segments]\label{lem:segments}
\begin{enumerate}[(a)]
\item Let $x$ be a vertex of degree $2$ in $D_T$, and let $e$ and $e'$ be the two edges of $D_T$ incident to $x$ (with $e=e'$ if $x$ lies on a loop); their ends at $x$ cut a small disk around $x$ into the two sides of $x$. Then $e$ is interior if and only if $e'$ is, and otherwise the faces incident to $e$ and $e'$ lie on the same side of $x$. Faces incident to $e$ and $e'$ on the same side of $x$ are triangles $\Pi_i$ and $\Pi_j$ of one star, and the facets $\xi_i$ and $\xi_j$ are consecutive, unless the first facet of that star begins at $x$.
\item Every component of $D_T$ contains a breakpoint. The facets lying on an interior segment with $j$ edges form two intervals of $j$ facets, each of one star, and the $i$-th facet of one interval is paired with the $(j+1-i)$-th facet of the other. Every paired facet lies on exactly one interior segment.
\item The number of interior segments is at most $|\Arcs(D)|+|\Stars(D)|$.
\end{enumerate}
\end{lemma}

\begin{proof}
(a) By Lemma~\ref{lem:stars}(a), $x$ is not an apex; so by~\eqref{eq:corners} every corner at $x$ consists of a $Z$-tail and an end of $e$ or $e'$, or is the unmarked corner of the root face, which consists of two $Z$-tails. Both sectors beside a $Z$-edge-end are corners, since $Z$-letters occur in no boundary word. The edge-ends at $x$ other than those of $e$, $e'$ and $Z$-edges belong to filaments, which have no face on either side. Fix a side of $x$, and turn around $x$ in it from $e$ to $e'$.

\textbf{Case: the first sector is a corner.} Then $e$ lies on a face on this side. Its other edge-end is a $Z$-tail, and the following sectors are corners separated by $Z$-tails, up to the first corner containing an end of $e$ or $e'$, which is the end of $e'$; so $e'$ lies on a face on this side as well. If the unmarked corner of the root face is not among these corners, there are two of them, and they belong to faces sharing a $Z$-edge. By Lemma~\ref{lem:stars}(b), these faces are consecutive triangles $\Pi_i,\Pi_{i+1}$ of one star, and their facets are consecutive unless $\Pi_{i+1}$ is the first face. Otherwise the corners are those of the last triangle, the root face and the first triangle of the root star, and the first facet of the root star begins at $x$ by Lemma~\ref{lem:stars}(b).

\textbf{Case: the first sector is not a corner.} Then no $Z$-edge-end is adjacent to it, so only filament ends occur between $e$ and $e'$, and neither $e$ nor $e'$ lies on a face on this side.

Hence, on each side of $x$, either both $e$ and $e'$ lie on faces or neither does. Since $e$ lies on a face, $e$ is interior if and only if $e'$ is, and otherwise their faces lie on the same side of $x$.

\begin{figure}[H]
\centering
\includegraphics{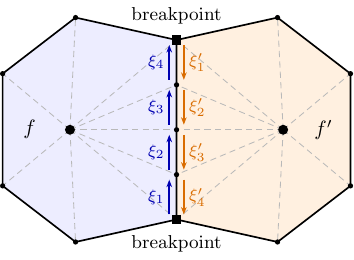}
\caption{Facets along an interior segment with four edges: $\xi_i$ is paired with $\xi'_{5-i}$.}\label{fig:pairing}
\end{figure}

(b) Each edge of $D_T$ lies on some closed path $\bd_o$, which passes through the breakpoint where the first facet of its star begins; so every segment ends at breakpoints. Orient an interior segment $\sigma$. Each edge of $\sigma$ lies on a face on its left and a face on its right, and carries the facets of these two faces. At the interior vertices of $\sigma$ no first facet begins, so by~(a) the facets of the faces on the left of $\sigma$ form an interval of one star, and so do those of the faces on its right. The two stars traverse $\sigma$ in opposite directions, which gives the reversed pairing (Figure~\ref{fig:pairing}). A paired facet lies on an interior edge; this edge lies on exactly one segment, which is interior by~(a).

(c) By~(a), each interior segment lies in an interior arc or in a component of $D_T$ that is a cycle of vertices of degree $2$, all of whose edges are interior. The interior segments arise by cutting these arcs and cycles at the vertices where first facets begin, and each such cycle contains one by~(b). Cutting a path at $j$ interior vertices gives $j+1$ paths, and a cycle at $j\ge1$ vertices gives~$j$; since there is one first facet per star, the bound follows.
\end{proof}

\subsection{Patterns}

We finish by defining \textit{patterns}, which will allow us to count how many ways we can actually label an abstract diagram to make it a true van Kampen diagram over $\cP_\Phi$.

\begin{figure}[H]
\centering
\includegraphics{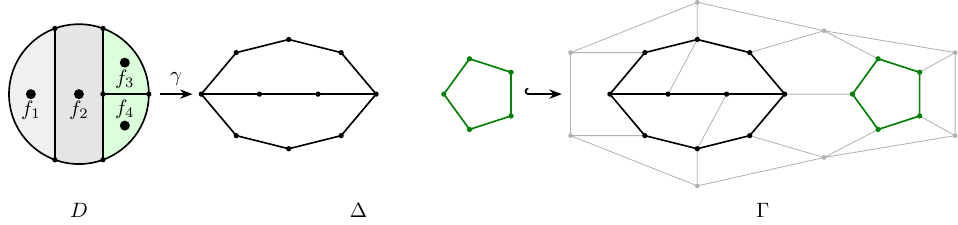}
\caption{The diagram $D$, whose stars $f_3$ and $f_4$ have the same trace, the green cycle; its trace graph $\Delta$; and the graph $\Gamma$ with $\Delta$ drawn thick. The arrows indicate the map $\gamma$ from the facets of $D$ to the edges of $\Delta$, and the inclusion $\Delta\subseteq\Gamma$.}\label{fig:liftgraph}
\end{figure}

\begin{definition}[Patterns and realizations]\label{def:pattern}
Let $D$ be as in Section~\ref{ss:stars}, with a first face chosen in each star. The \emph{trace graph} $\Delta\subseteq\Gamma_\Phi$ is the union of the traces $\gamma_f$ (Figure~\ref{fig:liftgraph}). For a star $f$ we also regard $\gamma_f$ as a path in $\Delta$; it is closed unless $f$ is the root star. Let $\gamma$ be the map from the facets of $D$ to the oriented edges of $\Delta$ given by $\gamma(\xi)\coloneqq \gamma_f(\xi)$ for each facet $\xi$ of a star $f$. If $D$ has a root face, the initial vertex $x_0$ of the trace of the root star is the \emph{root} of $\Delta$. The \emph{pattern} of $D$ is $\cD\coloneqq (D,\Delta,\gamma)$. A \emph{realization} of $\cD$ in $\Gamma_\Phi$ is a graph map $\psi\colon\Delta\to\Gamma_\Phi$, injective on vertices and edges and commuting with $e\mapsto\inv e$, such that $\psi$ maps each vertex into its part and the root, if any, to $x_0$, and $\psi(\gamma(\xi))$ and $\psi(\gamma(\xi'))$ carry mutually inverse letters whenever $\xi$ and $\xi'$ are paired.
\end{definition}

Two patterns, possibly over different configurations, are \emph{equivalent} if there are a bijection $f\mapsto f'$ of their stars and a graph isomorphism of their trace graphs that maps each vertex into its part and carries each $\gamma_f$ to $\gamma'_{f'}$, such that the bijection maps the root star, if any, to the root star and carries the pairs of intervals along interior segments to each other. Here a pair of intervals is recorded by the two stars, the positions of the first facets of the two intervals, and the length.

\begin{lemma}\label{lem:pattern-props}
The number $|\Stars(D)|$, the number of facets, the pairing of facets, $\free(D)$, the number of interior segments, and the existence of a realization in a given $\Gamma_{\Phi'}$ depend only on the equivalence class of $\cD$.
\end{lemma}

\begin{proof}
The pairing is determined by the pairs of intervals along interior segments (Lemma~\ref{lem:segments}(b)), and the other quantities by the pairing, the paths $\gamma_f$ and the root star, if any.
\end{proof}

\section{A local linear isoperimetric inequality}\label{sec:local}

This section proves that, with overwhelming probability as $n\to\infty$, reduced diagrams with boundedly many stars satisfy a linear isoperimetric inequality (Theorem~\ref{thm:local}); it is the only place where \hyperlink{H3}{(H3)} is used.

In this section \hyperlink{H1}{(H1)}--\hyperlink{H3}{(H3)} hold. Write $w_i$ and $P_i$ for $w$ and $P$ of $\pi_i$ (Definition~\ref{def:turn}), and put $\wmin\coloneqq \min_i\wmin(\pi_i)$.

\begin{theorem}[Local isoperimetric inequality]\label{thm:local}
There is $\varepsilon>0$, depending only on $\boldsymbol\pi$, such that the following holds for all integers $K\ge1$ and $I\ge0$ and all $C\ge1$. With overwhelming probability as $n\to\infty$, every $T$-diagram $D$ with $|\Stars(D)|\le K$, $|\Arcs(D)|\le I$ and $L\le\Dnorm\le CL$ satisfies $\free(D)>\varepsilon\Dnorm$; in particular $|\bd D|\ge \free(D)>\varepsilon\Dnorm$.
\end{theorem}

We fix $K$, $I$, $C$ until the end of the section; $O(\cdot)$, $o(\cdot)$ and ``large $n$'' may depend on them. We work on the event $\girth(\Gamma_\Phi)\ge L$, which has $\mu_n$-probability one (Section~\ref{ss:girth}), and take $n$ so large that $L\ge3$, so that Section~\ref{sec:diagrams} applies. The proof follows Ollivier's scheme~\cite[\S2.2]{Oll04} as adapted in~\cite[\S3]{OAI1}.

\subsection{Trace graphs are thin}

The trace graph of a diagram as in Theorem~\ref{thm:local} is made of boundedly many paths without branching, the \textit{chains}, which the traces run through from end to end (Lemma~\ref{lem:thin}).

\begin{figure}[H]
\centering
\includegraphics{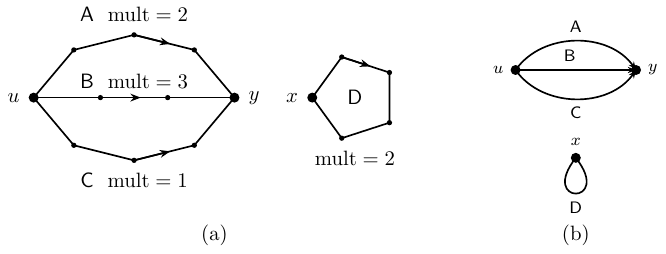}
\caption{The chains of the trace graph of Figure~\ref{fig:liftgraph}, where the stars $f_1,\dots,f_4$ of $D$ have the traces $\gamma_1=\mathsf A\,\inv{\mathsf B}$ and $\gamma_2=\mathsf B\,\inv{\mathsf C}\,\mathsf B\,\inv{\mathsf A}$, starting at $u$, and $\gamma_3=\gamma_4=\mathsf D$, starting at $x$, where $\inv{\mathsf X}$ is $\mathsf X$ traversed backwards. (a)~The set $V_{\mathrm{end}}=\{u,x,y\}$ (large dots) and the oriented chains, with their multiplicities. (b)~The smoothed multigraph $\Theta(\Delta)$ on $V_{\mathrm{end}}$.}\label{fig:chains}
\end{figure}

\begin{definition}[Chains]\label{def:chains}
Let $(D,\Delta,\gamma)$ be a pattern. Let $V_{\mathrm{end}}$ be the set of vertices of $\Delta$ that have degree other than $2$ or are an endpoint of some trace $\gamma_f$, the \emph{end vertices}, and let $V_{\mathrm{int}}$ be the set of the other vertices of $\Delta$, the \emph{interior vertices}; they have degree $2$. A \emph{chain} is a path in $\Delta$ that leaves a vertex of $V_{\mathrm{end}}$ along an edge and continues through vertices of $V_{\mathrm{int}}$ until it first reaches $V_{\mathrm{end}}$ again (Figure~\ref{fig:chains}); we ignore the orientation of the path when discussing the chain. Forgetting the vertices of $V_{\mathrm{int}}$ gives the \emph{smoothed multigraph} $\Theta(\Delta)$ on $V_{\mathrm{end}}$, with one edge for each chain. A \emph{traversal} of a chain by a trace $\gamma_f$ is a subpath of $\gamma_f$ that runs through the chain from one end to the other. The \emph{multiplicity} of an edge $e$ of $\Delta$ is $\mult(e)\coloneqq \#\{\xi:\gamma(\xi)\in\{e,\inv e\}\}$, that is, the number of times the traces traverse $e$, in either direction.
\end{definition}

\begin{lemma}\label{lem:thin}
Let $D$ be a $T$-diagram with $|\Stars(D)|\le K$, $|\Arcs(D)|\le I$ and $L\le\Dnorm\le CL$, with pattern $(D,\Delta,\gamma)$.
\begin{enumerate}[(a)]
\item $\rk\Delta$ is bounded by a constant not dependent on $n$: $\rk\Delta<r_0$.
\item The degrees of the end vertices satisfy $\sum_{u\in V_{\mathrm{end}}}\deg u\le s_0$ for a constant $s_0$ not dependent on $n$, so $|V_{\mathrm{end}}|\le s_0$, and every component of $\Delta$ meets $V_{\mathrm{end}}$. Hence $\Theta(\Delta)$ has at most $s_0$ edges, the chains are non-backtracking, and they partition the edges of $\Delta$.
\item Each $\gamma_f$ is a concatenation of traversals of chains. The multiplicity is constant along chains and at most $2(C+K)$, and there are at most $2(C+K)s_0$ traversals.
\end{enumerate}
\end{lemma}

\begin{proof}
(a) Since $\Delta$ is the union of the traces, it has at most $\Dnorm\le CL$ edges. Its girth is at least~$L$, since $\Delta\subseteq\Gamma_\Phi$. Repeatedly deleting vertices of degree at most $1$ preserves the cycle rank and leaves a graph $\Delta^\circ$ of minimum degree at least $2$, the \emph{core} of $\Delta$. Its components that are cycles have at least $L$ edges each, so there are at most $C$ of them. Forgetting the vertices of degree $2$ in the other components gives a multigraph $\Xi$ of minimum degree at least $3$, with $q$ edges, say, whose lengths (those of the corresponding paths) sum to at most $CL$, and with at most $2q/3$ vertices. Thus, $\rk\Delta\le C+q$, since $\rk\Delta=\rk\Delta^\circ$, each cycle component of $\Delta^\circ$ contributes $1$, and the other components contribute $\rk\Xi\le q$.

We may assume $q\ge1$. As Alon, Hoory and Linial~\cite{AHL02} do for the Moore bound for irregular graphs, consider the non-backtracking random walk $(\varsigma_i)$ on the $2q$ oriented edges of $\Xi$, started uniformly: $\varsigma_{i+1}$ is uniform among the $\deg u-1\ge2$ oriented edges issuing from the endpoint $u$ of $\varsigma_i$ other than $\inv{\varsigma_i}$. The uniform distribution is stationary, since each oriented edge issuing from $u$ has $\deg u-1$ predecessors, each moving to it with probability $1/(\deg u-1)$. Write $\len(\varsigma)$ for the length of an oriented edge $\varsigma$ of $\Xi$, that is, of the corresponding path in $\Delta$. Then
\begingroup\tagsright
\begin{align}
\mathbb E\Bigl[\sum_{i=1}^k\len(\varsigma_i)\Bigr]&=\sum_{i=1}^k\mathbb E\bigl[\len(\varsigma_i)\bigr]\tag{1}\label{eq:rw1}\\
&=k\cdot\frac1{2q}\sum_{\varsigma}\len(\varsigma)\tag{2}\label{eq:rw2}\\
&=k\cdot\frac2{2q}\sum_{\epsilon\in E(\Xi)}\len(\epsilon)\tag{3}\label{eq:rw3}\\
&\le\frac{kCL}q.\tag{4}\label{eq:rw4}
\end{align}
\endgroup
Line~\eqref{eq:rw1} is linearity of expectation. Line~\eqref{eq:rw2} holds because each $\varsigma_i$ is uniform on the $2q$ oriented edges, by stationarity; the sum runs over all oriented edges. Line~\eqref{eq:rw3} holds because an edge and its reverse have the same length, and line~\eqref{eq:rw4} because the lengths of the edges of $\Xi$ sum to at most $CL$. By Markov's inequality, with probability at least $\frac12$ the total length $\sum_{i=1}^k\len(\varsigma_i)$ is at most $2kCL/q$. Each walk has probability at most $(2q)^{-1}2^{1-k}$, so there are at least $q2^{k-1}$ walks of total length at most $2kCL/q$. For $k\coloneqq \lfloor\log_2q\rfloor+2$ the number $q2^{k-1}$ exceeds $q^2$, which exceeds the number of ordered pairs of vertices of $\Xi$; so two distinct such walks have the same endpoints. Expanding them gives distinct non-backtracking paths $\eta\ne\eta'$ in $\Delta$ with the same endpoints, since distinct oriented edges of $\Xi$ at a vertex begin with distinct edges of $\Delta$. Removing their longest common terminal segment leaves $\eta_1$ and $\eta_1'$, and $\eta_1\inv{\eta_1'}$ is a closed non-backtracking path of positive length (if both $\eta_1,\eta_1'$ are nonempty, their last edges differ). Hence $L\le|\eta|+|\eta'|\le4kCL/q$, so $q\le4C(\log_2q+2)$. The function $x\mapsto x/(\log_2x+2)$ is increasing for $x\ge1$, and at $q_1\coloneqq 16C\log_2(16C)$ it exceeds $4C$, since $\log_2q_1\le2\log_2(16C)$ and hence $\log_2q_1+2\le3\log_2(16C)$. Therefore $q<q_1$, and $\rk\Delta\le C+q<r_0\coloneqq C+q_1=C+16C\log_2(16C)$.

(b) Each $\gamma_f$ is non-backtracking, and closed and cyclically non-backtracking unless $f$ is the root star (Lemma~\ref{lem:stars}(b)). Since $\Delta$ has no loops and every trace has positive length, every vertex of $\Delta$ has degree at least $1$, and at least $2$ unless it is an endpoint of the trace of the root star. By~(a), $\sum_u(\deg u-2)=2\rk\Delta-2\#\{\text{components}\}\le2\rk\Delta\le2r_0$, and, since at most two vertices have degree $1$, $\sum_{\deg u\ge3}(\deg u-2)\le2r_0+2$. Since $\deg u\le3(\deg u-2)$ when $\deg u\ge3$, the vertices of degree at least $3$ have degree sum at most $6r_0+6$. The remaining vertices of $V_{\mathrm{end}}$ are at most two vertices of degree $1$ and at most $K+1$ vertices of degree $2$, namely initial vertices of traces and the terminal vertex of the trace of the root star. So $\sum_{u\in V_{\mathrm{end}}}\deg u\le(6r_0+6)+2\cdot1+(K+1)\cdot2=6r_0+2K+10\eqqcolon s_0$, and every component of $\Delta$ meets $V_{\mathrm{end}}$, since it contains the initial vertex of some $\gamma_f$. Each edge-end at a vertex of $V_{\mathrm{end}}$ begins exactly one chain, so $\Theta(\Delta)$ has at most $s_0$ edges, and chains are non-backtracking because their interior vertices have degree $2$.

(c) Each $\gamma_f$ is non-backtracking and starts and ends in $V_{\mathrm{end}}$. An interior vertex of a chain has degree $2$, so a non-backtracking path that arrives there along one edge of the chain can only leave along the other. Hence once $\gamma_f$ enters a chain at one end, it runs through the whole chain to the other end, since it cannot end at an interior vertex. So $\gamma_f$ is a concatenation of traversals of chains. Each traversal passes once over each edge of its chain, so $\mult(e)$ is the number of traversals of the chain containing $e$, which is constant along that chain. If $\gamma_f$ traverses an oriented edge at positions $i<i'$, its subpath from position $i$ to $i'-1$ is a closed non-backtracking path of positive length, so it contains a cycle and $i'-i\ge\girth(\Gamma_\Phi)\ge L$. Hence $\gamma_f$ traverses each oriented edge at most $|\bd f|/L+1$ times. The facets over $e$ or $\inv e$ correspond to the positions at which the traces traverse $e$ or $\inv e$, so
\begingroup\tagsright
\begin{align}
\mult(e)&=\sum_f\#\{i:\text{$\gamma_f$ traverses $e$ or $\inv e$ at position $i$}\}\tag{1}\label{eq:mult1}\\
&\le\sum_f2\Bigl(\frac{|\bd f|}L+1\Bigr)\tag{2}\label{eq:mult2}\\
&\le2\Bigl(\frac{\Dnorm}L+K\Bigr)\tag{3}\label{eq:mult3}\\
&\le2(C+K).\tag{4}\label{eq:mult4}
\end{align}
\endgroup
Line~\eqref{eq:mult2} applies the bound above to $e$ and to $\inv e$, line~\eqref{eq:mult3} uses $\sum_f|\bd f|=\Dnorm$ and that $|\Stars(D)|\le K$, and line~\eqref{eq:mult4} uses $\Dnorm\le CL$. So the number $\sum_{\text{chains}}\mult $ of traversals is at most $2(C+K)s_0$ by~(b).
\end{proof}

We orient each chain, regard the orientations as part of the pattern, and require equivalences of patterns to preserve them. The following lemma gives us an estimate for the number of possible patterns up to equivalence:

\begin{lemma}\label{lem:count}
The patterns of diagrams as in Theorem~\ref{thm:local} fall into $O(L^{s_1})$ equivalence classes, for a constant $s_1$ not dependent on $n$.
\end{lemma}

\begin{proof}
By Lemmas~\ref{lem:thin} and~\ref{lem:segments}, the class is determined by the following data.
\begin{enumerate}[(i)]
\item The smoothed multigraph $\Theta(\Delta)$ with its oriented edges, the root star, if any, the sequence of chain traversals of $\gamma_f$ for each star $f$, and the part of each component of $\Delta$. The number of possibilities for these does not depend on $n$, since each component of $\Delta$ contains a trace, so there are at most $K$ components.
\item The lengths of the at most $s_0$ chains, each at most $CL$.
\item For each of the at most $I+K$ interior segments, its two stars, the positions of the first facets of its two intervals, and its length; there are $O(L^3)$ possibilities for each segment.
\end{enumerate}
With $s_1\coloneqq s_0+3(I+K)$, this gives $O(L^{s_0}\cdot L^{3(I+K)})=O(L^{s_1})$ classes.
\end{proof}

\subsection{Pieces}

This subsection introduces multiple highly technical lemmas meant to deal with \textit{pieces} of the trace graph, that is, short subpaths of its chains. The goal is to have enough machinery to work with pieces instead of letters, up to factors $\eu^{o(L)}$ in the bounds. We start by introducing \emph{chain coordinates} and \emph{comparison maps}, which will allow us to get bounds on the overlap between matching pieces in the trace graph.

\begin{definition}[Chain coordinates]\label{def:chaincoords}
Fix an orientation of each chain $\chain$ and identify $\chain$ with the interval $[0,|\chain|]$, its edges sitting in order at the half-integers $\frac12,\frac32,\dots,|\chain|-\frac12$. By Lemma~\ref{lem:thin}(c), each facet $\xi$ lies over the edge at a position $q(\xi)$ of a chain $\chain(\xi)$, within a traversal of direction $\theta(\xi)=\pm1$ relative to the orientation of $\chain(\xi)$. The \emph{chain coordinates} of $\xi$ are $(\chain(\xi),q(\xi),\theta(\xi))$.
\end{definition}

For a labeling $\ell$ of $\Delta$ let $\ell_{\chain}(q)$ be the label of the edge at position $q$ of $\chain$, oriented along $\chain$; with $a^{+1}\coloneqq a$ and $a^{-1}\coloneqq \inv a$, we have $\ell(\gamma(\xi))=\ell_{\chain(\xi)}(q(\xi))^{\theta(\xi)}$ for every facet $\xi$.

A $T$-labeling $\ell$ of $\Delta$ is \emph{admissible} if it is reduced (distinct oriented edges with the same initial vertex carry distinct letters) and $\ell(\gamma(\xi'))=\inv{\ell(\gamma(\xi))}$ for all paired facets $\xi,\xi'$. If $\psi$ realizes the pattern in $\Gamma_\Phi$, then $\ell\circ\psi$ is admissible: it is reduced because $\psi$ is injective and $\Gamma_\Phi$ is immersed, and paired facets receive inverse letters by the definition of a realization.

\begin{figure}[htbp]
\centering
\includegraphics{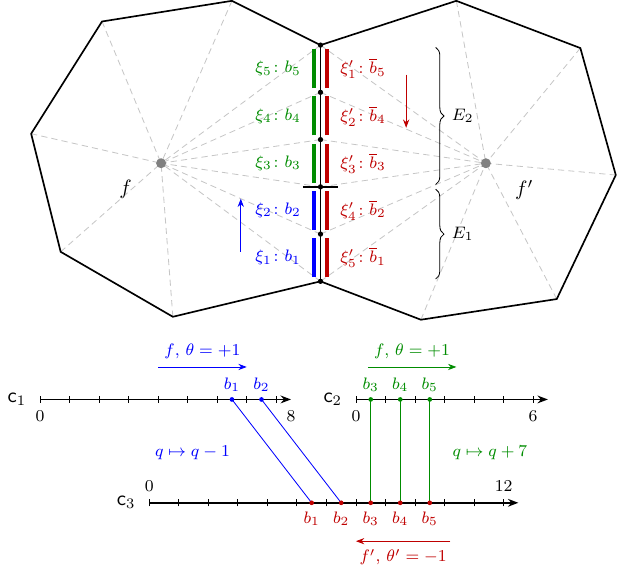}
\caption{Top: two stars $f$ and $f'$ along an interior segment with five edges (Lemma~\ref{lem:segments}(b)). Read positively, $f$ traverses the segment upwards and $f'$ downwards, so the facets $\xi_1,\dots,\xi_5$ of $f$ along it are paired with the facets $\xi'_5,\dots,\xi'_1$ of $f'$, in reverse order, and paired facets carry mutually inverse letters. Colors indicate traversals: the facets of $f$ lie over the last two edges of a chain $\chain_1$ and then over the first three edges of a chain $\chain_2$, both traversed forwards ($\theta=+1$); the facets of $f'$ lie over five consecutive edges of a chain $\chain_3$, traversed backwards ($\theta'=-1$). Cutting the segment at the vertex where $f$ passes from $\chain_1$ to $\chain_2$ gives two elementary segments. Bottom: the same data in chain coordinates. By Lemma~\ref{lem:comparison}, the comparison maps of the two elementary segments are $q\mapsto q-1$ and $q\mapsto q+7$ (here $\sigma=-\theta\theta'=1$), and $\ell_{\chain_3}(q+d)=\ell_{\chain_i}(q)$ at the compared positions.}\label{fig:segment}
\end{figure}

Cut each interior segment at the vertices of $D$ where, on either side, the trace in $\Delta$ passes from one traversal to the next. The resulting \emph{elementary segments} (Figure~\ref{fig:segment}) have, on each side, an interval of facets within a single traversal, and these two intervals are paired in reverse order. Each of the at most $2(C+K)s_0$ passages between consecutive traversals (Lemma~\ref{lem:thin}(c)) lies inside at most one interval, and there are at most $I+K$ interior segments by Lemma~\ref{lem:segments}(c); so there are at most ${k_0}\coloneqq I+K+2(C+K)s_0$ elementary segments.

\begin{lemma}[Comparison maps]\label{lem:comparison}
Let $\alpha$ and $\alpha'$ be the two intervals of an elementary segment, over chains $\chain$ and $\chain'$. There are $\sigma\in\{\pm1\}$ and $d\in\Z$ such that $q(\xi')=\sigma q(\xi)+d$ whenever $\xi\in\alpha$ is paired with $\xi'\in\alpha'$, and every admissible labeling satisfies $\ell_{\chain'}(\sigma q+d)=\ell_{\chain}(q)^\sigma$ for every $\xi\in\alpha$ and $q=q(\xi)$. If $\chain'=\chain$ and $\sigma=1$, then $d\ne0$.
\end{lemma}

\begin{figure}[htbp]
\centering
\includegraphics{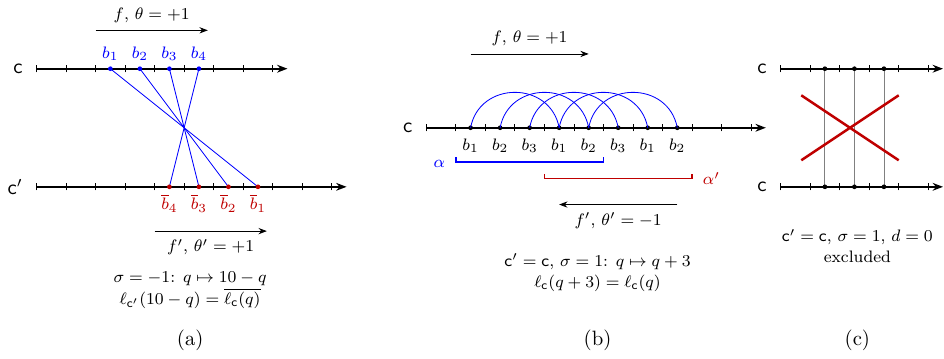}
\caption{Comparison maps (Lemma~\ref{lem:comparison}) in chain coordinates; dots are edge positions. (a)~Both traversals forwards: $\sigma=-\theta\theta'=-1$, and the compared positions of $\chain'$ carry the inverse of the word $b_1b_2b_3b_4$ on $\chain$. (b)~Two traversals of the same chain in opposite directions, over the intervals $\alpha$ and $\alpha'$: $\sigma=1$, and the comparison map $q\mapsto q+3$ makes the word on the compared positions periodic. (c)~$\chain'=\chain$, $\sigma=1$ and $d=0$ would pair facets over the same edge, which Lemma~\ref{lem:stars}(d) excludes.}\label{fig:comparison}
\end{figure}

\begin{proof}
Let $\theta,\theta'$ be the directions of the traversals containing $\alpha,\alpha'$. Moving to the next facet of $\alpha$ changes $q$ by $\theta$, while the partner moves to the previous facet of $\alpha'$ and its position changes by $-\theta'$. Hence $q(\xi')=\sigma q(\xi)+d$ with $\sigma\coloneqq -\theta\theta'$ and $d\in\Z$ (Figure~\ref{fig:comparison}). Admissibility gives $\ell_{\chain'}(q')^{\theta'}=\ell_{\chain}(q)^{-\theta}$, that is, $\ell_{\chain'}(q')=\ell_{\chain}(q)^\sigma$. If $\chain'=\chain$, $\sigma=1$ and $d=0$, paired facets lie over the same edge, contrary to Lemma~\ref{lem:stars}(d).
\end{proof}

We call $q\mapsto\sigma q+d$ the \emph{comparison map} of the elementary segment (from $\alpha$ to $\alpha'$).

\begin{figure}[htbp]
\centering
\includegraphics{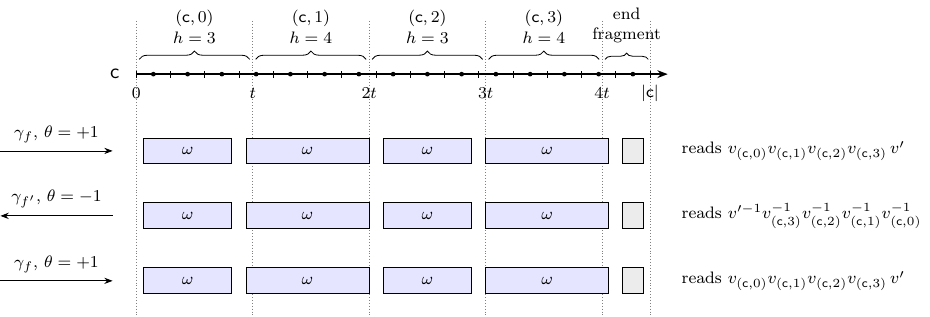}
\caption{Pieces and occurrences, for $t=3.4$ and $|\chain|=15$. The grid $[kt,(k+1)t)$ lies on the chain; the pieces $(\chain,k)$, $(k+1)t\le|\chain|$, have $\lfloor t\rfloor$ or $\lceil t\rceil$ edges, and the end fragment has fewer than $t+1$. Here $\mult(\chain)=3$: each traversal of $\chain$ contains one occurrence $\omega$ of each piece, and reads its word, inverted when $\theta=-1$; $v'$ denotes the word of the end fragment.}\label{fig:pieces}
\end{figure}

\medskip\noindent\textbf{Pieces.} Let $t>1$ be a real parameter, the \emph{piece length}, which we choose below. For a chain $\chain$ and an integer $k\ge0$ with $(k+1)t\le|\chain|$, the \emph{piece} $(\chain,k)$ is the subpath of $\chain$ formed by the edges at positions in $[kt,(k+1)t)$; the rest of $\chain$, its \emph{end fragment}, has fewer than $t+1$ edges (Figure~\ref{fig:pieces}). A piece $\beta$ has $h_\beta\in\{\lfloor t\rfloor,\lceil t\rceil\}$ edges, so that
\begin{equation}\label{eq:hbeta}
t-1<h_\beta<t+1.
\end{equation}
We identify $\beta$ with its set of positions; its multiplicity is $\mult(\beta)\coloneqq \mult(\chain)$. An \emph{occurrence} of $\beta$ is the set of facets over $\beta$ within one traversal of $\chain$, an interval of one star. There are $\mult(\beta)\ge1$ occurrences of $\beta$, and distinct occurrences are disjoint. Let $q_1<\dots<q_{h_\beta}$ be the positions of $\beta$. For a labeling $\ell$, the \emph{word} of $\beta$ is $v_\beta\coloneqq \ell_{\chain}(q_1)\cdots\ell_{\chain}(q_{h_\beta})$; we write $v_\beta(q)$ for its letter at position $q$.

\medskip\noindent\phantomsection\label{par:piecelength}\textbf{Piece length.} We now choose $t$ so that the shifts of the elementary segments, defined next, are close to multiples of $t$, and $L^{1/2}\le t=o(L)$. The assumptions on $t$ are extremely technical and used only in this section, so whenever we use them we write \pla{} to assist with readability. For a comparison map $q\mapsto\sigma q+d$ we call the integer $d$ its \emph{shift}. Let $d^{(1)},\dots,d^{({k_0})}$ be the shifts of the comparison maps of the at most ${k_0}$ elementary segments, padded with zeros, put $Q\coloneqq \lfloor L^{1/(2{k_0}+2)}\rfloor$, and let $\operatorname{frac}(\cdot)$ denote the fractional part. By the pigeonhole principle applied to the points $(\operatorname{frac}(kQd^{(i)}/L))_{i\le k_0}$ of $[0,1)^{k_0}$ for $0\le k\le Q^{k_0}$, some integer $1\le {j_0}\le Q^{k_0}$ satisfies $\dist({j_0}Qd^{(i)}/L,\Z)\le1/Q$ for all $i$. Take the least such ${j_0}$ and put $t\coloneqq L/({j_0}Q)$. Then
\begin{equation}\label{eq:s}
L^{1/2}\le LQ^{-{k_0}-1}\le t\le L/Q,\qquad\dist(d^{(i)}/t,\Z)\le1/Q\quad(1\le i\le {k_0}).
\end{equation}
With $\kappa\coloneqq 1/Q+2/t$, and since $Q\to\infty$ with $n$, we have, uniformly over patterns,
\begin{equation}\label{eq:sasymp}
t\ge L^{1/2},\qquad t=o(L),\qquad\kappa=o(1).
\end{equation}
We take $n$ so large that Lemma~\ref{lem:bins} below applies and
\begin{equation}\label{eq:slarge}
t\ge8,\qquad(1-\kappa)t>(t+1)/2.
\end{equation}
Since each occurrence has at least $t-1\ge t/2$ facets by~\eqref{eq:hbeta} and~\eqref{eq:slarge}, and there are $\Dnorm\le CL$ facets in all,
\begin{equation}\label{eq:occ}
\#\{\text{pieces}\}\le\#\{\text{occurrences}\}\le2CL/t.
\end{equation}

The next lemma says that, since the shifts are nearly multiples of $t$, a comparison map sends at least $(1-\kappa)t$ consecutive positions of each piece into a single interval $[k't,(k'+1)t)$ of the grid; in Lemma~\ref{lem:joins}(b) this produces the joins between occurrences.

\begin{lemma}[Overlap]\label{lem:align}
Let $q\mapsto\sigma q+d$ be the comparison map of an elementary segment or its inverse, and let $\beta=(\chain,k)$ be a piece. Choose $k_1\in\Z$ with $|d-k_1t|\le t/Q$, and put $k'\coloneqq k+k_1$ if $\sigma=1$ and $k'\coloneqq k_1-k-1$ if $\sigma=-1$. Then at least $(1-\kappa)t$ consecutive positions $q$ of $\beta$ satisfy $\sigma q+d\in[k't,(k'+1)t)$.
\end{lemma}

\begin{figure}[H]
\centering
\includegraphics{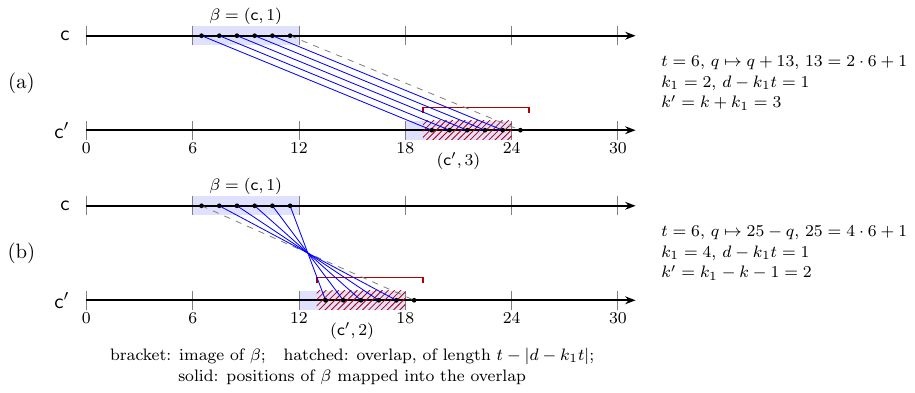}
\caption{The overlap of Lemma~\ref{lem:align}, for $t=6$ and the piece $\beta=(\chain,1)$. (a)~$\sigma=1$ and $d=13$, so that $k_1=2$ and $k'=3$. (b)~$\sigma=-1$ and $d=25$, so that $k_1=4$ and $k'=2$. In both cases the image of $\beta$ (bracket) meets $[k't,(k'+1)t)$ in an interval of length $t-|d-k_1t|=5$ (hatched).}\label{fig:align}
\end{figure}

\begin{proof}
The integer $k_1$ exists since every shift $d^{(i)}$ satisfies $\dist(d^{(i)}/t,\Z)\le1/Q$~\pla, and the inverse map $q\mapsto\sigma q-\sigma d$ has shift $\pm d$. The map sends $[kt,(k+1)t)$ onto an interval of length $t$ that differs from $[k't,(k'+1)t)$ by the translation $d-k_1t$ (Figure~\ref{fig:align}). The two intervals overlap in length $t-|d-k_1t|\ge(1-1/Q)t$, which contains at least $(1-\kappa)t$ half-integers; these are images of consecutive positions of $\beta$, since $d\in\Z$.
\end{proof}

\subsection{Joins and the constraint graph}

Two distinct occurrences $\omega,\omega'$ are \emph{joined} if some elementary segment pairs at least $(1-\kappa)t$ consecutive facets of $\omega$ with facets of $\omega'$.

\begin{lemma}[Joins]\label{lem:joins}
\begin{enumerate}[(a)]
\item Each occurrence is joined to at most one other.
\item The number $k_\star$ of occurrences joined to no other satisfies $t\,k_\star\le \free(D)+o(L)$.
\end{enumerate}
\end{lemma}

\begin{proof}
(a) Suppose that an occurrence $\omega$ of a piece $\beta$ is joined to occurrences $\omega_1$ and $\omega_2$. By the definition of joins, for $k=1,2$ there is a set $A_k\subseteq\omega$ of at least $(1-\kappa)t$ consecutive facets of $\omega$, each paired with a facet of $\omega_k$. By~\eqref{eq:hbeta}, $\omega$ has $h_\beta<t+1$ facets, and $(1-\kappa)t>(t+1)/2$~\pla, so
\[
|A_1|+|A_2|\ge2(1-\kappa)t>t+1>|\omega|.
\]
Hence $A_1$ and $A_2$ share a facet $\xi$. Since a facet is paired with at most one facet, the partner $\xi'$ of $\xi$ lies in both $\omega_1$ and $\omega_2$. Distinct occurrences are disjoint, so $\omega_1=\omega_2$.

(b) Call the first and last facets of the intervals of elementary segments \emph{endpoints}; there are at most $4{k_0}$ of them. Call an occurrence in a star $f$ \emph{exceptional} if an endpoint in $f$ is within $3t$ positions, in the linear order of $f$, of one of the facets of the occurrence. Occurrences are disjoint intervals of at least $t-1\ge t/2$ facets, since $t\ge8$~\pla, and those meeting a window of $6t+1$ consecutive positions number at most $(6t+1)/(t/2)+2\le16$; so each endpoint makes at most $16$ occurrences exceptional, and at most $64{k_0}$ occurrences are exceptional in all.

Let $\omega$ be a non-exceptional occurrence of $\beta=(\chain,k)$ containing a paired facet, which lies in an interval $\alpha$ of an elementary segment with comparison map $q\mapsto\sigma q+d$ from $\alpha$ to the other interval $\alpha'$, over $\chain'$. Then $\omega\subseteq\alpha$, and all facets of $\omega$ are more than $3t$ facets away from the ends of $\alpha$. By Lemma~\ref{lem:align}, at least $(1-\kappa)t$ consecutive facets of $\omega$ have partners over positions in $[k't,(k'+1)t)$. These partners are more than $3t$ facets away from the ends of $\alpha'$, which lies in one traversal of $\chain'$, so their positions lie in $(3t,|\chain'|-3t)$. Hence $k'\ge0$ and $(k'+1)t\le|\chain'|$, so $(\chain',k')$ is a piece, the partners lie in its occurrence $\omega'$ in that traversal, and $\omega'\ne\omega$ since $\alpha\cap\alpha'=\emptyset$. So $\omega$ is joined to $\omega'$.

Consequently, a non-exceptional unjoined occurrence consists of free facets, and there are at most $\free(D)/(t-1)$ such occurrences. Hence $k_\star\le64k_0+\free(D)/(t-1)$, and
\begingroup\tagsright
\begin{align}
t\,k_\star&\le64k_0t+\free(D)+\frac{\free(D)}{t-1}\le64k_0t+\free(D)+\frac{CL}{t-1}\tag{1}\label{eq:kstar1}\\
&=\free(D)+o(L).\tag{2}\label{eq:kstar2}
\end{align}
\endgroup
Line~\eqref{eq:kstar1} uses $t/(t-1)=1+1/(t-1)$ and $\free(D)\le\Dnorm\le CL$, and line~\eqref{eq:kstar2} uses $64k_0t=o(L)$ and $CL/(t-1)=o(L)$, since $L^{1/2}\le t=o(L)$~\pla.
\end{proof}

As in Ollivier's technique~\cite[\S2.2]{Oll04}, we use a constraint graph that records the dependencies between the possible labelings of the edges of $\Delta$. Unlike Ollivier's graph, whose vertices are the individual letters of the relators, our constraint graph is coarser: its vertices are the pieces.

\begin{figure}[htbp]
\centering
\includegraphics{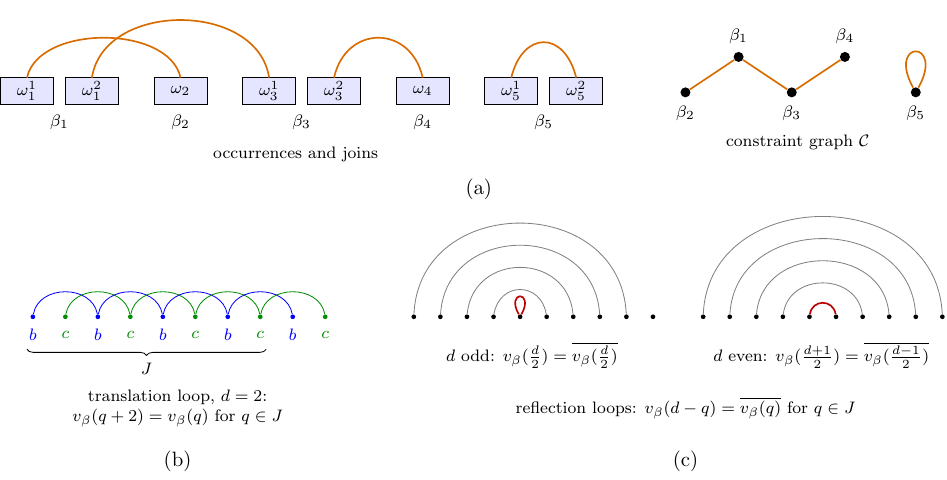}
\caption{Joins and loops of $\cC$ (Lemmas~\ref{lem:joins}--\ref{lem:mult}). (a)~Each occurrence is joined to at most one other (Lemma~\ref{lem:joins}(a)); projecting the joins to pieces gives the constraint graph $\cC$. The component $U=\{\beta_1,\beta_2,\beta_3,\beta_4\}$ has no loop and $N_U=6$, $j_U=2$, $k_U=0$, so $2j_U\le N_U+k_U$ (Lemma~\ref{lem:mult}); the two occurrences of $\beta_5$ are joined to each other, giving a loop. (b)~A translation loop, $d\ne0$: the edges $\{q,q+d\}$, $q\in J$, form a forest with $h_\beta-|J|$ components, on each of which $v_\beta$ is constant (Lemma~\ref{lem:propagation}(b)). (c)~A reflection loop forces a letter equal to its own inverse ($d$ odd) or two adjacent mutually inverse letters ($d$ even); both are impossible.}\label{fig:joins}
\end{figure}

\begin{definition}[Constraint graph]\label{def:constraint}
The \emph{constraint graph} $\cC$ is the multigraph whose vertices are the pieces, with one edge joining the pieces of $\omega$ and $\omega'$ for each joined pair $\{\omega,\omega'\}$ of occurrences; an edge from a piece to itself is a loop of $\cC$ (Figure~\ref{fig:joins}). For each edge of $\cC$ choose an elementary segment realizing the join, let $\beta$ be the piece of $\omega$, and let $J\subseteq\beta$ be the set of positions under the at least $(1-\kappa)t$ consecutive facets of $\omega$ that this segment pairs with facets of $\omega'$. The edge records $J$ and the restriction to $J$ of the corresponding comparison map, which takes values in the piece $\beta'$ of $\omega'$.
\end{definition}

A \emph{piece assignment} on a set $U$ of pieces is a family $(v_\beta)_{\beta\in U}$ of reduced words with $|v_\beta|=h_\beta$. It is \emph{compatible} if $v_{\beta'}(\sigma q+d)=v_\beta(q)^\sigma$ for every edge of $\cC$ with both endpoints in $U$, with recorded data $(J,q\mapsto\sigma q+d)$, and every $q\in J$. The piece words of an admissible labeling are reduced, being labels of non-backtracking paths, and by Lemma~\ref{lem:comparison} they are compatible on every set of pieces.

\begin{lemma}[Propagation]\label{lem:propagation}
Let $U$ be a component of $\cC$.
\begin{enumerate}[(a)]
\item For $\beta_0\in U$, each reduced word of length $h_{\beta_0}$ extends in at most $\eu^{o(t)(|U|-1)}$ ways to a compatible assignment on $U$.
\item If $U$ contains a loop of $\cC$, there are at most $\eu^{o(t)|U|}$ compatible assignments on $U$.
\end{enumerate}
\end{lemma}

\begin{proof}
(a) We use only the edges of a spanning tree of $U$; the other edges of $\cC$ in $U$, loops included, only add constraints, so ignoring them gives an upper bound. Along the tree, rooted at $\beta_0$, the word of a parent determines that of its child at the at least $(1-\kappa)t$ positions of the edge, leaving fewer than $\kappa t+1$ free letters by~\eqref{eq:hbeta}, so at most $|T|^{\kappa t+1}=\eu^{o(t)}$ choices, since $\kappa=o(1)$ and $t\ge L^{1/2}$~\pla.

(b) Let the loop at $\beta$ have data $(J,q\mapsto\sigma q+d)$, and put $h\coloneqq h_\beta$, so that $h<t+1$ by~\eqref{eq:hbeta}.

\textbf{Case: $\sigma=1$.} Then $d\ne0$ by Lemma~\ref{lem:comparison}, and $v_\beta(q+d)=v_\beta(q)$ for $q\in J$. The graph on the positions of $\beta$ with edges $\{q,q+d\}$, $q\in J$, is a forest with $h-|J|<\kappa t+1$ components on which $v_\beta$ is constant, so $v_\beta$ takes at most $|T|^{\kappa t+1}=\eu^{o(t)}$ values.

\textbf{Case: $\sigma=-1$.} Then $v_\beta(d-q)=\inv{v_\beta(q)}$ for $q\in J$. The $q\in J$ with $d-q\in J$ form a nonempty interval symmetric about $d/2$, since $2|J|-h\ge2(1-\kappa)t-(t+1)>0$ by $(1-\kappa)t>(t+1)/2$~\pla. This interval contains $d/2$ if $d$ is odd, giving a letter equal to its inverse, and $d/2\pm\frac12$ if $d$ is even, giving two adjacent mutually inverse letters; so no compatible assignment exists.

In both cases apply~(a) with $\beta_0=\beta$.
\end{proof}

\begin{lemma}[Multiplicities]\label{lem:mult}
For a component $U$ of $\cC$, let $N_U$ and $j_U$ be the sum and the maximum, respectively, of $\mult(\beta)$ over $\beta\in U$, so that $N_U$ is the number of occurrences of pieces of $U$, and let $k_U$ be the number of unjoined ones. If $U$ has no loop, then $2j_U\le N_U+k_U$.
\end{lemma}

\begin{proof}
Choose $\beta\in U$ with $\mult(\beta)=j_U$. At least $j_U-k_U$ occurrences of $\beta$ are joined, by Lemma~\ref{lem:joins}(a), to pairwise distinct occurrences, which belong to pieces of $U$ other than $\beta$. Since the occurrences of pieces of $U$ number $N_U$, of which $j_U$ are occurrences of $\beta$, these partners are among $N_U-j_U$ occurrences, so $j_U-k_U\le N_U-j_U$.
\end{proof}

\subsection{Weight bins}\label{ss:bins}

We finally apply \hyperlink{H3}{(H3)} to our probabilistic argument by using the exponentially decaying weights to sort pieces into \textit{weight bins} and show they \say{die off} exponentially.

Fix $i\le N$ and, in this paragraph, write $P$ for $P_i$. For a word $v$ with $P(v)>0$ put $d(v)\coloneqq \lfloor-\log P(v)\rfloor$, so that $\eu^{-d(v)-1}<P(v)\le\eu^{-d(v)}$. We sort the words of length about $t$ into \emph{weight bins} by this quantity: the weight bin of index $d$ consists of the words $v$ with $d(v)=d$, which all have weight $P(v)$ within a factor $\eu$ of $\eu^{-d}$. In the stage bounds (Section~\ref{ss:stagebounds}), a piece $\beta$ in the part $V^{(i)}$, with word $v_\beta$, contributes a factor $P(v_\beta)\le\eu^{-d(v_\beta)}$ to the expected number of embeddings, while the number of choices of $v_\beta$ is at most the size of its weight bin. We therefore fix the weight bin index $d_\beta$ of every piece (a weighted pattern, defined in Section~\ref{ss:stagebounds}), at the cost of a factor $\eu^{o(L)}$ in the number of patterns (proof of Theorem~\ref{thm:local}). Lemma~\ref{lem:bins} bounds the possible indices and the size of each weight bin. It uses the following decay. By \hyperlink{H3}{(H3)} and Lemma~\ref{lem:identities}(1), $\rho(M_{\pi_i})<1$ for every $i$. So, by Lemma~\ref{lem:H3forms}((1)$\implies$(2)), applied to $M=M_{\pi_i}$ for every $i$, and taking the least rate and the largest threshold over the parts, there are $\delta>0$ and $h_0$ such that
\begin{equation}\label{eq:decay}
\one^{\mathsf T}M_{\pi_i}^{\,h-1}\one\le\eu^{-2\delta h}\qquad\text{for }h\ge h_0\text{ and all }i.
\end{equation}
The constant of Theorem~\ref{thm:local}, which depends only on $\boldsymbol\pi$, is
\begin{equation}\label{eq:eps}
\varepsilon\coloneqq \min\Bigl\{\frac14,\ \frac{\delta}{16(1+\log(1/\wmin))}\Bigr\}.
\end{equation}

\begin{lemma}[Weight bins]\label{lem:bins}
Let $i\le N$ and $P=P_i$. For large $n$: if $|v|=h\in(t-1,t+1)$ and $P(v)>0$, then $\delta t/2\le d(v)\le t\log(1/\wmin)$; and for each integer $d$ there are at most $\eu^{2d-\delta t}$ such words with $d(v)=d$.
\end{lemma}

\begin{proof}
Since $t\ge L^{1/2}$~\pla, for large $n$ we have $h>t-1\ge h_0$. By Lemma~\ref{lem:identities}(2) and~\eqref{eq:decay}, $P(v)^2\le\sum_{|v'|=h}P(v')^2=\one^{\mathsf T}M_{\pi_i}^{\,h-1}\one\le\eu^{-2\delta h}$, so $d(v)>\delta(t-1)-1\ge\delta t/2$. The $h-1<t$ factors of $P(v)$ are positive, hence at least $\wmin$ (Definition~\ref{def:turn}), so $d(v)\le t\log(1/\wmin)$. A word with $d(v)=d$ has $P(v)^2>\eu^{-2d-2}$, so there are fewer than $\eu^{2d+2-2\delta h}\le \eu^{2d-\delta t}$ of them.
\end{proof}

\subsection{Stages}\label{ss:stages}

Stages are analogous to the increasing sequence of subgraphs used in~\cite[\S2.2]{Oll04}.

\begin{figure}[H]
\centering
\includegraphics{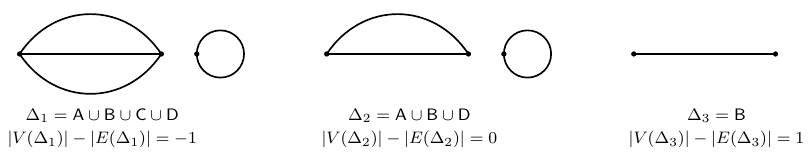}
\caption{The stages of the trace graph of Figures~\ref{fig:liftgraph} and~\ref{fig:chains}; here $\sum_j|V(\Delta_j)|=15+12+4=31$ and $\sum_j|E(\Delta_j)|=16+12+3=31=\Dnorm$, as in Lemma~\ref{lem:budget}.}\label{fig:stages}
\end{figure}

For $j\ge1$ let $\Delta_j$ consist of the edges $e$ of $\Delta$ with $\mult(e)\ge j$ and their endpoints (Figure~\ref{fig:stages}). Thus $\Delta_1=\Delta$, and $\Delta_j=\emptyset$ for $j>j_\star\coloneqq \max_e\mult(e)$; moreover $j_\star\le2(C+K)$ by Lemma~\ref{lem:thin}(c). Put $\iota_{\mathrm{root}}\coloneqq 1$ if $D$ has a root face and $\iota_{\mathrm{root}}\coloneqq 0$ otherwise.

\begin{lemma}[Vertex budget]\label{lem:budget}
The stages satisfy $\sum_j|E(\Delta_j)|=\Dnorm$ and $\sum_j|V(\Delta_j)|\le\Dnorm+\iota_{\mathrm{root}}$; hence
\[
\sum_j\bigl(|V(\Delta_j)|-|E(\Delta_j)|\bigr)\le\iota_{\mathrm{root}}.
\]
\end{lemma}

\begin{figure}[H]
\centering
\includegraphics{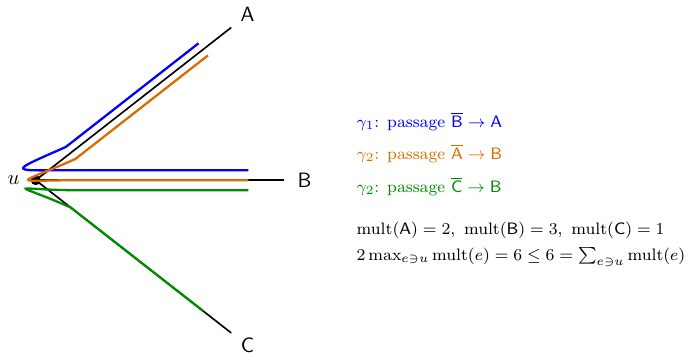}
\caption{The coupling in the proof of Lemma~\ref{lem:budget} at the vertex $u$ of Figure~\ref{fig:chains}. Each passage of a trace through $u$ couples an incidence on the edge by which it arrives with an incidence on a different edge by which it leaves. So the incidences on an edge of maximal multiplicity are coupled with incidences on other edges, which gives $2\max_{e\ni u}\mult(e)\le\sum_{e\ni u}\mult(e)$.}\label{fig:budget}
\end{figure}

\begin{proof}
The identity holds since $\sum_j|E(\Delta_j)|=\sum_e\mult(e)$ and $\sum_e\mult(e)=\Dnorm$. For the inequality, note that $\sum_j|V(\Delta_j)|=\sum_u\max_{e\ni u}\mult(e)$, since $u$ is a vertex of $\Delta_j$ exactly when $j\le\max_{e\ni u}\mult(e)$. At a vertex $u$, each edge $e\ni u$ has $\mult(e)$ incidences, one for each facet over~$e$. For each facet $\xi$ with $\gamma(\xi)$ ending at $u$, couple its incidence with that of the next facet $\xi'$ of its star, whose edge $\gamma(\xi')$ starts at $u$; here the facets of a star other than the root star are ordered cyclically (Figure~\ref{fig:budget}). This couples all incidences at $u$ in pairs, except the incidences of the first and the last facet of the root star at the endpoints of its trace. Let $k(u)$ be the number of these exceptional incidences at $u$, so that $\sum_uk(u)=2\iota_{\mathrm{root}}$. Coupled incidences lie on distinct edges, because the $\gamma_f$ do not backtrack and $\Delta$ has no loops. So, for an edge $e_0$ maximizing $\mult $ at $u$, at least $\mult(e_0)-k(u)$ incidences of $e_0$ are coupled with incidences of other edges, and $2\max_{e\ni u}\mult(e)\le\sum_{e\ni u}\mult(e)+k(u)$. Summing over $u$ gives $2\sum_j|V(\Delta_j)|\le2\sum_e\mult(e)+2\iota_{\mathrm{root}}=2\Dnorm+2\iota_{\mathrm{root}}$.
\end{proof}

\subsection{Labeled embeddings}

A \emph{map of labeled graphs} is a graph map that commutes with $e\mapsto\inv e$ and preserves labels. Since each $\pi_i$ is balanced, $|V^{(i)}_{\ell(e)}|$ does not depend on the orientation of an edge $e$. We give an estimate for the expected number of possible ways to embed a simple graph $H$ with at most $CL$ edges into $\Gamma_\Phi$.

\begin{lemma}[Labeled embeddings]\label{lem:embed}
Let $H$ be a simple graph with no isolated vertices, with $|E(H)|\le CL$, labeled by $\ell_H$, with $\iota\in\{0,1\}$ vertices marked as the \emph{root}, and with a part assigned to each component; let $i(y)$ be the index of the part assigned to the component of a vertex $y$. Let $V_0\subseteq V(H)$ be a set containing the root, every vertex of degree other than $2$, and a vertex of each component; thus every vertex outside $V_0$ has degree $2$. Forgetting the vertices outside $V_0$ gives a multigraph with $k$ edges, which we orient. For $y\notin V_0$ let $a_y,b_y$ be the labels of the edges entering and leaving $y$ along its path, in the chosen orientation. Then for large $n$ the $\mu_n$-expected number of maps of labeled graphs $H\to\Gamma_\Phi$ that are injective on vertices, map each vertex $y$ into $V^{(i(y))}$, and map the root, if any, to $x_0$ is at most
\[
\eu^{o(L)}\,\pmin^{-k}\,n^{|V(H)|-|E(H)|-\iota}\prod_{y\notin V_0}w_{i(y)}(a_y,b_y).
\]
\end{lemma}

\begin{proof}
Since $\Gamma_\Phi$ is immersed, a map is determined by its injective vertex map $\psi$, and such a map exists if and only if the $|E(H)|$ edges of $H$, transported by $\psi$, are edges of $\Gamma_\Phi$. These are $|E(H)|$ distinct prescriptions, since $\psi$ is injective and $H$ has no multiple edges. So, by Lemma~\ref{lem:cond-presc}(b) with $C'=C$, they hold with probability at most $\eu^{o(L)}\prod_e|V^{(i(e))}_{\ell_H(e)}|^{-1}$, the product being over the edges $e$ of $H$, where $i(e)$ is the index of the part assigned to the component of $e$. For $y\notin V_0$, the vertex $\psi(y)$ must have outlabels $\inv{a_y}$ and $b_y$. If $b_y=\inv{a_y}$ no injective map exists, since the two edges at $y$ would have the same image. Otherwise, with $i=i(y)$, $\psi(y)$ ranges over $V^{(i)}_{\inv{a_y}}\cap V^{(i)}_{b_y}$, a set of $\chi_inp_{\inv{a_y},b_y}(\pi_i)=|V^{(i)}_{a_y}|\,w_i(a_y,b_y)$ vertices by Definition~\ref{def:turn} and balance. The root has one image, and the other vertices of $V_0$ have at most $n$ images each. Pair each $y\notin V_0$ with the edge entering it along its path, whose factor $|V^{(i(y))}_{a_y}|^{-1}$ cancels $|V^{(i(y))}_{a_y}|$. The $k$ unpaired edges, the last edges of the paths, contribute at most $(n\pmin)^{-k}$. Since $|V(H)|-|V_0|=|E(H)|-k$, the bound follows.
\end{proof}

\subsection{Stage bounds and proof of Theorem~\ref{thm:local}}\label{ss:stagebounds}

For a piece $\beta$, let $i(\beta)$ be the index of the part containing its chain, and write $P(v_\beta)\coloneqq P_{i(\beta)}(v_\beta)$ and $d(v_\beta)\coloneqq \lfloor-\log P_{i(\beta)}(v_\beta)\rfloor$. A \emph{weighted pattern} consists of a pattern as in Lemma~\ref{lem:count} and an integer $d_\beta$ in $[\delta t/2,t\log(1/\wmin)]$ for each piece $\beta$. An admissible labeling of $\Delta$ is \emph{permitted} if $P(v_\beta)>0$ and $d(v_\beta)=d_\beta$ for all $\beta$. We say that $\Gamma_\Phi$ \emph{realizes} the weighted pattern if $\ell\circ\psi$ is permitted for some realization $\psi$. Recall the stages $\Delta_j$ of Section~\ref{ss:stages}, which are nonempty exactly for $1\le j\le j_\star=\max_e\mult(e)$. For $1\le j\le j_\star$ let $N_j$ be the number of graph maps $\Delta_j\to\Gamma_\Phi$, injective on vertices, mapping each vertex into its part, and mapping the root to $x_0$ if $j=1$ and $\iota_{\mathrm{root}}=1$, along which $\ell$ pulls back to the restriction of a permitted labeling. A realization restricts to such a map for every $j$, so by Markov's inequality
\begin{equation}\label{eq:markov}
\mu_n(\Gamma_\Phi\text{ realizes the weighted pattern})\le\min_j\mathbb EN_j.
\end{equation}

\begin{lemma}[Stage bound]\label{lem:stage}
For $1\le j\le j_\star$, let $\cU_j$ be the set of components $U$ of $\cC$ that contain no loop of $\cC$ and have $j_U\ge j$, put $d_U\coloneqq \min_{\beta\in U}d_\beta$, and
\[
N^+_j\coloneqq n^{|V(\Delta_j)|-|E(\Delta_j)|-\mathbf 1_{j=1}\iota_{\mathrm{root}}}\exp\Bigl(-\sum_{\mult(\beta)\ge j}d_\beta+\sum_{U\in\cU_j}(2d_U-\delta t)\Bigr).
\]
Then $\mathbb EN_j\le\eu^{o(L)}N^+_j$, with $o(L)$ uniform over weighted patterns.
\end{lemma}

\begin{proof}
Group the maps counted by $N_j$ according to the pulled-back labeling $\ell_j$ of $\Delta_j$, and fix $\ell_j$. We apply the labeled embeddings lemma (Lemma~\ref{lem:embed}) with $H=\Delta_j$, labeled by $\ell_j$, with each component assigned the part containing it, with $\iota=\mathbf 1_{j=1}\iota_{\mathrm{root}}$, and with $V_0=V(\Delta_j)\cap V_{\mathrm{end}}$, orienting each edge of the multigraph as its chain (Definition~\ref{def:chaincoords}). The hypotheses hold: $\Delta_j$ is simple, since it is a subgraph of $\Gamma_\Phi$ and $\girth(\Gamma_\Phi)\ge3$; it has no isolated vertices and $|E(\Delta_j)|\le\Dnorm\le CL$; it is the union of the chains of multiplicity at least $j$ (Lemma~\ref{lem:thin}(c)), so its vertices of degree other than $2$ and the ends of its chains lie in $V_{\mathrm{end}}$; and the root, an endpoint of the trace of the root star, lies in $V_{\mathrm{end}}$. Forgetting the vertices outside $V_0$ leaves one edge for each chain of $\Delta_j$, so $k\le s_0$ by Lemma~\ref{lem:thin}(b), and $\pmin^{-k}\le\pmin^{-s_0}$ is a constant not dependent on $n$, absorbed into $\eu^{o(L)}$. For the product of turns,
\begingroup\tagsright
\begin{align}
\prod_{y\notin V_0}w_{i(y)}(a_y,b_y)&\le\prod_{\mult(\beta)\ge j}P(v_\beta)\tag{1}\label{eq:turns1}\\
&\le\exp\Bigl(-\sum_{\mult(\beta)\ge j}d_\beta\Bigr).\tag{2}\label{eq:turns2}
\end{align}
\endgroup
Line~\eqref{eq:turns1} holds since the vertices $y\notin V_0$ are the interior vertices of the chains of $\Delta_j$, distinct pieces have distinct interior vertices, the turns at the interior vertices of a piece $\beta$ multiply to its weight $P(v_\beta)$ (Definition~\ref{def:turn}), and all other turns are at most $1$ by Lemma~\ref{lem:identities}(3). Line~\eqref{eq:turns2} holds since $\ell_j$ is the restriction of a permitted labeling, so $d_\beta=d(v_\beta)=\lfloor-\log P(v_\beta)\rfloor\le-\log P(v_\beta)$. Hence the expected number of maps with the given $\ell_j$ is at most
\[
\eu^{o(L)}\,n^{|V(\Delta_j)|-|E(\Delta_j)|-\mathbf 1_{j=1}\iota_{\mathrm{root}}}\exp\Bigl(-\sum_{\mult(\beta)\ge j}d_\beta\Bigr).
\]

The labeling $\ell_j$ is determined by the words of the pieces of multiplicity at least $j$ and by its letters on the end fragments, one for each of the at most $s_0$ chains (Lemma~\ref{lem:thin}(b)). The end fragments have fewer than $t+1$ edges each, so their letters allow at most $|T|^{O(t)}=\eu^{o(L)}$ choices, since $t=o(L)$~\pla. For a component $U$ of $\cC$, these piece words are restrictions of a compatible assignment on $U$ with $d(v_\beta)=d_\beta$ for all $\beta\in U$.

\textbf{Case: $j_U<j$.} There is nothing to choose.

\textbf{Case: $j_U\ge j$ and $U$ has a loop.} By the propagation lemma (Lemma~\ref{lem:propagation}(b)), a component containing a loop of $\cC$ has at most $\eu^{o(t)|U|}$ compatible assignments, so there are at most $\eu^{o(t)|U|}$ choices.

\textbf{Case: $j_U\ge j$ and $U$ has no loop.} Choose $\beta_0\in U$ with $d_{\beta_0}=d_U$. The word $v_{\beta_0}$ has length $h_{\beta_0}\in(t-1,t+1)$ by~\eqref{eq:hbeta}, and by the weight bins lemma (Lemma~\ref{lem:bins}, for $P=P_{i(\beta_0)}$) there are at most $\eu^{2d-\delta t}$ words of such a length $h$ with $d(v)=d$; so there are at most $\eu^{2d_U-\delta t}$ choices of $v_{\beta_0}$. By the propagation lemma (Lemma~\ref{lem:propagation}(a)), each extends in at most $\eu^{o(t)(|U|-1)}\le\eu^{o(t)|U|}$ ways to a compatible assignment on $U$.

Since $\sum_U|U|\le2CL/t$ by~\eqref{eq:occ}, the factors $\eu^{o(t)|U|}$ contribute $\eu^{o(L)}$. So there are at most $\eu^{o(L)}\exp\bigl(\sum_{U\in\cU_j}(2d_U-\delta t)\bigr)$ choices of $\ell_j$, and multiplying by the bound for each $\ell_j$ above gives $\mathbb EN_j\le\eu^{o(L)}N^+_j$.
\end{proof}

\begin{lemma}[Summation]\label{lem:sum}
For every weighted pattern,
\[
\sum_{j=1}^{j_\star}\log N^+_j\le-\frac\delta2\Dnorm+\log(1/\wmin)\free(D)+o(L).
\]
\end{lemma}

\begin{proof}
Recall that $N_U$, $j_U$ and $k_U$ are the number of occurrences of pieces of $U$, the largest multiplicity of a piece of $U$, and the number of unjoined occurrences of pieces of $U$ (Lemma~\ref{lem:mult}), that $d_U=\min_{\beta\in U}d_\beta$, and that $\delta t/2\le d_\beta\le t\log(1/\wmin)$ for every piece $\beta$, by the definition of a weighted pattern. The proof has three steps: we collect the terms of $\sum_j\log N^+_j$ by component of $\cC$, bound the contribution of each component, and sum these bounds.

\emph{Collecting terms.} By the definition of $N^+_j$ in Lemma~\ref{lem:stage},
\begingroup\tagsright
\begin{align}
\sum_{j=1}^{j_\star}\log N^+_j&=\Bigl(\sum_j\bigl(|V(\Delta_j)|-|E(\Delta_j)|\bigr)-\iota_{\mathrm{root}}\Bigr)\log n\notag\\
&\qquad-\sum_j\sum_{\mult(\beta)\ge j}d_\beta+\sum_j\sum_{U\in\cU_j}(2d_U-\delta t)\tag{1}\label{eq:sumcol1}\\
&\le-\sum_\beta\mult(\beta)\,d_\beta+\sum_{U\text{ without loop}}j_U(2d_U-\delta t)\tag{2}\label{eq:sumcol2}\\
&=\sum_UA_U,\qquad A_U\coloneqq-\sum_{\beta\in U}\mult(\beta)\,d_\beta+\begin{cases}j_U(2d_U-\delta t)&\text{if $U$ has no loop,}\\0&\text{if $U$ has a loop.}\end{cases}.\tag{3}\label{eq:sumcol3}
\end{align}
\endgroup
Line~\eqref{eq:sumcol1} only rearranges, since $\mathbf 1_{j=1}\iota_{\mathrm{root}}$ is nonzero for $j=1$ only. In line~\eqref{eq:sumcol2}, the coefficient of $\log n$ is at most $0$ by the vertex budget lemma (Lemma~\ref{lem:budget}: $\sum_j(|V(\Delta_j)|-|E(\Delta_j)|)\le\iota_{\mathrm{root}}$); a piece $\beta$ belongs to the stages $j=1,\dots,\mult(\beta)$, so $d_\beta$ is subtracted $\mult(\beta)$ times; and a component $U$ without loop belongs to $\cU_j$ exactly for $j=1,\dots,j_U$, so $2d_U-\delta t$ is added $j_U$ times. Line~\eqref{eq:sumcol3} groups the pieces by the component of $\cC$ containing them.

\emph{Each component.} We claim that for every component $U$ of $\cC$,
\begin{equation}\label{eq:AUclaim}
A_U\le-\frac\delta2\,tN_U+t\,k_U\log(1/\wmin).
\end{equation}
Since $\wmin\le1$ by Lemma~\ref{lem:identities}(3), we have $\log(1/\wmin)\ge0$; so it suffices to show either $A_U\le-\frac\delta2tN_U$ or the full bound.

\textbf{Case: $U$ has a loop.} Then $A_U=-\sum_{\beta\in U}\mult(\beta)d_\beta\le-\frac{\delta t}2\sum_{\beta\in U}\mult(\beta)=-\frac\delta2\,tN_U$, since $d_\beta\ge\delta t/2$.

\textbf{Case: $U$ has no loop and $2j_U\le N_U$.} Since $d_\beta\ge d_U$ for $\beta\in U$, we have $\sum_{\beta\in U}\mult(\beta)d_\beta\ge N_Ud_U$, so
\begin{equation}\label{eq:AUloopfree}
A_U\le-N_Ud_U+j_U(2d_U-\delta t)=(2j_U-N_U)\,d_U-\delta t\,j_U.
\end{equation}
Here $2j_U-N_U\le0$ and $d_U\ge\delta t/2$, so $A_U\le(2j_U-N_U)\frac{\delta t}2-\delta tj_U=-\frac\delta2\,tN_U$.

\textbf{Case: $U$ has no loop and $2j_U>N_U$.} Again~\eqref{eq:AUloopfree} holds, now with $2j_U-N_U>0$. By the multiplicities lemma (Lemma~\ref{lem:mult}: $2j_U\le N_U+k_U$ for $U$ without loop), $2j_U-N_U\le k_U$, and $d_U\le t\log(1/\wmin)$; so the first term of~\eqref{eq:AUloopfree} is at most $t\,k_U\log(1/\wmin)$. Since $j_U>N_U/2$, the second term is less than $-\frac\delta2\,tN_U$. Together these give~\eqref{eq:AUclaim}.

\emph{Summing.} By~\eqref{eq:sumcol3} and~\eqref{eq:AUclaim},
\[
\sum_j\log N^+_j\le-\frac\delta2\,t\sum_UN_U+\log(1/\wmin)\,t\sum_Uk_U.
\]
Here $\sum_UN_U$ is the number of all occurrences. Each occurrence has fewer than $t+1$ facets by~\eqref{eq:hbeta}. The occurrences cover all of the $\Dnorm$ facets except those over end fragments, and each of the at most $2(C+K)s_0$ traversals of chains (Lemma~\ref{lem:thin}(c)) has fewer than $t+1$ facets over its end fragment. So $\Dnorm\le(t+1)\sum_UN_U+2(C+K)s_0(t+1)$, and
\begingroup\tagsright
\begin{align}
t\sum_UN_U&\ge\Dnorm-\sum_UN_U-2(C+K)s_0(t+1)\tag{1}\label{eq:sumocc1}\\
&\ge\Dnorm-\frac{2CL}t-2(C+K)s_0(t+1)\tag{2}\label{eq:sumocc2}\\
&=\Dnorm-o(L).\tag{3}\label{eq:sumocc3}
\end{align}
\endgroup
Line~\eqref{eq:sumocc1} rearranges this bound on $\Dnorm$, line~\eqref{eq:sumocc2} uses $\sum_UN_U\le2CL/t$ by~\eqref{eq:occ}, and line~\eqref{eq:sumocc3} uses $L^{1/2}\le t=o(L)$~\pla. Moreover $\sum_Uk_U=k_\star$ is the number of unjoined occurrences, and $t\,k_\star\le\free(D)+o(L)$ by the joins lemma (Lemma~\ref{lem:joins}(b)). Substituting these two bounds,
\begin{align*}
\sum_j\log N^+_j&\le-\frac\delta2\bigl(\Dnorm-o(L)\bigr)+\log(1/\wmin)\bigl(\free(D)+o(L)\bigr)\\
&=-\frac\delta2\Dnorm+\log(1/\wmin)\free(D)+o(L).\qedhere
\end{align*}
\end{proof}

Finally, we prove Theorem~\ref{thm:local}.

\begin{proof}[Proof of Theorem~\ref{thm:local}]
Let $D$ violate the theorem, with pattern $(D,\Delta,\gamma)$ for some choice of first faces. The inclusion $\psi\colon\Delta\to\Gamma_\Phi$ is a realization by the stars lemma (Lemma~\ref{lem:stars}(d)), and $\ell\circ\psi$ is admissible. Moreover $P(v_\beta)>0$ for every piece $\beta$, since, with $i=i(\beta)$, consecutive letters $a,b$ of the label of a non-backtracking path in $\Gamma^{(i)}_\Phi$ satisfy $b\ne\inv a$ and $p_{\inv a,b}(\pi_i)>0$, so $w_i(a,b)>0$. With $d_\beta\coloneqq d(v_\beta)$, the weight bins lemma (Lemma~\ref{lem:bins}) and~\eqref{eq:hbeta} show that $\Gamma_\Phi$ realizes a weighted pattern with $L\le\Dnorm\le CL$ and $\free(D)\le\varepsilon\Dnorm$, conditions that depend only on the class (Lemma~\ref{lem:pattern-props}).

By Lemma~\ref{lem:count}, there are $O(L^{s_1})$ classes of patterns, each with at most $2CL/t=O(L^{1/2})$ pieces by~\eqref{eq:occ} and $t\ge L^{1/2}$ \pla, and each $d_\beta\in[\delta t/2,t\log(1/\wmin)]$ has $O(L)$ possible values, since $t\le L$. So there are at most $O(L^{s_1})\,O(L)^{O(L^{1/2})}=\eu^{o(L)}$ classes of weighted patterns. Fix one with $L\le\Dnorm\le CL$ and $\free(D)\le\varepsilon\Dnorm$. Since $\varepsilon\log(1/\wmin)\le\delta/16$ by~\eqref{eq:eps}, the summation lemma (Lemma~\ref{lem:sum}) gives $\sum_j\log N^+_j\le-\frac{7\delta}{16}\Dnorm+o(L)\le-\frac\delta4L$ for large $n$, uniformly. Since $j_\star\le2(C+K)$ (Lemma~\ref{lem:thin}(c)), some $j$ has $\log N^+_j\le-\delta L/(8(C+K))$. For this $j$, Markov's inequality~\eqref{eq:markov} and the stage bound (Lemma~\ref{lem:stage}) give, uniformly,
\[
\mu_n(\Gamma_\Phi\text{ realizes the weighted pattern})\le\mathbb EN_j\le\eu^{o(L)}N^+_j\le\eu^{o(L)-\delta L/(8(C+K))}.
\]
Summing over the $\eu^{o(L)}$ classes, we find that a violating diagram exists with probability at most $\eu^{o(L)}\cdot\eu^{o(L)-\delta L/(8(C+K))}=o(1)$.
\end{proof}

\begin{remark}
Besides \hyperlink{H1}{(H1)} and \hyperlink{H2}{(H2)}, the proof uses only the pair counts $|V^{(i)}_{\inv a}\cap V^{(i)}_b|=|V^{(i)}_a|\,w_i(a,b)$, the bounds $w_i\le1$ and $\wmin$, the positivity of $w_i(a,b)$ at the turns of paths in $\Gamma_\Phi$, and the decay~\eqref{eq:decay}.
\end{remark}

\section{From a local to a global linear isoperimetric inequality}\label{sec:global}

We globalize Theorem~\ref{thm:local} by the local-global principle of Gromov~\cite[\S6.8]{Gro87}, in the combinatorial form of Papasoglu~\cite{Pap96} and Ollivier~\cite[App.~A]{Oll04} (Theorem~\ref{thm:localglobal}). That principle applies to a class of disks closed under passing to subdisks and needs faces of bounded length, whereas stars can be arbitrarily long. We cut each long star into smaller substars of bounded length, along chords whose end edges are chosen so that every union of consecutive substars is again bounded by a cyclically non-backtracking closed path (Section~\ref{ss:chains}). A subdisk of the resulting diagram can then be reassembled into a $T$-diagram, to which Theorem~\ref{thm:local} applies (Section~\ref{ss:tiled}).

Let $\varepsilon$ be as in~\eqref{eq:eps} and $d_0$ as in Lemma~\ref{lem:expansion}, and put
\begin{equation}\label{eq:epsone}
\lambda\coloneqq 2\Bigl\lceil d_0+\frac8{c\log2}\Bigr\rceil+32,\qquad\Lambda\coloneqq 10^{10}\Bigl\lceil\frac\lambda\varepsilon\Bigr\rceil,\qquad\varepsilon_1\coloneqq \frac1{2\cdot10^4\,\Lambda\lambda}.
\end{equation}
These constants depend only on $\boldsymbol\pi$ and $c$, and $\lambda$ and $\Lambda$ are integers. In this section a \emph{planar} $T$-diagram means a $0$-hole, maybe filamentous, $T$-diagram (Definition~\ref{def:diagram}(i),(ii)), as opposed to a spherical one (Definition~\ref{def:diagram}(iii)).

\begin{theorem}[Linear isoperimetric inequality]\label{thm:global}
Assume \textup{\hyperlink{H1}{(H1)}--\hyperlink{H3}{(H3)}} and let $\varepsilon_1$ be as in~\eqref{eq:epsone}. With overwhelming probability as $n\to\infty$, every planar or spherical $T$-diagram $D$ without root face and with at least one face satisfies $|\bd D|>\varepsilon_1\Dnorm$. In particular, w.o.p.\ as $n\to\infty$, no spherical diagram over $\cP_\Phi$ with a face is reduced.
\end{theorem}

The proof is given in Section~\ref{ss:globalproof}.

\subsection{The local-global principle}\label{ss:localglobal}

Let $X$ be a simply connected combinatorial $2$-complex. Let $Y$ be a finite combinatorial $2$-complex homeomorphic to a closed disk, and for a face $\Pi$ of $Y$ let $|\bd\Pi|$ be the length of its boundary path. A \emph{disk drawn in $X$} is a combinatorial map $\phi\colon Y\to X$ that maps each open cell of $Y$ homeomorphically onto an open cell of $X$. Its \emph{length} $\len(\phi)$ is the number of edges of $\bd Y$, and its \emph{area} is $\area(\phi)\coloneqq \sum_\Pi|\bd\Pi|^2$, summed over the faces $\Pi$ of $Y$. A \emph{subdisk} of $Y$ is a subcomplex homeomorphic to a closed disk; it is a union of closed faces of $Y$, and $\phi$ restricts to a disk drawn in $X$.

\begin{theorem}[{Papasoglu, Ollivier~\cite[App.~A, Proposition~42]{Oll04}}]\label{thm:localglobal}
Let $X$ be a simply connected combinatorial $2$-complex whose faces have at most $\ell$ edges, and let $\mathsf P$ be a property of disks drawn in $X$ such that the restriction of a disk with $\mathsf P$ to any subdisk has $\mathsf P$. Suppose that for some integer $K\ge10^{10}\ell$, every disk $\phi$ with $\mathsf P$ and $K^2/4\le \area(\phi)\le480K^2$ satisfies $\len(\phi)^2\ge2\cdot10^{14}\area(\phi)$. Then every disk $\phi$ with $\mathsf P$ and $\area(\phi)\ge K^2$ satisfies $\len(\phi)\ge \area(\phi)/(10^4K)$.
\end{theorem}

This is Ollivier's extension to polygonal complexes of Papasoglu's theorem~\cite{Pap96}. Ollivier states it for any such property $\mathsf P$, after noting that Papasoglu's proof only cuts a given diagram into subdiagrams~\cite[App.~A, Theorem~41]{Oll04}.

\subsection{Counting arcs and disk components}\label{ss:arcs}

\begin{lemma}[Arcs]\label{lem:arcs}
Assume that $\girth(\Gamma_\Phi)\ge3$. Let $D$ be a planar or spherical $T$-diagram with $N\coloneqq|\Stars(D)|\ge1$. Then $D$ has fewer than $3N$ arcs.
\end{lemma}

\begin{proof}
Let $D^\circ$ be the union of the closed faces of $D$. Every vertex of a face other than its apex lies in $D_T$: for a triangle it is an endpoint of its $T$-edge, and for the root face it is the vertex where $\bd_o$ begins (Lemma~\ref{lem:stars}(b)). Moreover the $Z$-edges at an apex lie in its star. So, by Lemma~\ref{lem:stars}, $D^\circ$ is a CW complex with $1$-skeleton $D_T$ and the $N$ stars as $2$-cells. Then $\chi(D^\circ)=|V(D_T)|-|E(D_T)|+N$.

\textbf{Case: $D$ is spherical.} Then $D^\circ=S^2$, so $\chi(D^\circ)=2$.

\textbf{Case: $D$ is not spherical.} Then $D\subset S^2=\R^2\cup\{\infty\}$, and $S^2-D^\circ$ is connected and nonempty, because $S^2-D$ is and each point of $D-D^\circ$, lying on no face, has a connected neighborhood disjoint from $D^\circ$ meeting $S^2-D$. By Alexander duality, $\tilde H^1(D^\circ)=H^2(D^\circ)=0$, so $\chi(D^\circ)\ge1$.

In both cases, with degrees in $D_T$,
\begin{equation}\label{eq:euler}
\sum_x(\deg x-2)=2|E(D_T)|-2|V(D_T)|=2N-2\chi(D^\circ)\le2N-2.
\end{equation}

We claim that every vertex of $D_T$ of degree~$1$ is the unmarked vertex of the root face (Figure~\ref{fig:degone}). To see this, fix a vertex $x$ of $D_T$ of degree~$1$, let $e$ be the unique edge of $D_T$ at $x$, a $T$-edge, and let $\Pi$ be a face on $e$. Then $\Pi$ is a triangle, not the root face, since the root face has only $Z$-edges. By~\eqref{eq:corners}, the corner of $\Pi$ at $x$ is incident to $e$ and the tail of a $Z$-edge $e'$, and the sector on the other side of $e'$ is a corner of a face $\Pi'$, since $Z$-letters occur in no boundary word. If $\Pi'$ is not the root face, this corner is incident to $e'$ and an edge of $D_T$, which is $e$ since $x$ has degree~$1$. Then $\Pi$ and $\Pi'$ lie on the two sides of $e$, hence are distinct. They are consecutive triangles of a star, so $e_{\Pi'}$ begins where $e_\Pi$ ends (or vice versa) and carries the inverse letter (Lemma~\ref{lem:stars}(b),(d)). Since $\Gamma_\Phi$ is immersed, $e_{\Pi'}=\inv{e_\Pi}$, contradicting Lemma~\ref{lem:stars}(b). So $\Pi'$ is the root face, and $x$ is its unmarked vertex, since $x$ lies on a $T$-edge and so is not an apex (Lemma~\ref{lem:stars}(a)).

\begin{figure}[H]
\centering
\includegraphics{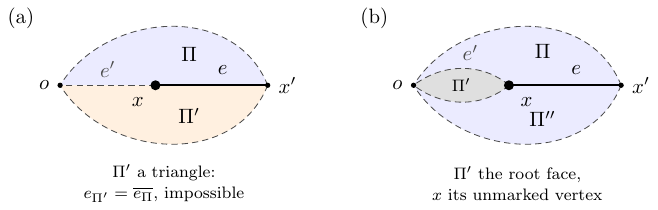}
\caption{A vertex $x$ of degree~$1$ in $D_T$ (proof of Lemma~\ref{lem:arcs}): $\Pi$ is a face on the edge $e$ at $x$, and $\Pi'$ is the face across the $Z$-edge $e'$. (a)~If $\Pi'$ were a triangle, then $e_{\Pi'}=\inv{e_\Pi}$, which is impossible. (b)~So $\Pi'$ is the root face, and $x$ is its unmarked vertex.}\label{fig:degone}
\end{figure}

So at most one vertex has degree $1$, and the others have degree at least $2$. Hence~\eqref{eq:euler} gives $\sum_{\deg x\ge3}(\deg x-2)\le2N-1$, and since $\deg x\le3(\deg x-2)$ when $\deg x\ge3$, we get $\sum_{\deg x\ne2}\deg x\le3(2N-1)+1<6N$. Each arc has two ends at vertices of degree other than $2$, and each such edge-end is an end of exactly one arc; so there are fewer than $3N$ arcs.
\end{proof}

Call two faces of a diagram \emph{adjacent} if they share an edge, and \emph{face-connected} if they are joined by a finite sequence of faces in which any two consecutive faces are adjacent. Face-connectedness is an equivalence relation on the faces, and we call its equivalence classes the \emph{components of faces}.

\begin{lemma}[Disk components]\label{lem:diskcomp}
Let $Y$ be a $0$-hole, maybe filamentous, diagram over some presentation, with at least one face, and let $Y_1,\dots,Y_k$ be the unions of the closed faces in the components of faces, one union for each component. Then each $Y_j$ is a subcomplex of $Y$ homeomorphic to a closed disk, and the numbers $|\bd Y_j|$ of edges of their boundary circles satisfy $\sum_j|\bd Y_j|\le|\bd Y|$.
\end{lemma}

\begin{proof}
A \emph{cut vertex} of $Y$ is a vertex $v$ such that $Y-\{v\}$ is disconnected. The lemma is the standard decomposition of a disk diagram into disks along its cut vertices, by McCammond and Wise~\cite[Definition~5.1, Lemma~5.2, and the proof of Lemma~5.6]{MW02}. Since $Y$ is finite, connected, planar and $0$-hole, it is contractible, so it is a disk diagram in the sense of~\cite{MW02}. Its \emph{cut-components}, the components of $Y$ minus its cut vertices, are of two kinds~\cite[Lemma~5.2 and proof of Lemma~5.6(3)]{MW02}: single edges on no face, and the interiors of subcomplexes homeomorphic to a closed disk. Faces sharing an edge lie in the same cut-component, and the faces of a closed disk are connected through shared edges, since its dual graph is connected~\cite[Lemma~5.6(1)]{MW02}. So the $Y_j$ are exactly the closures of the cut-components of the second kind. An edge of $\bd Y_j$ has no face of $Y$ on its other side, since such a face would be adjacent to a face of $Y_j$, so the boundary cycle of $Y$ traverses each edge of each $\bd Y_j$ exactly once, and these edges are distinct for distinct $j$, so $\sum_j|\bd Y_j|\le|\bd Y|$. The inequality can be strict because the boundary cycle of $Y$ also traverses each edge of a filament, which lies on no $\bd Y_j$, twice.
\end{proof}

\subsection{Cutting large stars}\label{ss:chains}

Theorem~\ref{thm:local} applies only to $T$-diagrams with boundedly many stars and arcs and with $\Dnorm\le CL$, whereas stars can be arbitrarily long. Our strategy is to break each star $f$ with $|\bd f|>4L$ into smaller substars, each with between $L$ and $\lambda L$ boundary edges (Definition~\ref{def:substars} and Lemma~\ref{lem:cutstar}). The local-global principle (Theorem~\ref{thm:localglobal}), which needs faces of bounded length, then reduces the linear isoperimetric inequality to disks made of boundedly many substars, and such a disk is glued back into a $T$-diagram within the bounds of Theorem~\ref{thm:local} (Section~\ref{ss:tiled}).

For a vertex $x$ we regard its link $\Lk(x)$ as the set of oriented edges leaving $x$, through the bijection $y\mapsto e_y$ of Section~\ref{ss:words}, so that $|\Lk(x)|=\deg x$.

Let $D$ be a planar or spherical $T$-diagram without root face, and let $f=\St(o)$ be a star of $D$ with $|\bd f|$ facets, a chosen first face, facets $\xi_1,\dots,\xi_{|\bd f|}$ and trace $\gamma_f$. Put $e_i\coloneqq \gamma_f(\xi_i)$, so that $\gamma_f=e_1\cdots e_{|\bd f|}$. Indices are taken mod $|\bd f|$, and $y_i$ denotes the terminal vertex of $e_i$, which is the initial vertex of $e_{i+1}$. We call the indices $i$ the \emph{positions} of $f$.

\begin{definition}[Chords]\label{def:chords}
A \emph{chord from position $i$ to position $i'$} of $f$ is a non-backtracking path $\eta$ in $\Gamma_\Phi$ from $y_i$ to $y_{i'}$ whose first edge is neither $\inv{e_i}$ nor $e_{i+1}$ and whose last edge is neither $e_{i'}$ nor $\inv{e_{i'+1}}$. Thus $\eta$ leaves $y_i$, and arrives at $y_{i'}$, along edges other than the two edges of $\gamma_f$ at these positions.
\end{definition}

\begin{lemma}[Chords]\label{lem:chords}
Assume that $L\ge\max\{1,\frac c2\log n\}$, and that the component $\Gamma$ of $\Gamma_\Phi$ containing $\gamma_f$ has minimum degree at least $3$ and diameter at most $d_0L$. Then for all positions $i,i'$ of $f$ there is a chord $\eta$ from position $i$ to position $i'$ with $1\le|\eta|\le(\lambda-4)L/2$.
\end{lemma}

\begin{proof}
Put $x\coloneqq y_i$ and $y\coloneqq y_{i'}$. By Definition~\ref{def:chords}, we need a non-backtracking path $\eta$ in $\Gamma$ from $x$ to $y$ whose first edge is neither $\inv{e_i}$ nor $e_{i+1}$ and whose last edge is neither $e_{i'}$ nor $\inv{e_{i'+1}}$.

\emph{Based loops.} Put $k\coloneqq \lceil\log_2n\rceil+2$, and let $v$ be a vertex and $g\in\Lk(v)$. Since every vertex has degree at least $3$, at least $2^{k-1}>n$ non-backtracking paths of length $k$ start along $g$, so two of them, $\eta\ne\eta'$, end at the same vertex. Removing their longest common terminal segment leaves nonempty paths $\eta_1$ and $\eta_1'$ starting along $g$ whose last edges differ. So $\gamma_v(g)\coloneqq \eta_1\inv{\eta_1'}$ is a closed non-backtracking path at $v$ of length at most $2k$ whose first edge is $g$ and whose last edge is $\inv g$.

\emph{Chord.} Choose $g_x\in\Lk(x)$ other than $\inv{e_i}$ and $e_{i+1}$, and $g_y\in\Lk(y)$ other than $\inv{e_{i'}}$ and $e_{i'+1}$ (here and below we avoid at most two of the at least $3$ outgoing edges at a vertex), and let $x'$ and $y'$ be the terminal vertices of $g_x$ and $g_y$.

\textbf{Case: $x'\ne y'$.} Let $[x',y']$ be a geodesic from $x'$ to $y'$, with first edge $g_1$ and last edge $g_2$; choose $g_3\in\Lk(x')-\{\inv{g_x},g_1\}$ and $g_4\in\Lk(y')-\{\inv{g_y},\inv{g_2}\}$, and put
\[
\eta\coloneqq g_x\,\gamma_{x'}(g_3)\,[x',y']\,\gamma_{y'}(g_4)\,\inv{g_y},
\]
where $\gamma_{x'}(g_3)$ and $\gamma_{y'}(g_4)$ are the based loops constructed above, at $x'$ and $y'$, which start with $g_3$ and $g_4$ and end with $\inv{g_3}$ and $\inv{g_4}$. The constituent paths are non-backtracking, and at each junction the outgoing edge is not the reverse of the incoming one: $g_3\ne\inv{g_x}$, $g_1\ne g_3$, $g_4\ne\inv{g_2}$ and $\inv{g_y}\ne g_4$.

\textbf{Case: $x'=y'$.} Choose $g_3\in\Lk(x')-\{\inv{g_x},\inv{g_y}\}$ and put $\eta\coloneqq g_x\,\gamma_{x'}(g_3)\,\inv{g_y}$. The constituent paths are non-backtracking, and at the junctions $g_3\ne\inv{g_x}$ and $\inv{g_y}\ne g_3$.

In both cases $\eta$ is non-backtracking; its first edge $g_x$ is neither $\inv{e_i}$ nor $e_{i+1}$, and its last edge $\inv{g_y}$ is neither $e_{i'}$ nor $\inv{e_{i'+1}}$, since $g_y$ is neither $\inv{e_{i'}}$ nor $e_{i'+1}$. Finally, $L\ge\frac c2\log n$ gives $4k\le\frac8{c\log2}L+12$, so $|\eta|\le2+4k+d_0L\le(d_0+\frac8{c\log2}+14)L\le(\lambda-4)L/2$ by~\eqref{eq:epsone}, since $L\ge1$.
\end{proof}

From now on we assume that $L\ge3$, that $\girth(\Gamma_\Phi)\ge L$, and that every component of $\Gamma_\Phi$ satisfies the hypotheses of Lemma~\ref{lem:chords}, as on the event of Section~\ref{ss:globalproof}. We identify $Q_o$ (Lemma~\ref{lem:stars}(c)) with a regular $|\bd f|$-gon in $\R^2$ whose vertices $u_0,\dots,u_{|\bd f|-1}$ occur in positive order, with $\xi_i$ the edge from $u_{i-1}$ to $u_i$. Positions $i$ on $\bd Q_o$ are the vertices $u_i$.

\begin{figure}[htbp]
\centering
\includegraphics{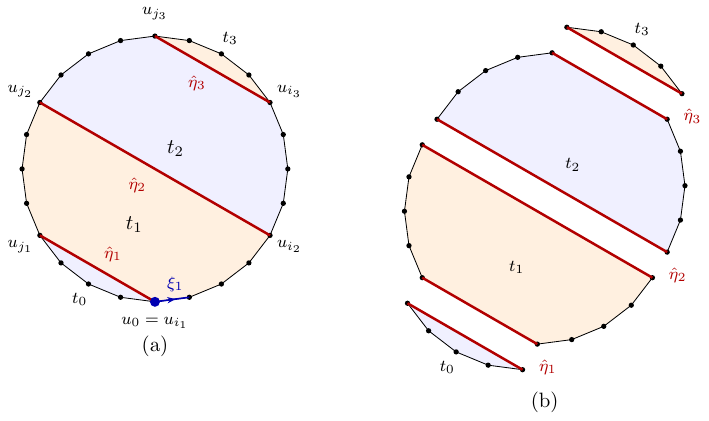}
\caption{(a) The substars $t_0,\dots,t_3$ of a star $f$ with $|\bd f|>4L$, cut out of the polygon $Q_o$ by the segments $\hat\eta_k$ from $u_{i_k}$ to $u_{j_k}$ (Definition~\ref{def:substars}); positions start at $u_0=u_{i_1}$ (large dot), where the first facet $\xi_1$ begins. (b) The substar decomposition of $f$: consecutive substars $t_{k-1},t_k$ share the segment $\hat\eta_k$, drawn pulled apart (Definition~\ref{def:chain}).}\label{fig:chain}
\end{figure}

\begin{definition}[Substars]\label{def:substars}
The \emph{substars} of $f$ are closed polygons $t_0,\dots,t_{N_f}$ contained in the polygon $Q_o$, so they are subsets of the model disk $Q_o$ of the star, not cells of $D$; the map $\phi_o$ carries them into the closure of $f$ in $D$. They are cut out of $Q_o$ by $N_f$ chords, as follows (Figure~\ref{fig:chain}(a)). If $|\bd f|\le4L$, there are no chords: put $N_f\coloneqq 0$ and $t_0\coloneqq Q_o$, the whole polygon. If $|\bd f|>4L$, the number of chords is $N_f\coloneqq \lceil |\bd f|/(4L)\rceil$; for $1\le k\le N_f$ put
\[
i_k\coloneqq \Bigl\lfloor\frac{(k-1)|\bd f|}{2N_f}\Bigr\rfloor,\qquad j_k\coloneqq \Bigl\lfloor\frac{(2N_f-k)|\bd f|}{2N_f}\Bigr\rfloor.
\]
 For each $k$ choose a chord $\eta_k$ from position $i_k$ to position $j_k$ with $|\eta_k|\le(\lambda-4)L/2$ (Lemma~\ref{lem:chords}). Let $\hat\eta_k$, the chord $\eta_k$ drawn in $Q_o$, be the straight segment from $u_{i_k}$ to $u_{j_k}$ in $Q_o$, subdivided into $|\eta_k|$ edges labeled so that $\hat\eta_k$, read from $u_{i_k}$, spells $\ell(\eta_k)$. The \emph{stretch} from $u_i$ to $u_{i'}$ consists of the edges $\xi_{i+1},\dots,\xi_{i'}$ of $\bd Q_o$. The segments $\hat\eta_1,\dots,\hat\eta_{N_f}$ cut $Q_o$ into the $N_f+1$ closed polygons $t_0$, bounded by the stretch of $\bd Q_o$ from $u_{j_1}$ to $u_{i_1}$ and by $\hat\eta_1$; $t_k$ for $1\le k\le N_f-1$, bounded by $\hat\eta_k$, $\hat\eta_{k+1}$ and the stretches from $u_{i_k}$ to $u_{i_{k+1}}$ and from $u_{j_{k+1}}$ to $u_{j_k}$; and $t_{N_f}$, bounded by $\hat\eta_{N_f}$ and the stretch from $u_{i_{N_f}}$ to $u_{j_{N_f}}$.
\end{definition}

\begin{definition}[Substar decomposition of a star]\label{def:chain}
The \emph{substar decomposition} of $f$ is the decomposition of $Q_o$ into its substars $t_0,\dots,t_{N_f}$ (Definition~\ref{def:substars}) along the chords $\hat\eta_1,\dots,\hat\eta_{N_f}$ (Figure~\ref{fig:chain}(b)); if $|\bd f|\le4L$, it is the single substar $t_0=Q_o$.
\end{definition}

The next lemma says that cutting $Q_o$ along the segments $\hat\eta_k$ cuts the closed path $\gamma_f$ into shorter closed paths of $\Gamma_\Phi$, one along the boundary of each substar, and that gluing consecutive substars back together gives closed paths again. In Section~\ref{ss:tiled} the shorter paths become the relators of a new presentation, and the glued paths become the traces of new stars. For an interval $J=\{k_1,\dots,k_2\}$ of $\{0,\dots,N_f\}$ let $Q_J$ be the union of the substars $t_k$, $k\in J$, a convex polygon by Lemma~\ref{lem:cutstar}(b) below, and let $\gamma_J$ be the closed path in $\Gamma_\Phi$ obtained by reading $\bd Q_J$ positively and replacing each edge $\xi_i$ by $e_i$ and each chord $\hat\eta_k$, read from $u_{i_k}$, by $\eta_k$. It has length $|\bd Q_J|$. In particular $\gamma_{\{0,\dots,N_f\}}=\gamma_f$, and $\gamma_{\{k\}}$ is the closed path read along the boundary of the substar $t_k$, of length $|\bd t_k|$.

\begin{lemma}[Cutting a star]\label{lem:cutstar}
Let $f$ be a star of $D$ with its substar decomposition. Cutting along the chords breaks the closed path $\gamma_f$ into the closed paths $\gamma_{\{0\}},\dots,\gamma_{\{N_f\}}$, one along each substar, and gluing consecutive substars back together gives closed paths again. Precisely:
\begin{enumerate}[(a)]
\item Consecutive substars meet exactly in a chord, $t_{k-1}\cap t_k=\hat\eta_k$ for $1\le k\le N_f$, and $t_k\cap t_{k'}=\emptyset$ for $|k-k'|\ge2$. Each facet of $f$ lies on exactly one substar, and each substar carries at least $L$ facets of $f$.
\item For every interval $J$ of $\{0,\dots,N_f\}$, $Q_J$ is a convex polygon, and $\gamma_J$ is a closed, cyclically non-backtracking path in $\Gamma_\Phi$.
\item For every interval $J$ of $\{0,\dots,N_f\}$,
\[
|J|L\le|\gamma_J|\le\sum_{k\in J}|\gamma_{\{k\}}|\le|J|\lambda L;
\]
in particular, $L\le|\bd t_k|\le\lambda L$ for every substar $t_k$.
\end{enumerate}
\end{lemma}

\begin{proof}
(a) \textbf{Case: $|\bd f|\le4L$.} Then $N_f=0$, and the only substar $t_0=Q_o$ carries all $|\bd f|\ge\girth(\Gamma_\Phi)\ge L$ facets of $f$ (Definition~\ref{def:facets}).

\textbf{Case: $|\bd f|>4L$.} Then $N_f=\lceil|\bd f|/(4L)\rceil\ge2$, since $|\bd f|/(4L)>1$, and the ceiling satisfies $|\bd f|/(4L)\le N_f<|\bd f|/(4L)+1=(|\bd f|+4L)/(4L)$. Hence
\begingroup\tagsright
\begin{align}
\frac{|\bd f|}{2N_f}&\le\frac{|\bd f|}{2|\bd f|/(4L)}=2L,\tag{1}\label{eq:stretch1}\\
\frac{|\bd f|}{2N_f}&>\frac{|\bd f|}{2(|\bd f|+4L)/(4L)}=\frac{2L|\bd f|}{|\bd f|+4L}\tag{2}\label{eq:stretch2}\\
&>\frac{2L|\bd f|}{2|\bd f|}=L.\tag{3}\label{eq:stretch3}
\end{align}
\endgroup
So $L<|\bd f|/(2N_f)\le2L$.

The numbers $i_1,\dots,i_{N_f},j_{N_f},\dots,j_1$ are $\lfloor m|\bd f|/(2N_f)\rfloor$ for $m=0,1,\dots,2N_f-1$, in this order. The differences between consecutive ones, and $|\bd f|-j_1+i_1=|\bd f|-\lfloor|\bd f|-|\bd f|/(2N_f)\rfloor=\lceil |\bd f|/(2N_f)\rceil$, lie in $\{\lfloor |\bd f|/(2N_f)\rfloor,\lceil |\bd f|/(2N_f)\rceil\}$, since $\lfloor x+y\rfloor-\lfloor x\rfloor\in\{\lfloor y\rfloor,\lceil y\rceil\}$ for all real $x,y$. Since $L<|\bd f|/(2N_f)\le2L$ and $L$ and $2L$ are integers, they lie between $L$ and $2L$. So these numbers increase from $i_1=0$ to $j_1<|\bd f|$, and the vertices $u_{i_1},\dots,u_{i_{N_f}},u_{j_{N_f}},\dots,u_{j_1}$ cut $\bd Q_o$ into $2N_f$ stretches, each with between $L$ and $2L$ edges. For $k<k'$ the endpoints of $\hat\eta_{k'}$ lie strictly between those of $\hat\eta_k$. So the segments $\hat\eta_k$ are pairwise disjoint and cut $Q_o$ into the convex polygons $t_0,\dots,t_{N_f}$, which meet as stated. The stretches partition the facets of $f$, and each stretch lies on exactly one substar: one stretch on each of $t_0$ and $t_{N_f}$, and two on each other substar. So each facet lies on exactly one substar, and each substar carries at least $L$ facets.

(b) $Q_J$ is $Q_o$ or the part of $Q_o$ cut off by one or two of the segments $\hat\eta_k$, so it is convex. The path $\gamma_J$ consists of stretches of $\gamma_f$ (all of $\gamma_f$ if $J=\{0,\dots,N_f\}$), which is cyclically non-backtracking by Lemma~\ref{lem:stars}(b), and of chords or their reverses, which are non-backtracking. So $\gamma_J$ can backtrack only at a junction $y_i$ of a stretch and a chord. There the stretch uses $e_i$ or $e_{i+1}$, while the chord, read in either direction, uses an edge at $y_i$ different from both, by Definition~\ref{def:chords}. So $\gamma_J$ is cyclically non-backtracking.

(c) The facets carried by the substars of $J$ are edges of $\bd Q_J$, and $\gamma_J$ traverses one edge of $\Gamma_\Phi$ for each edge of $\bd Q_J$; so $|\gamma_J|=|\bd Q_J|\ge|J|L$ by~(a). By~(a), each edge of $\bd Q_J$ is an edge of exactly one substar of $J$, so $|\bd Q_J|\le\sum_{k\in J}|\bd t_k|=\sum_{k\in J}|\gamma_{\{k\}}|$. Finally, $|\bd t_k|\le\lambda L$ for every substar.

\textbf{Case: $|\bd f|\le4L$.} The only substar has $|\bd t_0|=|\bd f|\le4L\le\lambda L$.

\textbf{Case: $|\bd f|>4L$.} A substar is bounded by at most two stretches, of at most $2L$ edges each, and at most two segments $\hat\eta_k$, of at most $(\lambda-4)L/2$ edges each (Definition~\ref{def:substars}); so $|\bd t_k|\le4L+(\lambda-4)L=\lambda L$.
\end{proof}

\subsection{Substar disks}\label{ss:tiled}

Let $\cR_\lambda$ be the set of labels of the closed, cyclically non-backtracking paths of length at most $\lambda L$ in $\Gamma_\Phi$, a finite set closed under cyclic permutation and inversion.

Let $\mathfrak D$ be the set of planar or spherical $T$-diagrams without root face and with at least one face. A \emph{substar decomposition} $D^*$ of $D\in\mathfrak D$ is obtained by choosing a substar decomposition of every star $f=\St(o)$ (Definition~\ref{def:chain}) and replacing the cells of $\St(o)$ by the $\phi_o$-images of the open substars and of the open edges and interior vertices of the chords $\hat\eta_k$. By Lemma~\ref{lem:stars}(c) this is a cell structure on the same space as $D$; its $2$-cells are the substars, the substar $t_k$ of $f$ being attached by $\phi_o|_{\bd t_k}$. With the chord edges labeled as in Definition~\ref{def:substars}, and each substar marked at a vertex and oriented positively, $D^*$ is a diagram over $\langle S\mid\cR_\lambda\rangle$, because the boundary of $t_k$, read positively, spells the label of $\gamma_{\{k\}}$, a closed, cyclically non-backtracking path of length at most $\lambda L$ by Lemma~\ref{lem:cutstar}(b),(c). The diagram $D^*$ is $0$-hole and maybe filamentous, with the same boundary word as $D$, if $D$ is, and spherical if $D$ is. By Lemma~\ref{lem:cutstar}(a), every facet of $D$ lies on exactly one substar, and a chord edge lies on exactly the two consecutive substars of one star that contain it. For a set $\mathcal T$ of substars put $\per(\mathcal T)\coloneqq \sum_{t\in\mathcal T}|\bd t|$, and for a complex $Y$ whose $2$-cells are substars write $\per(Y)$ for $\per$ of the set of its substars. Then $\Dnorm\le \per(D^*)$.

A \emph{substar disk} is a subcomplex $Y$ of a substar decomposition $D^*$ of some $D\in\mathfrak D$ that is homeomorphic to a closed disk. It is a union of closed substars, since a subcomplex homeomorphic to a closed disk is the union of the closed $2$-cells it contains. If $D$ is spherical, then $Y\ne S^2$, and we view $Y$ in $\R^2$ by stereographic projection from a point of $S^2-Y$. Thus $Y$ is a diagram over $\langle S\mid\cR_\lambda\rangle$, and a subdisk of a substar disk is a substar disk.

The next proposition is a linear isoperimetric inequality for substar disks, proved in two steps. First, a substar disk $Y$ with boundedly many substars is turned back into a $T$-diagram by reversing the cutting of Lemma~\ref{lem:cutstar}: each maximal interval of substars of one star of $D$ lying in $Y$ is glued back into a single star, whose trace is the closed path $\gamma_J$, and Theorem~\ref{thm:local} applies to the result. Second, the local-global principle (Theorem~\ref{thm:localglobal}) extends the inequality to all substar disks.

\begin{proposition}[Substar disks]\label{prop:tiled}
Let $\lambda,\Lambda,\varepsilon_1$ be as in~\eqref{eq:epsone}. There is an integer $N$, not dependent on $n$, such that on the event of Theorem~\ref{thm:local} for $K=N$, $I=3N$ and $C=\lambda N$, every substar disk $Y$ satisfies $|\bd Y|\ge2\varepsilon_1\per(Y)$.
\end{proposition}

\begin{proof}
Put $K_0\coloneqq \Lambda\lambda L$, an integer with $K_0\ge10^{10}\lambda L$ by~\eqref{eq:epsone}, and $N\coloneqq 480\Lambda^2\lambda^2$, an integer not dependent on $n$.

\emph{Step 1: small substar disks.} Let $Y\subseteq D^*$, with $D\in\mathfrak D$, be a substar disk with at most $N$ substars; we show that $|\bd Y|>(\varepsilon/\lambda)\per(Y)$. For a star $f=\St(o)$ of $D$, the set of indices $k$ with $t_k\subseteq Y$ is a disjoint union of maximal intervals $J$ of $\{0,\dots,N_f\}$. We call them the \emph{components} of $Y$, the star $f$ being understood, and say that the substars $t_k$, $k\in J$, belong to $J$. Each component $J$ has the convex polygon $Q_J\subseteq Q_o$ and the closed path $\gamma_J$ (Lemma~\ref{lem:cutstar}(b)). Two consecutive substars of $f$ lying in $Y$ belong to the same component. Every substar of $Y$ belongs to exactly one component, so $Y$ has at most $N$ components.

The open polygon $\Int Q_J$ consists of the open substars $t_k$, $k\in J$, and of the open edges and interior vertices of the chords between consecutive substars belonging to $J$, all of which lie in $Y$. Since $\phi_o$ maps $\Int Q_o$ homeomorphically onto the open set $\St(o)$, it maps $\Int Q_J$ homeomorphically onto an open subset of $Y$, and these open subsets are disjoint for distinct components. In each $Q_J$ choose an interior point $o_J$ and join it by straight segments to all vertices of the cell structure of $\bd Q_J$, that is, the vertices $u_i$ in $Q_J$ and the subdivision vertices of the chords on $\bd Q_J$ (Figure~\ref{fig:recone}). Transporting these cell structures by the maps $\phi_o$ gives a cell structure $Y^*$ on $Y$, whose $2$-cells are the triangles spanned by the points $o_J$ and the edges of the circles $\bd Q_J$. Label the segment from $o_J$ to a vertex of $\bd Q_J$ at which $\gamma_J$ visits the vertex $x$ of $\Gamma_\Phi$ by $z_x$ toward $o_J$, and let the triangle over an edge of $\bd Q_J$ that corresponds to the edge $e$ of $\gamma_J$ bear $r_{e^+}$, marked at $o_J$ and oriented so that it lies over $e$. Then $Y^*$ is a $0$-hole, non-filamentous diagram over $\cP_\Phi$ with the same boundary word as $Y$, a word over $T$.

\begin{figure}[H]
\centering
\includegraphics{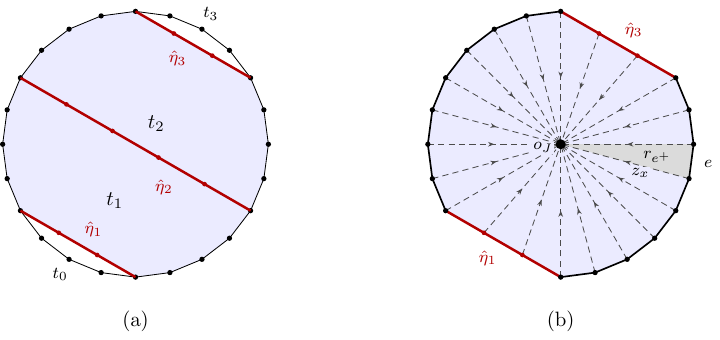}
\caption{(a)~A star $f$ of $D$ whose substars $t_1,t_2$ lie in $Y$ and $t_0,t_3$ do not: the component $J=\{1,2\}$ of $Y$ has the convex polygon $Q_J=t_1\cup t_2$ (shaded), bounded by two stretches of $\bd Q_o$ and the chords $\hat\eta_1,\hat\eta_3$. (b)~The cell structure of $Y^*$ on $Q_J$: the fan of triangles about $o_J$, with $Z$-edges (dashed) toward $o_J$; the triangle over the edge of $\bd Q_J$ corresponding to the edge $e$ of $\gamma_J$ from $x$ to $x'$ (shaded) bears $r_{e^+}$, and $\hat\eta_2$ is no longer an edge.}\label{fig:recone}
\end{figure}

The diagram $Y^*$ is reduced. Two triangles sharing a $Z$-edge are consecutive triangles of one fan, lying over consecutive edges $e,e'$ of $\gamma_J$. If they formed a reducible pair, they would bear the same relator, so $e'\in\{e,\inv e\}$, since $r_{e^+}$ determines $e^+$. This is impossible: $e'=e$ would make $e$ a loop, since $e'$ begins at the terminal vertex of $e$, whereas $\Gamma_\Phi$ has no loops; and $e'\ne\inv e$, since $\gamma_J$ is cyclically non-backtracking (Lemma~\ref{lem:cutstar}(b)). Let $e_0$ be a $T$-edge of $Y^*$ lying on two triangles. It is not a chord edge: a chord edge lies on only two consecutive substars of one star, and if both lie in $Y$, they belong to one component $J$ and the chord edge lies in $\phi_o(\Int Q_J)$. So $e_0$ is a $T$-edge of $D$ lying on two faces $\Pi,\Pi'$ of $D$, and the triangles of $Y^*$ on its two sides lie over $e_\Pi$ and $e_{\Pi'}$, which are distinct even up to orientation by Lemma~\ref{lem:stars}(d); so they bear different relators. So $Y^*$ is a $T$-diagram without root face.

By Lemma~\ref{lem:stars}, the stars of $Y^*$ are the fans about the points $o_J$, with traces $\gamma_J$; so $|\Stars(Y^*)|\le N$, fewer than $3N$ arcs by Lemma~\ref{lem:arcs}, and $\norm{Y^*}=\sum_J|\gamma_J|$, summed over the components $J$ of $Y$. By Lemma~\ref{lem:cutstar}(c), and since $|\gamma_{\{k\}}|=|\bd t_k|$, each component $J$ satisfies $|J|L\le|\gamma_J|\le\sum_{k\in J}|\bd t_k|\le|J|\lambda L\le\lambda|\gamma_J|$. Summing over the components, which partition the substars of $Y$, gives $L\le\norm{Y^*}\le \per(Y)\le\lambda NL$ and $\per(Y)\le\lambda\norm{Y^*}$. Theorem~\ref{thm:local} gives $|\bd Y|=|\bd Y^*|>\varepsilon\norm{Y^*}\ge(\varepsilon/\lambda)\per(Y)$.

\emph{Step 2: all substar disks.} Let $X_\lambda$ be the Cayley complex of $\langle S\mid\cR_\lambda\rangle$, the universal cover of its presentation complex. It is a simply connected combinatorial $2$-complex whose faces have at most $\lambda L$ edges. A substar disk $Y$ is simply connected and the boundary of each substar spells a relator, so mapping a vertex of $Y$ to a vertex of $X_\lambda$ extends to a label-preserving combinatorial map $\phi_Y\colon Y\to X_\lambda$~\cite[Ch.~V]{LS77}, a disk drawn in $X_\lambda$ with $\len(\phi_Y)=|\bd Y|$ and $\area(\phi_Y)=\sum_t|\bd t|^2$. Let $\mathsf P$ be the property of being of the form $\phi_Y$ for a substar disk $Y$. It passes to subdisks, since a subdisk of a substar disk is a substar disk and the restriction of a label-preserving map is label-preserving.

Every substar of $Y$ has between $L$ and $\lambda L$ edges, by Lemma~\ref{lem:cutstar}(c); so $L\,\per(Y)\le \area(\phi_Y)\le\lambda L\,\per(Y)$, and $Y$ has at most $\area(\phi_Y)/L^2$ substars. If $K_0^2/4\le \area(\phi_Y)\le480K_0^2$, then $Y$ has at most $480K_0^2/L^2=N$ substars, so Step~1 gives
\begin{align*}
|\bd Y|^2&>\Bigl(\frac\varepsilon\lambda \per(Y)\Bigr)^2\ge\Bigl(\frac\varepsilon{\lambda^2}\Bigr)^2\frac{\area(\phi_Y)}{L^2}\,\area(\phi_Y)\\
&\ge\Bigl(\frac\varepsilon{\lambda^2}\Bigr)^2\frac{K_0^2}{4L^2}\,\area(\phi_Y)=\Bigl(\frac{\varepsilon\Lambda}{2\lambda}\Bigr)^2\area(\phi_Y)\ge2\cdot10^{14}\area(\phi_Y),
\end{align*}
where the inequalities after the first use $\per(Y)\ge \area(\phi_Y)/(\lambda L)$, $\area(\phi_Y)\ge K_0^2/4$ and $\varepsilon\Lambda/\lambda\ge10^{10}$ (by~\eqref{eq:epsone}), in this order. So Theorem~\ref{thm:localglobal} applies with $\ell=\lambda L$ and $K=K_0$: if $\area(\phi_Y)\ge K_0^2$, then
\[
|\bd Y|\ge\frac{\area(\phi_Y)}{10^4K_0}\ge\frac{L\,\per(Y)}{10^4\Lambda\lambda L}=2\varepsilon_1\per(Y).
\]
If $\area(\phi_Y)<K_0^2$, then $Y$ has fewer than $K_0^2/L^2\le N$ substars, and Step~1 gives $|\bd Y|>(\varepsilon/\lambda)\per(Y)\ge2\varepsilon_1\per(Y)$, since $10^4\Lambda\ge1/\varepsilon$ by~\eqref{eq:epsone}.
\end{proof}

\subsection{Proof of Theorem~\ref{thm:global}}\label{ss:globalproof}

Let $N$ be as in Proposition~\ref{prop:tiled}. Let $\mathcal E_n$ be the intersection of the events of Lemma~\ref{lem:expansion} and of Theorem~\ref{thm:local} for $K=N$, $I=3N$ and $C=\lambda N$; then $\mu_n(\mathcal E_n)\to1$. Let $n$ be large, so that $L\ge\max\{3,\frac c2\log n\}$, and let $\Phi\in \mathcal E_n$. By Lemma~\ref{lem:expansion}(b) and \hyperlink{H2}{(H2)}, every component of $\Gamma_\Phi$ satisfies the hypotheses of Lemma~\ref{lem:chords}. Since moreover $\girth(\Gamma_\Phi)\ge L\ge3$ (Section~\ref{ss:girth}), every $D\in\mathfrak D$ has substar decompositions and Proposition~\ref{prop:tiled} applies. Let $D\in\mathfrak D$ and fix a substar decomposition $D^*$.

\textbf{Case: $D$ is planar.} Then $D^*$ is a $0$-hole, maybe filamentous, diagram with the same boundary word as $D$ and at least one face. Let $Y_1,\dots,Y_k$ be as in Lemma~\ref{lem:diskcomp} for $Y=D^*$. They are substar disks, and every substar lies in exactly one of them; so Lemma~\ref{lem:diskcomp}, Proposition~\ref{prop:tiled} and $\Dnorm\le \per(D^*)$ give
\[
|\bd D|\ge\sum_j|\bd Y_j|\ge2\varepsilon_1\sum_j\per(Y_j)=2\varepsilon_1\per(D^*)\ge2\varepsilon_1\Dnorm>\varepsilon_1\Dnorm.
\]

\textbf{Case: $D$ is spherical.} We show that this is impossible. Let $t_0$ be a substar of $D^*$ and $Y\coloneqq S^2-\Int t_0$, where $\Int t_0$ is the open $2$-cell, an open disk. By Alexander duality, the subcomplex $Y$ is connected. Under projection from a point of $\Int t_0$, the complex $Y$, with the cells and labels of $D^*$ other than $t_0$, is a $0$-hole, maybe filamentous, diagram over $\langle S\mid\cR_\lambda\rangle$, whose boundary word is read along $\bd t_0$: an edge with $t_0$ on one side is read once, and an edge with $t_0$ on both sides is a filament of $Y$, read twice. So $|\bd Y|=|\bd t_0|\le\lambda L$ by Lemma~\ref{lem:cutstar}(c). If $Y$ has no face, then $\per(D^*)=|\bd t_0|$. Otherwise let $Y_1,\dots,Y_k$ be as in Lemma~\ref{lem:diskcomp} for $Y$. They are substar disks, and every substar other than $t_0$ lies in exactly one of them, so by Lemma~\ref{lem:diskcomp} and Proposition~\ref{prop:tiled}
\[
\lambda L\ge|\bd Y|\ge\sum_j|\bd Y_j|\ge2\varepsilon_1\sum_j\per(Y_j)=2\varepsilon_1\bigl(\per(D^*)-|\bd t_0|\bigr).
\]
In both cases $\Dnorm\le \per(D^*)\le\lambda L(1+1/(2\varepsilon_1))=(\lambda+10^4\Lambda\lambda^2)L\le NL$ by~\eqref{eq:epsone}, since $\Lambda\ge10^{10}$. Every star has at least $\girth(\Gamma_\Phi)\ge L$ facets (Definition~\ref{def:facets}), so $|\Stars(D)|\le N$, and it has fewer than $3N$ arcs by Lemma~\ref{lem:arcs}. Since $L\le\Dnorm\le NL\le\lambda NL$, Theorem~\ref{thm:local} gives $\free(D)>\varepsilon\Dnorm>0$, whereas $\free(D)=0$ because $D$ is spherical (Definition~\ref{def:facets}). \qed

\section{Proof of Theorem A}\label{sec:proofs}

This section deduces \hyperlink{thmA}{Theorem~A} from the isoperimetric inequalities of Sections~\ref{sec:local} and~\ref{sec:global}. We recall its statement.

\begin{theoremA}[Hyperbolicity, asphericity and root separation]\hypertarget{thmA}{}
If the parameters $\boldsymbol\pi$ and~$c$ in the model $\Mod(\boldsymbol\pi,c)$ satisfy~$\Hcond$, then there is $\varepsilon_1=\varepsilon_1(\boldsymbol\pi,c)>0$ such that, w.o.p.\ as $n\to\infty$, the random group $G_\Phi$ of the model has the following properties:
\begin{enumerate}[(1)]
\item every word $v$ over $T$ with $v=1$ in $G_\Phi$ is a product in the free group $F(S)$ of at most $|v|/\varepsilon_1$ conjugates of relators; in particular $G_\Phi$ is hyperbolic;
\item no nonempty cyclically reduced word of length at most $\varepsilon_1\lfloor c\log n\rfloor$ is trivial in $G_\Phi$; in particular $G_\Phi\ne1$;
\item $X_\Phi$ is aspherical, hence a finite two-dimensional $K(G_\Phi,1)$, and $G_\Phi$ is torsion-free and non-elementary hyperbolic.
\end{enumerate}
Moreover, if for each admissible $n$ a vertex $x_0\in V_n$, the \emph{root}, is fixed in advance, independently of~$\Phi$, then w.o.p.\ as $n\to\infty$:
\begin{enumerate}[(1)]
\setcounter{enumi}{3}
\item the label of every path in $\Gamma_\Phi$ from $x_0$ to a different vertex is nontrivial in $G_\Phi$.
\end{enumerate}
The same holds, with the same $\varepsilon_1$, if $\lfloor c\log n\rfloor$ is replaced by integers $L_n$ with $c\log n-C_0\le L_n\le c\log n$ for a constant $C_0\ge0$, both in the definition of $\mu_n$ and in~\textup{(2)}.
\end{theoremA}

The threshold $L$ enters Sections~\ref{sec:estimates}--\ref{sec:proofs} only through the conditioning $\girth(\Gamma_\Phi)\ge L$ and the inequalities $\frac c2\log n\le L\le c\log n$, which hold for large $n$. They also hold for the integers $L_n$ of the last assertion, so the proof below gives it as well.

\subsection{Proof of Theorem A(1) and (2)}\label{ss:proofA12}

Let $n$ be large and $\Phi$ in the event of Theorem~\ref{thm:global}, which has probability tending to $1$; then $\girth(\Gamma_\Phi)\ge L\ge3$.

(1) Let $v$ be a word over $T$ with $v=1$ in $G_\Phi$. By Proposition~\ref{prop:cone}(a), (vK) and (Min), there is a reduced $0$-hole, maybe filamentous, diagram $D$ over $\cP_\Phi$ with boundary word $v$, so $|\bd D|=|v|$. Since each face has exactly one facet, Theorem~\ref{thm:global} gives $|D|=\Dnorm<|v|/\varepsilon_1$ if $D$ has a face. By (vK), $v$ is a product in $F(S\cup Z)$ of at most $|v|/\varepsilon_1$ conjugates of relators of $\cP_\Phi$ and their inverses, and applying the map $\Upsilon$ of the proof of Proposition~\ref{prop:cone}, which fixes $v$, makes it a product in $F(S)$ of at most $|v|/\varepsilon_1$ conjugates of elements of $\cR_\Phi$ and their inverses. Thus $G_\Phi$ is hyperbolic since it satisfies a linear isoperimetric inequality~\cite[\S2.3]{Gro87}. This does not use the hyperbolicity of $G_{\cP}$ (Section~\ref{ss:triangular}): Theorem~\ref{thm:global} bounds only diagrams whose boundary words are words over $T$, and $\Upsilon$ turns this bound into a linear isoperimetric inequality for the finite presentation $\langle S\mid\cR_\Phi\rangle$ of $G_\Phi$.

(2) Let $v$ be nonempty, cyclically reduced and trivial in $G_\Phi$, and let $D$ be as in~(1). A $0$-hole diagram without faces is a tree, whose boundary word is freely trivial, unlike $v$; so $D$ has a star, which has at least $L$ facets by Lemma~\ref{lem:stars}(b). Hence $|v|=|\bd D|>\varepsilon_1\Dnorm\ge\varepsilon_1L$. In particular, since $\varepsilon_1L\ge1$ for large $n$, no generator is trivial and $G_\Phi\ne1$. \qed

\subsection{Proof of Theorem A(3)}

Let $\Phi$ be as in Section~\ref{ss:proofA12}.

\emph{Asphericity.} Let $q\colon X_\Phi\to X_{\cP}$ be the map of Section~\ref{ss:triangular}, which identifies the vertices of $X_\Phi$; it maps each open edge and each open $2$-cell homeomorphically onto one of $X_{\cP}$, and it is bijective on edges and on $2$-cells. A \emph{spherical diagram over $X_\Phi$} is a combinatorial map $f$ from a cell structure on $S^2$ to $X_\Phi$, and a \emph{reducible pair} of $f$ is a pair of faces mapped onto the same $2$-cell as mirror images across a common edge. Then $q\circ f$ is a spherical diagram over $\cP_\Phi$ with the same faces. Since $\girth(\Gamma_\Phi)\ge3$, the three letters of each relator are distinct (Section~\ref{sec:diagrams}), so a reducible pair of $q\circ f$ is a pair of faces mapped onto the same $2$-cell of $X_{\cP}$ as mirror images across a common edge. Since $q$ is injective on open $2$-cells, $f$ maps these faces onto the same triangle as mirror images, so they form a reducible pair of $f$. By Theorem~\ref{thm:global}, no spherical diagram over $\cP_\Phi$ with at least one face is reduced. Hence every spherical diagram over $X_\Phi$ with at least one face has a reducible pair; that is, $X_\Phi$ is diagrammatically reducible, so $\pi_2(X_\Phi)=0$ by Gersten's theorem~\cite{Ger87}. The universal cover $\tilde X$ is a simply connected $2$-complex with $H_2(\tilde X)\cong\pi_2(X_\Phi)=0$, so it is contractible by the Hurewicz and Whitehead theorems, and $X_\Phi$ is a $K(G_\Phi,1)$ by Proposition~\ref{prop:cone}(b).

\emph{Torsion.} Since $X_\Phi$ is a finite $2$-dimensional $K(G_\Phi,1)$, the group $G_\Phi$ has finite cohomological dimension, so it is torsion-free~\cite[Ch.~VIII,~\S2]{Bro82}.

\emph{Non-elementarity.} The group $G_\Phi$ is hyperbolic and nontrivial by \hyperlink{thmA}{Theorem~A}(1) and~(2), and torsion-free, hence infinite. If it had an infinite cyclic subgroup of finite index $k$, the corresponding $k$-sheeted cover of $X_\Phi$ would be a finite $K(\Z,1)$, hence homotopy equivalent to $S^1$~\cite[Theorem~1B.8]{Hat02}, and its Euler characteristic $k\chi(X_\Phi)$ would vanish. But $X_\Phi$ has at least two vertices, $m+n$ edges and $|E(\Gamma_\Phi)|$ triangles, and $2|E(\Gamma_\Phi)|=\sum_x|\tau_n(x)|\ge3n$ by~\hyperlink{H2}{(H2)}. So $\chi(X_\Phi)\ge2-m+n/2>0$ for large $n$. Hence $G_\Phi$ is not virtually cyclic, that is, non-elementary. \qed

\begin{remark}
The isoperimetric constant $1/\varepsilon_1$ depends only on $\boldsymbol\pi$ and $c$, but the relators in $\cR_\Phi$ have length at least $\girth(\Gamma_\Phi)\ge L$ (and, for breadth-first spanning trees, $O(L)$ by Lemma~\ref{lem:expansion}(b)), so the argument gives no hyperbolicity constant uniform in $n$.
\end{remark}

\subsection{Proof of Theorem A(4)}\label{ss:proofA4}

The idea here is to show that any path from $x_0$ to a vertex $y\ne x_0$ with a trivial label will give a diagram for $z_y^{-1}z_{x_0}$ over the presentation $\cP_\Phi$ that can be glued into a spherical diagram over $\cP_\Phi^+$, and to derive a contradiction there.

With $d_0$ as in Lemma~\ref{lem:expansion}, put $K\coloneqq \lfloor d_0(1+1/\varepsilon_1)\rfloor+1$, so that $d_0(1+1/\varepsilon_1)<K$. Let $n$ be large, and let $\Phi$ lie in the events of Lemma~\ref{lem:expansion}, of Theorem~\ref{thm:global}, and of Theorem~\ref{thm:local} for the root $x_0$ and $(K,I,C)=(K,3K,K)$; their intersection has probability tending to $1$, and $\girth(\Gamma_\Phi)\ge L\ge3$. Suppose, for the sake of contradiction, that the label of some path from $x_0$ to a vertex $y\ne x_0$ is trivial in $G_\Phi$.

\emph{A diagram for $z_y^{-1}z_{x_0}$.} Let $\gamma=e_1\cdots e_d$ be a geodesic from $x_0$ to $y$; then $1\le d\le d_0L$ by Lemma~\ref{lem:expansion}(b). The labels of $\gamma$ and of the given path differ by the label of a cycle, so $\ell(\gamma)=1$ in $G_\Phi$. By Proposition~\ref{prop:cone}(a), (vK) and (Min), $\ell(\gamma)$ is the boundary word of a reduced $0$-hole, maybe filamentous, diagram over $\cP_\Phi$, and by Theorem~\ref{thm:global} such a diagram has at most $d/\varepsilon_1$ faces. So, by (vK), $\ell(\gamma)$ is a product in the free group $F(S\cup Z)$ of at most $d/\varepsilon_1$ conjugates of relators of $\cP_\Phi$ and their inverses. By~\eqref{eq:telescope}, $z_{x_0}^{-1}\ell(\gamma)z_y=r_{e_1}\cdots r_{e_d}$ in $F(S\cup Z)$, so
\[
z_y^{-1}z_{x_0}=\bigl(z_y^{-1}\ell(\gamma)z_y\bigr)\,(r_{e_1}\cdots r_{e_d})^{-1}
\]
is a product of at most $d(1+1/\varepsilon_1)\le d_0(1+1/\varepsilon_1)L$ conjugates of relators of $\cP_\Phi$ and their inverses. By (vK) and (Min), $z_y^{-1}z_{x_0}$ is the boundary word of a reduced $0$-hole, maybe filamentous, diagram $D$ over $\cP_\Phi$ with at most $d_0(1+1/\varepsilon_1)L$ faces.

\emph{Closing up.} A filament would be read twice along the boundary path of $D$, which has length $2$, and then $z_y^{-1}z_{x_0}$ would be freely trivial. So $D$ has no filament, its boundary path consists of two distinct edges, and every edge of $D$ lies on a face; in particular $D$ has a face. Let $Y_1,\dots,Y_k$ be as in Lemma~\ref{lem:diskcomp} for $Y=D$. Each edge of the boundary circle of each $Y_j$ has a face on one side only, since a face on its other side would be adjacent to a face of $Y_j$; so it is one of the two boundary edges of $D$. Moreover $\sum_j|\bd Y_j|\le2$ by Lemma~\ref{lem:diskcomp}. No $Y_j$ is bounded by a single edge. Otherwise its boundary word would be some $z_x^{\pm1}$, which would represent $1$ in $G_{\cP}$ by (vK), whereas the homomorphism $F(S\cup Z)\to\Z$ sending $S$ to $0$ and $Z$ to $1$ kills the relators of $\cP_\Phi$ but not $z_x$. Hence $k=1$, and $D=Y_1$ is a closed disk bounded by the two boundary edges of $D$. Gluing a face with boundary labeled by $z_y^{-1}z_{x_0}$ along the boundary circle of $D$ gives a spherical diagram $\hat D$ over $\cP_\Phi^+$ with exactly one root face. It is reduced, since $D$ is and no other face bears $z_y^{-1}z_{x_0}$; so it is a $T$-diagram. Its triangles are the faces of $D$, so $\norm{\hat D}\le d_0(1+1/\varepsilon_1)L$ by Definition~\ref{def:facets}.

\emph{A second star.} Let $f_0=\St(o)$ be the root star of $\hat D$. By Lemma~\ref{lem:stars}(b), its trace is a non-backtracking path of positive length, so $\bd_o$, which reads $\ell(\gamma_o)$, reads a nonempty reduced word, since $\Gamma_\Phi$ is immersed. Suppose that $f_0$ is the only star of $\hat D$. Every point of $S^2$ lies in a closed face, and every vertex of a face other than its apex lies in the core $\hat D_T$ of the $T$-skeleton of $\hat D$ (Lemma~\ref{lem:stars}(b)); so $S^2$ is the union of $\hat D_T$ and the stars of $\hat D$, and $\hat D_T=S^2-f_0$. Since $f_0$ is an open disk (Lemma~\ref{lem:stars}(c)), Alexander duality gives $\tilde H^0(\hat D_T)\cong\tilde H_1(f_0)=0$ and $\tilde H^1(\hat D_T)\cong\tilde H_0(f_0)=0$. So $\hat D_T$ is a tree, and the closed path $\bd_o$ in it reads a freely trivial word, a contradiction. Hence $\hat D$ has a star other than $f_0$, which has at least $\girth(\Gamma_\Phi)\ge L$ facets by Lemma~\ref{lem:stars}(b).

\emph{Conclusion.} Thus $L\le\norm{\hat D}\le d_0(1+1/\varepsilon_1)L<KL$. The stars of $\hat D$ other than $f_0$ have at least $L$ facets each, so there are fewer than $K$ of them, and $|\Stars(\hat D)|\le K$. By Lemma~\ref{lem:arcs}, $\hat D$ has fewer than $3K$ arcs. So Theorem~\ref{thm:local} gives $\free(\hat D)>\varepsilon\norm{\hat D}>0$, whereas $\free(\hat D)=0$ since $\hat D$ is spherical (Definition~\ref{def:facets}), a contradiction. \qed

\section{Non-uniform measures}\label{sec:general}

We extend \hyperlink{thmA}{Theorem~A} to the models $\Mod(\boldsymbol\pi,c,\bnu)$, in which the configuration is drawn from probability measures on $\Omega_n$ that need not be uniform, among them the measure on bipartite configurations used in~\cite{Iva26}.

\subsection{Prescription kernels and Theorem B}\label{ss:kernels}

Let $c>0$ and $L\coloneqq\lfloor c\log n\rfloor$. Let $\bnu=(\nu_n)$ be a sequence of probability measures, $\nu_n$ on $\Omega_n$ for each admissible~$n$, and let $\nu_n^c$ be $\nu_n$ conditioned on $\girth(\Gamma_\Phi)\ge L$, when this event has positive $\nu_n$-probability. The labeled configuration model $\Mod(\boldsymbol\pi,c,\bnu)$ is defined as $\Mod(\boldsymbol\pi,c)$, with $\nu_n^c$ in place of~$\mu_n$: its random group on $n$ vertices is $G_\Phi$, where $\Phi$ has the distribution~$\nu_n^c$, and an event holds w.o.p.\ if its $\nu_n^c$-probability tends to~$1$ as $n\to\infty$ through admissible values. For the uniform measures $\nu_n=\tP$ it is the model $\Mod(\boldsymbol\pi,c)$.

Recall that $\mu_n$ is the uniform probability measure on the configurations $\Phi\in\Omega_n$ with $\girth(\Gamma_\Phi)\ge L$ (Section~\ref{ss:girth}). Apart from its existence (Lemma~\ref{lem:girth-exists}), the proof of \hyperlink{thmA}{Theorem~A} uses $\mu_n$ only through Lemma~\ref{lem:cond-presc}, which bounds the probability that prescriptions $(x_j,s_j,y_j)$ hold by products of the numbers $1/|V_{s_j}(x_j)|$. A measure that forbids some matchings needs other weights. For instance, the measure on bipartite configurations used in~\cite{Iva26} never matches two vertices in the same half of a part, and it matches vertices in opposite halves with probability close to $2/|V_s(x)|$. Prescription kernels provide such weights.

\begin{definition}[Prescription kernels]\label{def:kernel}
A \emph{prescription kernel} $\kappa=(\kappa_n)$ assigns, for each admissible~$n$, to each prescription $(x,s,y)$ a weight $\kappa_n(x,s,y)\ge0$, which vanishes unless $x$ and $y$ lie in the same part. For $x,y\in V_n$ and $a\in T$, let $\kappa_n(x,a,y)$ be the weight of the prescription that holds exactly when $\Gamma_\Phi$ has an edge from $x$ to $y$ with label $a$, namely $(x,a,y)$ if $a\in S$ and $(y,\inv a,x)$ if $a\in S^{-1}$, provided that $x\in V_a$ and $y\in V_{\inv a}$; otherwise put $\kappa_n(x,a,y)\coloneqq 0$. The kernel has \emph{constant} $p_0>0$ if, for all large $n$:
\begin{itemize}
\item[\hypertarget{R1}{\textbf{(R1)}}] $\kappa_n(x,a,y)\le1/(p_0n)$ for all $x,y\in V_n$ and $a\in T$;
\item[\hypertarget{R2}{\textbf{(R2)}}] $\sum_{y\in V_b}\kappa_n(x,a,y)\le\eta_n\,w_{i(x)}(a,b)$ for all $x\in V_n$ and all $a,b\in T$ with $b\ne\inv a$, for a constant $\eta_n\ge1$ depending only on $n$.
\end{itemize}
Here $\eta_n\to1$ as $n\to\infty$, $i(x)$ is the index of the part containing~$x$, $w_i\coloneqq w_{\pi_i}$ (Definition~\ref{def:turn}), and $V_b$ is the set of vertices with outlabel~$b$.
\end{definition}

Condition~\hyperlink{R2}{(R2)} says that, weighted by $\kappa_n$, the vertices that can follow $x$ along an edge labeled $a$ have the outlabel $b$ with at most the turn probability $w_{i(x)}(a,b)$. In the proof of \hyperlink{thmB}{Theorem~B} it replaces the pair counts $|V^{(i)}_{\inv a}\cap V^{(i)}_b|=|V^{(i)}_a|\,w_i(a,b)$ used in Lemma~\ref{lem:embed}, and \hyperlink{R1}{(R1)} bounds the remaining factors.

We say that the parameters $\boldsymbol\pi$, $c$ and~$\bnu$ \emph{satisfy the condition~$\HcondB$} if $\boldsymbol\pi$ satisfies \textup{\hyperlink{H1}{(H1)}--\hyperlink{H3}{(H3)}}, $\nu_n(\girth(\Gamma_\Phi)\ge L)>0$ for all large admissible~$n$, and there is a prescription kernel $\kappa=(\kappa_n)$ with a constant $p_0>0$ such that:
\begin{itemize}
\item[\hypertarget{M1}{\textbf{(M1)}}] for all large $n$, any $q$ distinct prescriptions with $L\le q\le p_0n$ hold simultaneously with $\nu_n^c$-probability at most $(p_0n)^{-q}$;
\item[\hypertarget{M2}{\textbf{(M2)}}] for every $C'>0$ and all large $n$, any $q\le C'L$ distinct prescriptions $e_1,\dots,e_q$ hold simultaneously with $\nu_n^c$-probability at most $\eu^{\theta_n(C')L}\kappa_n(e_1)\cdots\kappa_n(e_q)$, for a constant $\theta_n(C')\ge0$ depending only on $n$ and $C'$, with $\theta_n(C')\to0$ as $n\to\infty$.
\end{itemize}
Condition~\hyperlink{M2}{(M2)} is a weighted form of the spread condition of Frankston, Kahn, Narayanan and Park~\cite[\S1]{FKNP21}, and~\hyperlink{M1}{(M1)} is that condition for $L\le q\le p_0n$.

\begin{theoremB}[Non-uniform measures]\hypertarget{thmB}{}
If the parameters $\boldsymbol\pi$, $c$ and~$\bnu$ in the model $\Mod(\boldsymbol\pi,c,\bnu)$ satisfy~$\HcondB$, then there is $\varepsilon_1>0$, depending only on $\boldsymbol\pi$, $c$ and the constant $p_0$ of~$\HcondB$, such that, w.o.p.\ as $n\to\infty$, the random group $G_\Phi$ of the model has properties \textup{(1)--(3)} of \hyperlink{thmA}{Theorem~A}. Moreover, if for each admissible $n$ a vertex $x_0\in V_n$, the \emph{root}, is fixed in advance, independently of~$\Phi$, then w.o.p.\ as $n\to\infty$ property~\textup{(4)} of \hyperlink{thmA}{Theorem~A} holds. The same holds, with the same $\varepsilon_1$, if $\lfloor c\log n\rfloor$ is replaced by integers $L_n$ with $c\log n-C_0\le L_n\le c\log n$ for a constant $C_0\ge0$, in the definition of $\nu_n^c$, in~$\HcondB$ and in~\textup{(2)}.
\end{theoremB}

For example, by Proposition~\ref{prop:blocks} below, the condition~$\HcondB$ holds for $c$ below an explicit constant and the following two measures, which lead to zero divisors in group algebras of torsion-free groups.
\begin{enumerate}[(i)]
\item The uniform measure $\nu_n=\tP$ on $\Omega_n$, with the kernel $\kappa_n(x,s,y)=1/|V_s(x)|$ for $x$ and $y$ in one part. Then $\nu_n^c=\mu_n$, so $\Mod(\boldsymbol\pi,c,\bnu)$ is the model $\Mod(\boldsymbol\pi,c)$, and \hyperlink{thmB}{Theorem~B} contains \hyperlink{thmA}{Theorem~A}. For the two parts of Example~\ref{ex:openai-group}, $\mu_n$ is the measure of~\cite{OAI1}, and the conclusions of \hyperlink{thmA}{Theorem~A}, with the parity of the links~\cite[(2.1)]{OAI1}, are the inputs of the cancellation argument of~\cite[\S6]{OAI1}, which gives zero divisors in $\F_2[G_\Phi]$.
\item The uniform measure $\nu_n$ on the bipartite configurations (Example~\ref{ex:bipartite}), with the block kernel (Definition~\ref{def:blocks}) of the bipartite link partition system. Then $\nu_n^c$ is the uniform measure on the bipartite configurations of girth at least $L$. For the parts of Example~\ref{ex:ivanov}, it is the measure of~\cite[\S4]{Iva26}, and the conclusions of \hyperlink{thmB}{Theorem~B}, with the residues of~\cite[Lemma~3.4]{Iva26}, are the inputs of~\cite[\S7]{Iva26}, where the signed cancellation~\cite[Lemma~2.2]{Iva26} gives zero divisors in $\F_p[G_\Phi]$ for every odd prime $p$; moreover, $G_\Phi$ is hyperbolic.
\end{enumerate}

\subsection{Proof of Theorem B}\label{ss:proofB}

The proof of \hyperlink{thmA}{Theorem~A} uses properties of $\mu_n$ only in Lemma~\ref{lem:girth-exists}, which shows that $\mu_n$ exists, and in Lemma~\ref{lem:cond-presc}, whose part~(a) it uses only in the proof of Lemma~\ref{lem:expansion}(a) and part~(b) only in the proof of Lemma~\ref{lem:embed}. Lemmas~\ref{lem:B-expansion} and~\ref{lem:B-embed} prove Lemmas~\ref{lem:expansion} and~\ref{lem:embed} for the measures $\nu_n^c$ of \hyperlink{thmB}{Theorem~B}, from \hyperlink{M1}{(M1)} and from \hyperlink{R1}{(R1)}, \hyperlink{R2}{(R2)} and \hyperlink{M2}{(M2)}, respectively; in both, $p_0$ takes the place of $\pmin$. In this subsection $\boldsymbol\pi$, $c$ and~$\bnu$ satisfy~$\HcondB$, with integers $L_n$ as in the last sentence of \hyperlink{thmB}{Theorem~B} in place of $\lfloor c\log n\rfloor$; $\kappa=(\kappa_n)$ and $p_0$ are the kernel and the constant of~$\HcondB$, $x_0$ is a root fixed in advance, and we write $L=L_n$.

\begin{lemma}[Expansion and diameter for $\nu_n^c$]\label{lem:B-expansion}
Assume \hyperlink{H2}{(H2)} and \hyperlink{M1}{(M1)}. There are $C\ge1$ and $d_0>0$, depending only on $\boldsymbol\pi$, $c$ and $p_0$, such that with $\nu_n^c$-probability tending to $1$:
\begin{enumerate}[(a)]
\item every $U\subseteq V_n$ with $1\le|U|\le n/C$ satisfies $|\bd U|\ge\frac14|U|$, where the boundary $\bd U$ is the set of vertices not in $U$ that are adjacent to a vertex of $U$;
\item every component of $\Gamma_\Phi$ has diameter at most $d_0L$.
\end{enumerate}
\end{lemma}

\begin{proof}
(a) Since $\nu_n^c$, like $\mu_n$, gives probability $1$ to $\girth(\Gamma_\Phi)\ge L$, the proof is identical to that of Lemma~\ref{lem:expansion}(a), except that the probability that $q$ distinct prescriptions hold simultaneously is bounded by $(p_0n)^{-q}$, by \hyperlink{M1}{(M1)}, in place of the bound $(2/(n\pmin))^q$ of Lemma~\ref{lem:cond-presc}(a). Here \hyperlink{M1}{(M1)} applies since $L\le q\le p_0n$: in that proof $q\ge\frac32k$ and $k>\frac45(L-1)$, so $q>\frac65(L-1)\ge L$ for large $n$, and $q\le2k\le2n/C\le p_0n$ once $C\ge2/p_0$. Accordingly, $C$ is chosen depending only on $\boldsymbol\pi$ and $p_0$, with $C\ge2/p_0$.

(b) The proof of Lemma~\ref{lem:expansion}(b) uses only~(a) and the inequalities $\log n\le2L/c$ and $L\ge1$ for large $n$; so it gives~(b), with $d_0\coloneqq(4/(c\log(5/4))+3)C$.
\end{proof}

\begin{lemma}[Labeled embeddings for $\nu_n^c$]\label{lem:B-embed}
Assume \hyperlink{R1}{(R1)}, \hyperlink{R2}{(R2)} and \hyperlink{M2}{(M2)}, and let $C'>0$. Let $H$ be a simple graph with no isolated vertices, with $|E(H)|\le C'L$, labeled by $\ell_H$, with $\iota\in\{0,1\}$ vertices marked as the root, and with a part assigned to each component; let $i(y)$ be the index of the part assigned to the component of a vertex $y$. Let $V_0\subseteq V(H)$ be a set containing the root, every vertex of degree other than $2$, and a vertex of each component; thus every vertex outside $V_0$ has degree $2$. Forgetting the vertices outside $V_0$ gives a multigraph with $k$ edges, which we orient. For $y\notin V_0$ let $a_y,b_y$ be the labels of the edges entering and leaving $y$ along its path, in the chosen orientation. Then for large $n$ the $\nu_n^c$-expected number of maps of labeled graphs $H\to\Gamma_\Phi$ that are injective on vertices, map each vertex $y$ into $V^{(i(y))}$, and map the root, if any, to $x_0$ is at most
\[
\eu^{(\theta_n(C')+C'\log\eta_n)L}\,p_0^{-k}\,n^{|V(H)|-|E(H)|-\iota}\prod_{y\notin V_0}w_{i(y)}(a_y,b_y).
\]
\end{lemma}

\begin{proof}
If $b_y=\inv{a_y}$ for some $y\notin V_0$, no injective map exists, since the two edges at $y$ would have the same image; so assume that $b_y\ne\inv{a_y}$ for all $y\notin V_0$. Let $\psi$ range over the maps $V(H)\to V_n$ that send each vertex $y$ into $V^{(i(y))}$ and the root, if any, to $x_0$. An injective $\psi$ defines a map of labeled graphs $H\to\Gamma_\Phi$ if and only if the $|E(H)|\le C'L$ prescriptions of the images of the edges of $H$ hold, and these prescriptions are distinct. An edge $e$ of $H$ from $y$ to $y'$ with label $a$, in the chosen orientation, gives a prescription of weight $\kappa_n(\psi(e))\coloneqq\kappa_n(\psi(y),a,\psi(y'))$. So, by \hyperlink{M2}{(M2)}, the expected number of these maps is at most $\eu^{\theta_n(C')L}\sum_\psi\prod_{e\in E(H)}\kappa_n(\psi(e))$, and we bound this sum path by path.

Fix $\psi$ on $V_0$, and consider one of the $k$ paths, with vertices $y_0,\dots,y_h$ and labels $a_1,\dots,a_h$, where $y_0,y_h\in V_0$ and $y_j\notin V_0$ for $0<j<h$; thus $a_{y_j}=a_j$ and $b_{y_j}=a_{j+1}$. Sum its weights over $\psi(y_{h-1})$, then over $\psi(y_{h-2})$, and so on. The last weight $\kappa_n(\psi(y_{h-1}),a_h,\psi(y_h))$ is at most $1/(p_0n)$ by \hyperlink{R1}{(R1)}. For $0<j<h$, the weight $\kappa_n(\psi(y_j),a_{j+1},\psi(y_{j+1}))$ vanishes unless $\psi(y_j)\in V_{a_{j+1}}$, and, since $\psi(y_{j-1})$ lies in the part $V^{(i(y_j))}$, \hyperlink{R2}{(R2)} gives
\[
\sum_{\psi(y_j)\in V_{a_{j+1}}}\kappa_n(\psi(y_{j-1}),a_j,\psi(y_j))\le\eta_n\,w_{i(y_j)}(a_j,a_{j+1}).
\]
So the path contributes at most $(p_0n)^{-1}\prod_{0<j<h}\eta_n\,w_{i(y_j)}(a_{y_j},b_{y_j})$. The interior vertices of the $k$ paths are the vertices $y\notin V_0$, and there are at most $|E(H)|\le C'L$ of them. Hence
\begingroup\tagsright
\begin{align}
\eu^{\theta_n(C')L}\sum_\psi\prod_{e\in E(H)}\kappa_n(\psi(e))
&\le\eu^{\theta_n(C')L}\,n^{|V_0|-\iota}\,(p_0n)^{-k}\prod_{y\notin V_0}\eta_n\,w_{i(y)}(a_y,b_y)\tag{1}\label{eq:Bembed1}\\
&\le\eu^{(\theta_n(C')+C'\log\eta_n)L}\,p_0^{-k}\,n^{|V_0|-k-\iota}\prod_{y\notin V_0}w_{i(y)}(a_y,b_y)\tag{2}\label{eq:Bembed2}\\
&=\eu^{(\theta_n(C')+C'\log\eta_n)L}\,p_0^{-k}\,n^{|V(H)|-|E(H)|-\iota}\prod_{y\notin V_0}w_{i(y)}(a_y,b_y).\tag{3}\label{eq:Bembed3}
\end{align}
\endgroup
Line~\eqref{eq:Bembed1} multiplies the bounds for the $k$ paths and counts at most $n$ images for each vertex of $V_0$ other than the root, which has one. Line~\eqref{eq:Bembed2} bounds the product of the at most $C'L$ factors $\eta_n\ge1$ by $\eta_n^{C'L}=\eu^{C'L\log\eta_n}$. Line~\eqref{eq:Bembed3} uses $|V(H)|-|V_0|=|E(H)|-k$.
\end{proof}

\begin{proof}[Proof of \hyperlink{thmB}{Theorem~B}]
We go through the proof of \hyperlink{thmA}{Theorem~A} with $\nu_n^c$ in place of $\mu_n$, and with Lemmas~\ref{lem:B-expansion} and~\ref{lem:B-embed} in place of Lemmas~\ref{lem:expansion} and~\ref{lem:embed}. Its other probabilistic steps, Markov's inequality~\eqref{eq:markov} and intersections of events whose probabilities tend to $1$, hold for every measure. As noted at the start of Section~\ref{sec:proofs}, the threshold enters only through the event $\girth(\Gamma_\Phi)\ge L$, which has $\nu_n^c$-probability $1$, and the inequalities $\frac c2\log n\le L\le c\log n$; and the bound $c<c_*(\boldsymbol\pi)$ is used only in Lemmas~\ref{lem:girth-exists} and~\ref{lem:cond-presc}, which are no longer needed. In the proof of Lemma~\ref{lem:stage}, Lemma~\ref{lem:B-embed} is applied with $C'=C$, the parameter of Theorem~\ref{thm:local}. Its factor $\eu^{(\theta_n(C)+C\log\eta_n)L}$ is $\eu^{o(L)}$, since $\theta_n(C)+C\log\eta_n\to0$, and $p_0^{-k}$ is bounded by a constant, since $k\le s_0$, and is absorbed into $\eu^{o(L)}$ like $\pmin^{-k}$. So the rest of the proof of \hyperlink{thmA}{Theorem~A} applies verbatim, and $\varepsilon_1$ depends only on $\boldsymbol\pi$, $c$ and $p_0$, through the constants $C$ and $d_0$ of Lemma~\ref{lem:B-expansion} and~\eqref{eq:epsone}.
\end{proof}

\subsection{Link partitions}\label{ss:blocks}

The measures in our examples are uniform among the configurations whose bijections $\phi_s$ map prescribed sets of vertices onto prescribed sets.

\begin{definition}[Blocks]\label{def:blocks}
A \emph{link partition system} consists, for each $s\in S$, of partitions of $V_s$ and of $V_{s^{-1}}$ into \emph{blocks} and a bijection $Q\mapsto Q'$ from the blocks of $V_s$ onto those of $V_{s^{-1}}$, such that, for every block $Q$ of $V_s$, the blocks $Q$ and $Q'$ have the same size, lie in one part $V^{(i)}$, and have the link proportions of $\pi_i$:
\[
|Q\cap V_b|=|Q|\,\frac{p_{s,b}(\pi_i)}{p_s(\pi_i)}\quad(b\ne s),\qquad|Q'\cap V_b|=|Q'|\,\frac{p_{s^{-1},b}(\pi_i)}{p_{s^{-1}}(\pi_i)}\quad(b\ne s^{-1}).
\]
A configuration $\Phi\in\Omega_n$ \emph{respects} the blocks if $\phi_s(Q)=Q'$ for all $s\in S$ and all blocks $Q$ of $V_s$. The \emph{block kernel} gives a prescription $(x,s,y)$ the weight $1/|Q|$ if $x$ lies in a block $Q$ of $V_s$ and $y\in Q'$, and the weight $0$ otherwise.
\end{definition}

\begin{figure}[htbp]
\centering
\includegraphics{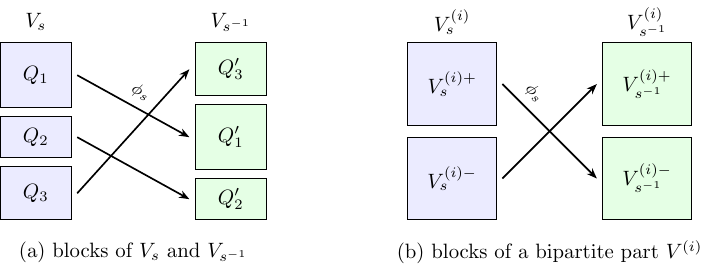}
\caption{Blocks (Definition~\ref{def:blocks}). (a)~For one letter $s$, the blocks $Q_1,Q_2,Q_3$ of $V_s$ and their partners $Q_1',Q_2',Q_3'$ in $V_{s^{-1}}$, which have the same sizes; a configuration that respects the blocks maps each $Q_k$ onto $Q_k'$ by $\phi_s$ (arrows). (b)~A bipartite part $V^{(i)}$ (Example~\ref{ex:bipartite}) and one letter $s$: the two blocks $V^{(i)+}_s,V^{(i)-}_s$ of $V_s$ and the two blocks $V^{(i)+}_{s^{-1}},V^{(i)-}_{s^{-1}}$ of $V_{s^{-1}}$ in this part, which all have the same size. A bipartite configuration maps $V^{(i)+}_s$ onto $V^{(i)-}_{s^{-1}}$ and $V^{(i)-}_s$ onto $V^{(i)+}_{s^{-1}}$ by $\phi_s$ (arrows).}\label{fig:blocks}
\end{figure}

\begin{example}[Bipartite parts and configurations]\label{ex:bipartite}
A part $V^{(i)}$ is \emph{bipartite} if it is split into \emph{halves} $V^{(i)+}$ and $V^{(i)-}$ with $|\{x\in V^{(i)\pm}:\tau_n(x)=\tau\}|=\chi_in\pi_i(\tau)/2$ for all $\tau$ (so $n$ is admissible only if these numbers are integers). Put $V^{(i)\pm}_a\coloneqq V_a\cap V^{(i)\pm}$. The \emph{bipartite link partition system} has, for each $s\in S$, the blocks $V^{(i)+}_s$ and $V^{(i)-}_s$ of $V_s$, paired with $V^{(i)-}_{s^{-1}}$ and $V^{(i)+}_{s^{-1}}$, respectively, for every bipartite part $V^{(i)}$, and the block $V^{(i)}_s$ of $V_s$, paired with $V^{(i)}_{s^{-1}}$, for every other part $V^{(i)}$. A configuration $\Phi\in\Omega_n$ is \emph{bipartite} if it respects the bipartite link partition system. Let $\Omega^{\mathrm{bip}}_n$ be the set of bipartite configurations.

The bipartite link partition system is a link partition system (Figure~\ref{fig:blocks}(b)): paired blocks have the same size by balance, and the blocks have the link proportions of $\pi_i$, since every part and every half carries the link counts of $\pi_i$. In a bipartite configuration, each $\Gamma^{(i)}_\Phi$ with $V^{(i)}$ bipartite is bipartite, with the two halves as color classes, and the block kernel vanishes on the prescriptions with both endpoints in one half.
\end{example}

Proposition~\ref{prop:blocks} shows that the uniform measure on the configurations that respect a link partition system satisfies the condition~$\HcondB$ of \hyperlink{thmB}{Theorem~B}, and so does every measure with density at most $n^{o(1)}$ with respect to its conditioning on girth at least $L_n$. The proof of Proposition~\ref{prop:blocks} runs the switching arguments of Section~\ref{sec:estimates} inside the blocks.

\begin{proposition}[Uniform measures on blocks]\label{prop:blocks}
For each admissible $n$ fix a link partition system whose blocks have at least $p_0n$ vertices each, for a constant $p_0>0$, and let $\nu_n$ be the uniform probability measure on the configurations that respect the blocks. Let $0<c<c_*$, where $c_*$ is defined by~\eqref{eq:cstar} with $p_0$ in place of $\pmin$, and let $L_n$ be integers with $c\log n-C_0\le L_n\le c\log n$ for a constant $C_0\ge0$.
\begin{enumerate}[(a)]
\item For all large admissible $n$, some configuration that respects the blocks has girth at least $L_n$; so $\nu_n(\girth(\Gamma_\Phi)\ge L_n)>0$, and $\nu_n^c$ is the uniform probability measure on the configurations that respect the blocks and have girth at least $L_n$.
\item The block kernel is a prescription kernel with constant $p_0/4$, and $\nu_n^c$ satisfies \textup{\hyperlink{M1}{(M1)}} and \textup{\hyperlink{M2}{(M2)}} for this kernel and this constant.
\item Every probability measure $\nu_n'$ on $\Omega_n$ with $\nu_n'\le n^{o(1)}\nu_n^c$ equals its own conditioning on $\girth(\Gamma_\Phi)\ge L_n$, and it satisfies \textup{\hyperlink{M1}{(M1)}} and \textup{\hyperlink{M2}{(M2)}} for the block kernel and the constant $p_0/4$.
\end{enumerate}
\end{proposition}

\begin{proof}
Let $\Omega_n'\subseteq\Omega_n$ be the set of configurations that respect the blocks; it is nonempty, since $|Q|=|Q'|$ for every block $Q$.

\emph{The kernel.} Its weights are at most $1/(p_0n)\le1/((p_0/4)n)$, which is \hyperlink{R1}{(R1)} with $p_0/4$. For \hyperlink{R2}{(R2)}, let $x\in V_a$, with $a\in T$, and let $i=i(x)$. If $a=s\in S$, the vertices $y$ with $\kappa_n(x,a,y)>0$ form the block $Q'$, where $Q$ is the block of $V_s$ containing $x$, and they have weight $1/|Q|=1/|Q'|$. If $a=s^{-1}$, they form the block $Q$ of $V_s$ with $x\in Q'$, and they have weight $1/|Q|$. In both cases they form one block contained in $V^{(i)}_{\inv a}$, and each has weight $1$ divided by its size. So, by Definitions~\ref{def:blocks} and~\ref{def:turn}, for $b\ne\inv a$ the sum $\sum_{y\in V_b}\kappa_n(x,a,y)$ is the proportion of vertices of this block that lie in $V_b$, namely $p_{\inv a,b}(\pi_i)/p_{\inv a}(\pi_i)=w_i(a,b)$; so \hyperlink{R2}{(R2)} holds with $\eta_n=1$.

\emph{Switching inside blocks.} Let $\Phi\in\Omega_n'$, let $(x,s,y)$ and $(x',s,y')$ hold in $\Phi$ with $x$ and $x'$ in one block $Q$ of $V_s$, and let $\Phi'$ be the switch of Lemma~\ref{lem:switch}. Then $y,y'\in Q'$, so $\Phi'\in\Omega_n'$. Moreover, under $\nu_n$, the uniform measure on $\Omega_n'$, the restrictions of the bijections $\phi_s$ to the blocks are independent and uniform, so $\phi_s(x)$ is uniform on $Q'$ for $x\in Q$. Therefore the proofs of Lemmas~\ref{lem:girth-exists} and~\ref{lem:cond-presc} apply to $\Omega_n'$, with the part of $x$ replaced by the block of $V_s$ containing $x$, and with $\pmin$ replaced by $p_0$: the edges labeled $s$ leaving the block $Q$ of $x$ are $|Q|\ge p_0n$ prescriptions $(x',s,y')$ with $x'\in Q$. Lemma~\ref{lem:girth-exists} gives~(a). Lemma~\ref{lem:cond-presc} gives
\[
\nu_n^c(e\text{ holds}\mid\mathcal S\text{ holds})\le\frac1{|Q|-k-N_n}
\]
for every set $\mathcal S$ of $k$ prescriptions that hold with positive $\nu_n^c$-probability and every prescription $e=(x,s,y)\notin\mathcal S$ with $x\in Q$, $y\in Q'$ and $|Q|>k+N_n$. A prescription $(x,s,y)$ with $x\in Q$ and $y\notin Q'$ never holds in $\Omega_n'$.

\emph{Hypotheses~\hyperlink{M1}{(M1)} and~\hyperlink{M2}{(M2)} for $\nu_n^c$.} Write the probability that distinct prescriptions $e_1,\dots,e_q$ hold as $\prod_j\nu_n^c(e_j\text{ holds}\mid e_1,\dots,e_{j-1}\text{ hold})$, which is $0$ if some conditioning event is null. If $L\le q\le p_0n/4$, then $(j-1)+N_n\le p_0n/2\le|Q|/2$ for large $n$, since $N_n=o(n)$ by~\eqref{eq:rn}; so each factor is at most $2/(p_0n)$, and the product is at most $(2/(p_0n))^q\le(p_0n/4)^{-q}$, which is \hyperlink{M1}{(M1)} with $p_0/4$. If $q\le C'L$, then each factor vanishes if $\kappa_n(e_j)=0$, and otherwise, for the block $Q$ containing the first vertex of $e_j$, it is at most
\[
\frac1{|Q|-C'L-N_n}\le\frac{\eu^{2(C'L+N_n)/(p_0n)}}{|Q|}=\eu^{2(C'L+N_n)/(p_0n)}\,\kappa_n(e_j),
\]
since $1/(1-t)\le\eu^{2t}$ for $0\le t\le\frac12$ and $(C'L+N_n)/|Q|\le(C'L+N_n)/(p_0n)\le\frac12$ for large $n$. So the product is at most $\eu^{\theta_n(C')L}\prod_j\kappa_n(e_j)$ with $\theta_n(C')\coloneqq2C'(C'L+N_n)/(p_0n)$, which tends to $0$ since $L=O(\log n)$ and $N_n=o(n)$. This is \hyperlink{M2}{(M2)}, and~(b) follows.

\emph{Part~(c).} Since $\nu_n'\le n^{o(1)}\nu_n^c$ and $\nu_n^c(\girth(\Gamma_\Phi)<L_n)=0$, the measure $\nu_n'$ gives probability $1$ to $\girth(\Gamma_\Phi)\ge L_n$, so it equals its conditioning. Since $\log n\le2L/c$ for large $n$, the factor $n^{o(1)}$ is $\eu^{o(1)L}$. So the bounds of~(b) multiplied by $n^{o(1)}$ give \hyperlink{M2}{(M2)} for $\nu_n'$ with $\theta_n(C')$ increased by a term that tends to $0$ and does not depend on $C'$. For $L\le q\le p_0n/4$ and large $n$ we have $n^{o(1)}\le2^L\le2^q$, so $n^{o(1)}(2/(p_0n))^q\le(4/(p_0n))^q$, which is \hyperlink{M1}{(M1)} with $p_0/4$.
\end{proof}

If no part is bipartite, the bipartite link partition system consists of the blocks $V^{(i)}_s$ and $V^{(i)}_{s^{-1}}$, every configuration respects it, the block kernel is $\kappa_n(x,s,y)=1/|V_s(x)|$ for $x$ and $y$ in one part, $p_0=\pmin$, $\nu_n=\tP$ and $\nu_n^c=\mu_n$; so \hyperlink{thmA}{Theorem~A} is the case of \hyperlink{thmB}{Theorem~B} given by Proposition~\ref{prop:blocks}(b) for these blocks. If some parts are bipartite, its blocks have at least $n\pmin/2$ vertices, and \hyperlink{thmB}{Theorem~B} applies to the uniform measure $\nu_n$ on $\Omega^{\mathrm{bip}}_n$, by Proposition~\ref{prop:blocks} with $p_0=\pmin/2$; then $\nu_n^c$ is the uniform measure on the configurations in $\Omega^{\mathrm{bip}}_n$ of girth at least $L_n$.

\FloatBarrier

\section{Counterexamples to the Kaplansky conjectures}\label{sec:examples}

We express four constructions from the literature in terms of the model and recall how they give counterexamples to Kaplansky's zero divisor and direct finiteness conjectures. In each construction the link distributions satisfy \hyperlink{H1}{(H1)}--\hyperlink{H3}{(H3)}. Section~\ref{ss:up} gives torsion-free hyperbolic groups with finite two-dimensional classifying spaces and without the unique product property directly from the links, and Section~\ref{ss:leftorder} gives others that are not left-orderable. For direct finiteness, Section~\ref{ss:df} gives one criterion (Proposition~\ref{prop:certificate}) and its consequence for the random model (Corollary~\ref{cor:allp}), which cover every positive characteristic; Corollary~\ref{cor:allp} also shows that the groups of these constructions are hyperbolic and not sofic. Together, Examples~\ref{ex:openai-group} and~\ref{ex:ivanov}, Corollary~\ref{cor:allp} and Examples~\ref{ex:oai2} and~\ref{ex:blmm} prove \hyperlink{thmC}{Theorem~C}. We recall its statement.

\begin{theoremC}[Exotic hyperbolic groups]\hypertarget{thmC}{}
Let $p$ be a prime.
\begin{enumerate}[(1)]
\item \textup{(Zero divisors.)} Let $\Phi$ be the random configuration of the construction of~\textup{\cite{OAI1}} if $p=2$, and of the construction of~\textup{\cite{Iva26}} if $p$ is odd. Then, with probability tending to~$1$ as $n\to\infty$, the group $G_\Phi$ is torsion-free and non-elementary hyperbolic, the complex $X_\Phi$ is a finite two-dimensional $K(G_\Phi,1)$, and the group algebra $\F_p[G_\Phi]$ has zero divisors.
\item \textup{(Direct finiteness.)} Let $\Phi$ be the random configuration of the construction of~\textup{\cite{OAI2}} if $p=2$, and of the construction of~\textup{\cite{BLMM26}} if $p$ is odd. Then, with probability tending to~$1$ as $n\to\infty$, the group $G_\Phi$ is torsion-free and non-elementary hyperbolic, the complex $X_\Phi$ is a finite two-dimensional $K(G_\Phi,1)$, the group algebra of $G_\Phi$ over every field of characteristic~$p$ is not directly finite, and $G_\Phi$ is neither sofic nor residually finite.
\end{enumerate}
\end{theoremC}

\subsection{Zero divisors}\label{ss:zd}

\begin{figure}[H]
\centering
\includegraphics{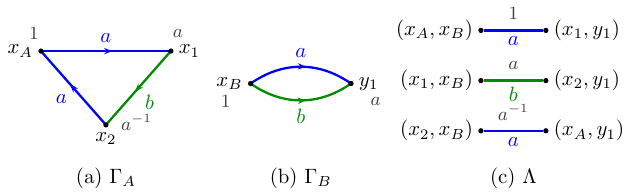}
\caption{A toy example of the cancellation in Example~\ref{ex:openai-group}, with $S=\{a,b\}$. (a)~The graph of Figure~\ref{fig:config}, with $x_A,x_1,x_2$ in place of $x,y,u$, and (b)~a graph with two vertices, as $\Gamma_A$ and $\Gamma_B$; each vertex is marked in gray with the label $g_x$ or $h_y$ of a path to it from the root $x_A$ or $x_B$, in $G_\Phi=\langle a,b\mid aba,\ ab^{-1}\rangle\cong\Z/3$. Every vertex of $\Gamma_A$ shares exactly one outlabel with every vertex of $\Gamma_B$. (c)~The multigraph $\Lambda$: every vertex $(x,y)$ has degree $|\tau_5(x)\cap\tau_5(y)|=1$, so the components are single edges, and $g_xh_y^{-1}$ takes the value written in gray on the edge at both of its ends. Hence $\alpha\beta=(1+a+a^{-1})(1+a^{-1})=0$ in $\F_2[G_\Phi]$.}\label{fig:toyzd}
\end{figure}

\begin{example}[The zero-divisor group of~\cite{OAI1}]\label{ex:openai-group}
Let $\pi_A$ and $\pi_B$ be the link distributions of Example~\ref{ex:openai}, and consider the model $\Mod(\boldsymbol\pi,c)$ with $N=2$ parts, $(\pi_1,\pi_2)=(\pi_A,\pi_B)$ and $\chi_1=\chi_2=\frac12$. Let $n=2n'$ with $n'$ a multiple of $2(q^2+q+1)^2$. Then the parts are the vertex sets $A$ and $B$ of~\mbox{\cite[\S2.1]{OAI1}}, each with $n'$ vertices, and the measure of~\cite[\S2]{OAI1} is $\mu_n$ with the threshold $L_n=\lfloor c\log n'\rfloor$ and $c=\frac1{100}$. This threshold satisfies $c\log n-2\le L_n\le c\log n$. Here $\pmin=f/2$ and $\dmax=q+4$, so, by~\eqref{eq:cstar}, $c_*(\boldsymbol\pi)=\min\{1/\log(4|T|/f),\,1/(2\log132)\}>\frac1{20}>c$, and $\pi_A$ and $\pi_B$ satisfy \textup{\hyperlink{H1}{(H1)}--\hyperlink{H3}{(H3)}} by Example~\ref{ex:openai}. The complex of~\cite{OAI1}, the rose with a cone on each component of $\Gamma_A\sqcup\Gamma_B$, is $X_\Phi$, and its fundamental group, the zero-divisor group $G$ of~\cite{OAI1}, is $G_\Phi$ by Proposition~\ref{prop:cone}(b). Let $x_A\in A$ and $x_B\in B$ be the roots of~\cite[\S2.1]{OAI1}. By \hyperlink{thmA}{Theorem~A}, applied with $x_0=x_A$ and with $x_0=x_B$, w.o.p.\ as $n\to\infty$, $G$ is torsion-free and non-elementary hyperbolic, $X_\Phi$ is a finite two-dimensional $K(G,1)$, and the label of every path in $\Gamma_\Phi$ from $x_A$, or from $x_B$, to a different vertex is nontrivial in $G$. The last property is the root separation of~\cite[Proposition~5.1]{OAI1}. The hyperbolicity of $G$ is also proved in~\cite[Corollary~5.3]{MD26} and in~\cite[\S10]{BLMM26b}. With the parity of the links~\cite[(2.1)]{OAI1}, these properties are the inputs of the cancellation argument of~\cite[\S6]{OAI1}, which gives zero divisors in $\F_2[G]$; we recall it for completeness.

Let $A'$ and $B'$ be the vertex sets of the components of $\Gamma_\Phi$ containing $x_A$ and $x_B$. For $x\in A'$ and $y\in B'$ let $g_x,h_y\in G$ be the labels of paths from $x_A$ to $x$ and from $x_B$ to $y$; they do not depend on the paths, since labels of closed paths are trivial in $G$. Put $\alpha\coloneqq\sum_{x\in A'}g_x$ and $\beta\coloneqq\sum_{y\in B'}h_y^{-1}$ in $\F_2[G]$, so that $\alpha\beta=\sum_{(x,y)\in A'\times B'}g_xh_y^{-1}$. To show how the terms of this sum cancel in $\F_2[G]$, let $\Lambda$ be the multigraph on $A'\times B'$ with one edge joining $(x,y)$ and $(x',y')$ for each pair consisting of an edge of $\Gamma_\Phi$ from $x$ to $x'$ and an edge from $y$ to $y'$ with the same label~$a$ (read backwards, the pair has label $\inv a$ and gives the same edge); then $g_{x'}h_{y'}^{-1}=g_xa\,(h_ya)^{-1}=g_xh_y^{-1}$ (Figure~\ref{fig:toyzd} shows a toy example). The multigraph $\Lambda$ is the pullback, or fiber product, of the label maps of these two components to $R_S$ in the sense of Stallings~\cite[\S1.3]{Sta83}. The relations of $G$ are used here only to make $g_x$ and $h_y$ independent of the chosen paths; the cancellation itself is the free cancellation of the letter~$a$ labeling the edges of $\Gamma_\Phi$ from $x$ to $x'$ and from $y$ to $y'$. The vertex $(x,y)$ of $\Lambda$ has degree $|\tau_n(x)\cap\tau_n(y)|$, which is odd by the parity of the links~\cite[(2.1)]{OAI1}. So, by the handshake lemma, each component of $\Lambda$ has an even number of vertices, and they all contribute the same element $g_xh_y^{-1}$ to $\alpha\beta$; hence $\alpha\beta=0$, since each term in the product appears an even number of times. By root separation, $x_A$ is the only $x\in A'$ with $g_x=1$, and $x_B$ is the only $y\in B'$ with $h_y=1$; so the coefficient of $1$ in $\alpha$ and in $\beta$ is $1$, and $\alpha,\beta\ne0$.

The cancellation uses only the equalities $g_xh_y^{-1}=g_{x'}h_{y'}^{-1}$ along the edges of $\Lambda$, so it also holds in the universal group of these equalities,
\[
U\coloneqq\bigl\langle a_x\ (x\in A'),\ b_y\ (y\in B')\bigm|a_xb_y=a_{x'}b_{y'}\text{ for each edge of $\Lambda$ joining $(x,y)$ and $(x',y')$}\bigr\rangle,
\]
in whose group algebra over $\F_2$ the product $(\sum_{x\in A'}a_x)(\sum_{y\in B'}b_y)$ vanishes by the same argument. Let $U_0$ be $U$ with the relations $a_{x_A}=b_{x_B}=1$ added. Since $a_xb_y=a_{x_A}\,(a_{x_A}^{-1}a_x)(b_yb_{x_B}^{-1})\,b_{x_B}$, the relations of $U$ can be written in terms of the elements $a_{x_A}^{-1}a_x$ and $b_yb_{x_B}^{-1}$; so $U$ is the free product of $U_0$ and the free group on $a_{x_A}$ and $b_{x_B}$. The link distributions $\pi_A$ and $\pi_B$ are indecomposable (Definition~\ref{def:indecomposable}): in a partition $T=T_1\sqcup T_2$ as there, the links consisting of a line alone all lie on one side, since any two lines meet; hence so do all ordinary letters, and then all extra letters, each of which is the inverse of an ordinary letter, so the other side is empty. So, by Lemma~\ref{lem:connected}, w.o.p.\ as $n\to\infty$, $\Gamma_A$ and $\Gamma_B$ are connected. Assume this; then $A'=A$ and $B'=B$, and every letter of $S$ labels an edge in $A$ and an edge in $B$, since $\pi_A$ and $\pi_B$ use every letter. Then $a_x\mapsto g_x$ and $b_y\mapsto h_y^{-1}$ induce a homomorphism from $U_0$ to $G$, by the equalities above and since $g_{x_A}=h_{x_B}=1$, and it is an isomorphism. Its inverse sends a letter $s$ to $a_x^{-1}a_{x'}=b_yb_{y'}^{-1}$, for any edges from $x$ to $x'$ in $A$ and from $y$ to $y'$ in $B$ labeled $s$; this does not depend on the edges, since any two such edges give an edge of $\Lambda$ and hence this relation of $U_0$, and it kills the labels of closed paths in $\Gamma_\Phi$, since it telescopes along paths; telescoping along paths from $x_A$ and $x_B$ also shows that the two composites fix the generators. Hence $G$ is a free factor of $U$ with a free complement of rank~$2$, and $U\not\cong G$ by Grushko's theorem, since the rank of $U$ is that of $G$ plus~$2$.
\end{example}

\begin{example}[Zero divisors in odd characteristic~\cite{Iva26}]\label{ex:ivanov}
Let $p$ be an odd prime, $q=p^3$, $v=q^2+q+1$ and $f=(q+1)/v$. In~\cite[\S3]{Iva26}, $T$ consists of the $v$ points of the projective plane over $\F_q$ and $p$ extra letters, each paired by the involution with a distinct ordinary point; the other points are paired among themselves, which is possible since $v-p$ is even. Let $\pi_{\mathrm{odd}}$ be the link distribution under which a link is a uniformly chosen line together with, with probability $f$ independently of the line, all $p$ extra letters. Every letter lies in a proportion $f$ of the links, so $\pi_{\mathrm{odd}}$ satisfies \hyperlink{H1}{(H1)}, and \hyperlink{H2}{(H2)} holds with $\dmin=q+1$. The turn probability $w(a,b)$ equals $1/(q+1)$ if $\inv a$ and $b$ are both ordinary, $f$ if exactly one of them is extra, and $1$ if both are extra~\cite[Lemma~5.1]{Iva26}. Let $\phi(a)=p+1$ if $\inv a$ is extra and $\phi(a)=1$ otherwise. Grouping the successors $b$ of $a$ according to whether $\inv b$ is extra, is paired with an extra, or neither, one finds $M_{\pi_{\mathrm{odd}}}\phi\le\bigl(1-\frac1{4(q+1)}\bigr)\phi$ entrywise~\cite[Proposition~5.3]{Iva26}. So \hyperlink{H3}{(H3)} holds by Lemma~\ref{lem:H3forms}(3), and \hyperlink{thmA}{Theorem~A} applies to $\pi_{\mathrm{odd}}$; for $p=3$, $\rho(M_{\pi_{\mathrm{odd}}})\approx0.9765$~\cite[Table~2]{Iva26}.

In~\cite[\S4]{Iva26}, $n\in2v^2\Z$, the graph $\Gamma_B$ has $n$ vertices carrying the link counts of $\pi_{\mathrm{odd}}$, and the graph $\Gamma_A$ has $n$ vertices, split into halves $A^+$ and $A^-$ that each carry the link counts of $\pi_{\mathrm{odd}}$, with matchings pairing $A^+_s$ with $A^-_{s^{-1}}$ and $A^-_s$ with $A^+_{s^{-1}}$. So $\Gamma_A\sqcup\Gamma_B$ is the graph of a bipartite configuration (Example~\ref{ex:bipartite}) of the model on $2n$ vertices with $N=2$, $\pi_1=\pi_2=\pi_{\mathrm{odd}}$, $\chi_1=\chi_2=\frac12$ and the part $A$ bipartite; this bipartiteness supplies the signs of the cancellation argument~\cite[Lemma~2.2]{Iva26}. The blocks of the bipartite link partition system have at least $\frac f4\cdot2n$ vertices, and $\dmax=q+1+p$; so Proposition~\ref{prop:blocks} applies with $p_0=f/4$ and $c_*=\min\{1/\log(8|T|/f),\,1/(2\log(q+1+p))\}$, and every $0<c<c_*$ satisfies~\cite[(4.1)]{Iva26}. For such $c$, the measure of~\cite[\S4]{Iva26} is $\nu_n^c$ for the uniform measure $\nu_n$ on the bipartite configurations, that is, the uniform measure on the bipartite configurations of girth at least $L=\lfloor c\log n\rfloor$, and $c\log(2n)-2\le L\le c\log(2n)$. Thus the construction of~\cite{Iva26} is the model $\Mod(\boldsymbol\pi,c,\bnu)$ for these measures, with integers $L_n$ in place of $\lfloor c\log n\rfloor$, and its parameters satisfy~$\HcondB$ by Proposition~\ref{prop:blocks}. By Proposition~\ref{prop:blocks} and \hyperlink{thmB}{Theorem~B}, applied with $x_0=x_A\in A^+$ and with $x_0=x_B\in B$, with probability tending to $1$ the group $G_p\coloneqq G_\Phi$ is torsion-free and non-elementary hyperbolic, $X_\Phi$ is a finite two-dimensional $K(G_p,1)$, and the label of every path in $\Gamma_\Phi$ from $x_A$, or from $x_B$, to a different vertex is nontrivial in $G_p$. These are the inputs of~\cite[\S7]{Iva26}: with the residues of~\cite[Lemma~3.4]{Iva26}, the signed cancellation~\cite[Lemma~2.2]{Iva26} gives zero divisors in $\F_p[G_p]$. In particular, the outcome chosen in~\cite[\S7]{Iva26} can be taken so that $G_p$ is also hyperbolic. We recall the signed cancellation for completeness.

Let $A'$, $B'$, $g_x$ and $h_y$ be as in Example~\ref{ex:openai-group}, and let $\sigma(x)\coloneqq\pm1$ for $x\in A^\pm$, so that $\sigma(x_A)=1$. Put $\alpha\coloneqq\sum_{x\in A'}\sigma(x)g_x$ and $\beta\coloneqq\sum_{y\in B'}h_y^{-1}$ in $\F_p[G_p]$. For $t\in T$, recall that $V_t$ is the set of vertices with outlabel $t$ (Definition~\ref{def:graph}), and put
\[
\alpha_t\coloneqq\sum_{x\in A'\cap V_t}\sigma(x)g_x\qquad\text{and}\qquad\beta_t\coloneqq\sum_{y\in B'\cap V_t}h_y^{-1}.
\]
Following the edges labeled $t$ maps $A'\cap V_t$ and $B'\cap V_t$ bijectively onto $A'\cap V_{\inv t}$ and $B'\cap V_{\inv t}$, respectively; it exchanges $A^+$ and $A^-$, and it multiplies $g_x$ and $h_y$ on the right by $t$. So $\alpha_{\inv t}=-\alpha_tt$ and $\beta_{\inv t}=t^{-1}\beta_t$; hence $\alpha_{\inv t}\beta_{\inv t}=-\alpha_t\beta_t$, and the terms of $t$ and $\inv t$ cancel in the first sum below. Since $|\tau_n(x)\cap\tau_n(y)|\equiv1\pmod p$ for all $x\in A$ and $y\in B$~\cite[Lemma~3.4]{Iva26},
\[
0=\sum_{t\in T}\alpha_t\beta_t=\sum_{x\in A',\,y\in B'}|\tau_n(x)\cap\tau_n(y)|\,\sigma(x)g_xh_y^{-1}=\alpha\beta.
\]
By root separation, the coefficients of $1$ in $\alpha$ and in $\beta$ are $\sigma(x_A)=1$ and $1$, so $\alpha,\beta\ne0$.
\end{example}

\subsection{Unique products}\label{ss:up}

A group $G$ has the \emph{unique product property} if for all finite nonempty subsets $A,B\subseteq G$ some element of $AB$ has exactly one representation $ab$ with $a\in A$ and $b\in B$. For such a group $G$ and every field $K$, the group algebra $K[G]$ has no zero divisors: if $\alpha,\beta\in K[G]$ are nonzero and $ab$ is the unique representation of an element of $(\supp\alpha)(\supp\beta)$, then the coefficient of $ab$ in $\alpha\beta$ is the product of the coefficients of $a$ in $\alpha$ and of $b$ in $\beta$, so $\alpha\beta\ne0$. So, with probability tending to $1$, the groups of Examples~\ref{ex:openai-group} and~\ref{ex:ivanov} do not have the unique product property. Rips and Segev~\cite{RS87} constructed the first torsion-free groups without the unique product property, and Steenbock~\cite[Theorem~3.2]{Ste15} showed that their groups are hyperbolic, which gave the first hyperbolic examples. Lemmas~\ref{lem:intlinks} and~\ref{lem:rslinks} give conditions on the links that rule out unique products. Examples~\ref{ex:upp} and~\ref{ex:rs} satisfy these conditions, respectively, together with \hyperlink{H1}{(H1)}--\hyperlink{H3}{(H3)}, and so give such groups directly from the links, with no cancellation argument; the second imposes the mechanism of Rips and Segev on the links. We do not know whether these groups are isomorphic to the groups of~\cite{RS87,Ste15}.

\begin{lemma}[Intersection condition]\label{lem:intlinks}
Let $\Phi\in\Omega_n$ and let $C$ be a component of $\Gamma_\Phi$ such that $\tau_n(x)\cap\tau_n(y)\ne\emptyset$ for all vertices $x,y$ of $C$. Fix $x_C\in C$, for $x\in C$ let $g_x\in G_\Phi$ be the label of a path from $x_C$ to $x$, and put $A\coloneqq\{g_x:x\in C\}$ and $B\coloneqq\{g_y^{-1}:y\in C\}$. If every letter is nontrivial in $G_\Phi$, then every element of $AB$ has two representations $ab$ with $a\in A$ and $b\in B$.
\end{lemma}

\begin{proof}
The element $g_x$ does not depend on the path, since labels of closed paths are trivial in $G_\Phi$. Let $z\in AB$, say $z=g_xg_y^{-1}$ with $x,y\in C$. Choose $t\in\tau_n(x)\cap\tau_n(y)$, and let $x'$ and $y'$ be the ends of the edges leaving $x$ and $y$ with label~$t$. Then $x',y'\in C$ and $g_{x'}g_{y'}^{-1}=g_xt\,t^{-1}g_y^{-1}=z$, while $g_{x'}=g_xt\ne g_x$ since $t\ne1$; so $g_{x'}g_{y'}^{-1}$ is a second representation of $z$.
\end{proof}

\begin{example}[Intersecting links]\label{ex:upp}
Let $m=3$ and $S=\{a,b,c\}$, and let $\pi$ be uniform on the ten links
\[
\{a,\inv a,b\},\ \{a,\inv a,\inv b\},\ \{b,\inv b,c\},\ \{b,\inv b,\inv c\},\ \{c,\inv c,a\},\ \{c,\inv c,\inv a\},\ \{a,b,c\},\ \{a,\inv b,\inv c\},\ \{\inv a,b,\inv c\},\ \{\inv a,\inv b,c\}.
\]
They are the blocks of a $2$-$(6,3,2)$ design on $T$: any two letters lie in exactly two of them. So each letter lies in five links, $p_t(\pi)=\frac12$ for every $t\in T$, and \hyperlink{H1}{(H1)} holds; \hyperlink{H2}{(H2)} holds since every link has three letters. Any two letters lie in a common link with probability $\frac15$, so $w(s,t)=\frac25$ for $t\ne\inv s$, and every row of $M_\pi$ has five entries $\frac4{25}$ and one entry $0$. Hence $M_\pi\one=\frac45\one$ and $\rho(M_\pi)=\frac45$, which is \hyperlink{H3}{(H3)}. Any two of the links meet: two $3$-subsets of $T$ are disjoint only if they are complementary, and the list contains exactly one set of each complementary pair.

Let $0<c<c_*(\pi)$. By \hyperlink{thmA}{Theorem~A}, w.o.p.\ as $n\to\infty$, $G_\Phi$ is torsion-free and non-elementary hyperbolic, $X_\Phi$ is aspherical, hence a finite two-dimensional $K(G_\Phi,1)$, and every letter is nontrivial in $G_\Phi$ (part~(2), since $\varepsilon_1L\ge1$ for large $n$). Then $G_\Phi$ does not have the unique product property, by Lemma~\ref{lem:intlinks} applied to any component of $\Gamma_\Phi$.
\end{example}

We provide another sufficient condition on the link distribution to guarantee failure of the unique product property in our model.

\begin{definition}[Rips--Segev link conditions]\label{def:rs}
Let $a,b\in T$ with $b\notin\{a,\inv a\}$. A link $\tau\subseteq T$ satisfies the \emph{Rips--Segev link conditions} for $(a,b)$ if
\begin{enumerate}
\item[\textup{(RS1)}] $\tau\cap\{a,\inv a\}\ne\emptyset$, and
\item[\textup{(RS2)}] if $\{a,\inv a\}\not\subseteq\tau$, then $\{b,\inv b\}\subseteq\tau$.
\end{enumerate}
\end{definition}

The conditions come from the construction of Rips and Segev~\cite{RS87}, in the form given by Steenbock~\cite[\S3.2]{Ste15}. In the free product $\langle a\rangle*\langle b\rangle$, let $A$ be the disjoint union of sets $\{h_ia^j:0\le j<k_i\}$, for suitable elements $h_i$ and integers $k_i\ge1$, and let $B\coloneqq\{1,a,b,ab\}$. For each $i$, the elements $h_i$, $h_ia^{k_i}$, $h_ib$ and $h_ia^{k_i}b$ of $AB$ have only one representation there, and the other elements of $AB$ have two, since $h_ia^j\cdot1=h_ia^{j-1}\cdot a$ and $h_ia^j\cdot b=h_ia^{j-1}\cdot ab$ for $0<j<k_i$. Steenbock draws $AB$ as a labeled graph, in which the elements $h_ia^j$ with $0\le j\le k_i$ form a path of $a$-edges, the \emph{$a$-line}~$i$, and a $b$-edge leads from $h_ia^j$ to $h_ia^jb$. He then glues each vertex that represents an element with only one representation to a vertex that represents another element: the ends of the $b$-edges leaving the first and the last vertex of each $a$-line are glued to vertices of $a$-lines; every first or last vertex of an $a$-line that is not hit is glued to the end of the $b$-edge leaving an inner vertex of an $a$-line; and the remaining $b$-edges are deleted~\cite[\S3.2, Steps~(1)--(3)]{Ste15}. If $A$ and $B$ embed in the group defined by the resulting graph, then they have no unique product there~\cite[Lemma~3.1]{Ste15}, and a small cancellation condition on the positions of the glued $b$-edges ensures that $A$ and $B$ embed and makes the group torsion-free~\cite[Proposition~3.1 and Corollary~3.1]{Ste15}.

\begin{figure}[H]
\centering
\includegraphics{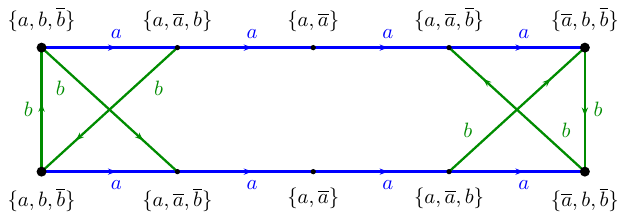}
\caption{A small Rips--Segev graph: two $a$-lines joined by $b$-edges, with the link of each vertex.}\label{fig:rsgraph}
\end{figure}

In the resulting graph (Figure~\ref{fig:rsgraph}), the first and the last vertex of each $a$-line have the links $\{a,b,\inv b\}$ and $\{\inv a,b,\inv b\}$, and the link of every other vertex contains $\{a,\inv a\}$ and is contained in $\{a,\inv a,b,\inv b\}$. So every link satisfies the Rips--Segev link conditions for $(a,b)$: by (RS1), every vertex lies on an $a$-edge, and by (RS2), every vertex at which a path of $a$-edges starts or ends has an outgoing and an incoming $b$-edge. Lemma~\ref{lem:rslinks} shows that these local conditions alone force two representations for every element of $AB$, with $A$ read off the vertices that have an outgoing $a$-edge. Where the $b$-edges lead plays no role, and only $1,a,b,ab$ need to be distinct; in our model their distinctness follows from \hyperlink{thmA}{Theorem~A}, which also gives torsion-freeness and hyperbolicity.

\begin{lemma}[Rips--Segev link conditions]\label{lem:rslinks}
Let $\Phi\in\Omega_n$, let $C$ be a component of $\Gamma_\Phi$, and let $a,b\in T$ with $b\notin\{a,\inv a\}$. Assume that the link of every vertex of $C$ satisfies the Rips--Segev link conditions for $(a,b)$. Fix $x_C\in C$, for $x\in C$ let $g_x\in G_\Phi$ be the label of a path from $x_C$ to $x$, and put $A\coloneqq\{g_x:x\in C,\ a\in\tau_n(x)\}$ and $B\coloneqq\{1,a,b,ab\}$. If $1,a,b,ab$ are pairwise distinct in $G_\Phi$, then every element of $AB$ has two representations $g_xy$ with $g_x\in A$ and $y\in B$.
\end{lemma}

\begin{proof}
For a vertex $u$ of $C$ and $t\in\tau_n(u)$ let $u\cdot t$ be the end of the edge leaving $u$ with label $t$; then $\inv t\in\tau_n(u\cdot t)$ and $g_{u\cdot t}=g_ut$. In particular, if $\inv a\in\tau_n(u)$, then $a\in\tau_n(u\cdot\inv a)$ and $g_{u\cdot\inv a}a=g_u$. Let $z\in AB$, say $z=g_xy$ with $a\in\tau_n(x)$ and $y\in B$. In each case below we find a vertex $x'$ of $C$ with $a\in\tau_n(x')$ and an element $y'\in B$ with $y'\ne y$ and $g_{x'}y'=z$; since the elements of $B$ are pairwise distinct, $g_{x'}y'$ is a second representation of $z$. The vertex $x'$ lies in $C$, since it is joined to $x$ by a path.

\textbf{Case: $y=1$.} If $\inv a\in\tau_n(x)$, take $x'=x\cdot\inv a$ and $y'=a$. Otherwise $\{b,\inv b\}\subseteq\tau_n(x)$ by (RS2); put $u\coloneqq x\cdot\inv b$, so that $g_ub=g_x=z$. If $a\in\tau_n(u)$, take $x'=u$ and $y'=b$. Otherwise $\inv a\in\tau_n(u)$ by (RS1); take $x'=u\cdot\inv a$ and $y'=ab$, so that $g_{x'}ab=g_ub=z$.

\textbf{Case: $y=a$.} Put $v\coloneqq x\cdot a$, so that $g_v=z$. If $a\in\tau_n(v)$, take $x'=v$ and $y'=1$. Otherwise $\{b,\inv b\}\subseteq\tau_n(v)$ by (RS2); put $u\coloneqq v\cdot\inv b$, so that $g_ub=z$. If $a\in\tau_n(u)$, take $x'=u$ and $y'=b$. Otherwise $\inv a\in\tau_n(u)$ by (RS1); take $x'=u\cdot\inv a$ and $y'=ab$, so that $g_{x'}ab=g_ub=z$.

\textbf{Case: $y=b$.} If $\inv a\in\tau_n(x)$, take $x'=x\cdot\inv a$ and $y'=ab$, so that $g_{x'}ab=g_xb=z$. Otherwise $\{b,\inv b\}\subseteq\tau_n(x)$ by (RS2); put $v\coloneqq x\cdot b$, so that $g_v=z$. If $a\in\tau_n(v)$, take $x'=v$ and $y'=1$. Otherwise $\inv a\in\tau_n(v)$ by (RS1); take $x'=v\cdot\inv a$ and $y'=a$.

\textbf{Case: $y=ab$.} Put $v\coloneqq x\cdot a$, so that $g_vb=z$. If $a\in\tau_n(v)$, take $x'=v$ and $y'=b$. Otherwise $\{b,\inv b\}\subseteq\tau_n(v)$ by (RS2); put $u\coloneqq v\cdot b$, so that $g_u=z$. If $a\in\tau_n(u)$, take $x'=u$ and $y'=1$. Otherwise $\inv a\in\tau_n(u)$ by (RS1); take $x'=u\cdot\inv a$ and $y'=a$.
\end{proof}

\begin{example}[Rips--Segev links]\label{ex:rs}
Let $m=9$ and $S=\{a,b,c_1,\dots,c_7\}$. Let $\pi$ give each of the sixteen links $\{a,\inv a,t\}$ with $t\in T\setminus\{a,\inv a\}$ probability $\frac1{20}$, and each of the links $\{a,b,\inv b\}$ and $\{\inv a,b,\inv b\}$ probability $\frac1{10}$. Every link satisfies the Rips--Segev link conditions for $(a,b)$ (Definition~\ref{def:rs}). The letters $a^{\pm1}$, $b^{\pm1}$ and $c_i^{\pm1}$ have probabilities $\frac9{10}$, $\frac14$ and $\frac1{20}$, respectively, so \hyperlink{H1}{(H1)} holds, and \hyperlink{H2}{(H2)} holds since every link has three letters. The nonzero turn probabilities are $w(s,s)=\frac89$, $w(s,b^{\pm1})=\frac16$ and $w(s,c_i^{\pm1})=\frac1{18}$ for $s\in\{a,\inv a\}$; $w(s,a^{\pm1})=\frac35$ and $w(s,s)=\frac45$ for $s\in\{b,\inv b\}$; and $w(s,a^{\pm1})=1$ for $s=c_i^{\pm1}$. Let $\phi$ be $1$ on $a^{\pm1}$ and $\frac{21}{10}$ on the other letters. Then
\[
(M_\pi\phi)(s)=\begin{cases}\frac{64}{81}+2\cdot\frac1{36}\cdot\frac{21}{10}+14\cdot\frac1{324}\cdot\frac{21}{10}=\frac{404}{405}&\text{if }s\in\{a,\inv a\},\\[3pt] 2\cdot\frac9{25}+\frac{16}{25}\cdot\frac{21}{10}=\frac{172}{175}\cdot\frac{21}{10}&\text{if }s\in\{b,\inv b\},\\[3pt] 2=\frac{20}{21}\cdot\frac{21}{10}&\text{if }s=c_i^{\pm1},\end{cases}
\]
so $M_\pi\phi\le\frac{404}{405}\phi$, and \hyperlink{H3}{(H3)} holds by Lemma~\ref{lem:H3forms}(3).

Let $0<c<c_*(\pi)$. By \hyperlink{thmA}{Theorem~A}, w.o.p.\ as $n\to\infty$, $G_\Phi$ is torsion-free and non-elementary hyperbolic, $X_\Phi$ is aspherical, hence a finite two-dimensional $K(G_\Phi,1)$, and $1,a,b,ab$ are pairwise distinct in $G_\Phi$ (part~(2): the words $a$, $b$, $ab$ and $ab^{-1}$ are cyclically reduced of length at most $2$, and $\varepsilon_1L\ge2$ for large $n$). Then $G_\Phi$ does not have the unique product property, by Lemma~\ref{lem:rslinks} applied to any component of $\Gamma_\Phi$.

The $a$-lines of the construction of Rips and Segev reappear here: w.o.p.\ as $n\to\infty$, the $a$-edges of $\Gamma_\Phi$ form disjoint paths through all vertices, and the first and last vertex of each path carry an outgoing and an incoming $b$-edge. Indeed, every vertex has at most one outgoing and one incoming $a$-edge; a closed path of $k\ge1$ $a$-edges, all traversed forwards, would give $a^k=1$ although $a\ne1$, contradicting torsion-freeness; every vertex lies on an $a$-edge by (RS1); and the first and last vertex of each path miss $\inv a$ and $a$, respectively, so they have $b$ and $\inv b$ as outlabels by (RS2).
\end{example}

\subsection{Left orderability}\label{ss:leftorder}

A \emph{left order} on a group $G$ is a total order $<$ on $G$ such that $g<h$ implies $kg<kh$ for all $g,h,k\in G$, and $G$ is \emph{left-orderable} if it has a left order. A \emph{positive cone} of $G$ is a subsemigroup $P$ of $G$ such that $G\setminus\{1\}=P\sqcup P^{-1}$. Left orders on $G$ correspond to positive cones of $G$, through $P=\{g\in G:g>1\}$ and $g<h$ if and only if $g^{-1}h\in P$~\cite[Theorem~1.24]{CR16}; so $G$ is left-orderable if and only if it has a positive cone. Left-orderable groups have the unique product property. Indeed, let $<$ be a left order on $G$ and let $A,B\subseteq G$ be finite and nonempty; let $b_0$ be the largest element of $B$, and let $a_0b_0$ be the largest of the elements $ab_0$ with $a\in A$. Then $ab<ab_0\le a_0b_0$ for all $a\in A$ and $b\in B\setminus\{b_0\}$, and $ab_0\ne a_0b_0$ for all $a\in A\setminus\{a_0\}$; so $a_0b_0$ has exactly one representation. Hence, with probability tending to $1$, the groups of Examples~\ref{ex:openai-group}, \ref{ex:ivanov}, \ref{ex:upp} and~\ref{ex:rs} are not left-orderable. The same arguments apply to \emph{right orders}, total orders such that $g<h$ implies $gk<hk$: the set $\{g\in G:g>1\}$ is again a positive cone of $G$, since $g,h>1$ gives $gh>h>1$ and right multiplication by $g^{-1}$ turns $g>1$ into $1>g^{-1}$, and the argument for unique products works with $a_0$ the largest element of $A$ and $a_0b_0$ the largest of the elements $a_0b$ with $b\in B$. In fact $G$ is right-orderable if and only if it is left-orderable, since setting $g\prec h$ if and only if $g^{-1}<h^{-1}$ turns a left order $<$ into a right order $\prec$, and conversely.

Lemma~\ref{lem:iplinks} excludes left orders by a condition on the links. Its proof is an instance of the easy direction of a criterion of Conrad~\cite{Con59}: a group $G$ has a positive cone if and only if, for all nontrivial $g_1,\dots,g_k\in G$, there are signs $\sigma_1,\dots,\sigma_k\in\{\pm1\}$ such that the semigroup generated by $g_1^{\sigma_1},\dots,g_k^{\sigma_k}$ does not contain~$1$~\cite[Theorem~1.48]{CR16}. The condition is necessary, since for a positive cone $P$ the signs with $g_i^{\sigma_i}\in P$ give a semigroup contained in $P$, and $1\notin P$. Under the hypotheses of Lemma~\ref{lem:iplinks}, the condition fails for the letters $s\in S$: for all signs $\sigma_s\in\{\pm1\}$, every vertex of $C$ has an outlabel among the letters $s^{\sigma_s}$ by (IP), and following edges with such labels from a vertex of $C$ returns, since $C$ is finite, to a vertex already visited. This gives a closed path whose label lies in the semigroup generated by the letters $s^{\sigma_s}$ and is trivial in $G_\Phi$. Example~\ref{ex:lo} satisfies the condition of Lemma~\ref{lem:iplinks} but neither of the link conditions of Section~\ref{ss:up}.

\begin{lemma}[Inverse-pair condition]\label{lem:iplinks}
Let $\Phi\in\Omega_n$ and let $C$ be a component of $\Gamma_\Phi$. Assume that every vertex $x$ of $C$ satisfies
\begin{enumerate}
\item[\textup{(IP)}] $\{s,\inv s\}\subseteq\tau_n(x)$ for some $s\in S$.
\end{enumerate}
If every letter is nontrivial in $G_\Phi$, then $G_\Phi$ is not left-orderable.
\end{lemma}

\begin{proof}
Suppose that $G_\Phi$ is left-orderable, and let $P$ be a positive cone of $G_\Phi$. For $s\in S$, exactly one of $s$ and $\inv s$ lies in $P$, since $s\ne1$ by hypothesis and $G_\Phi\setminus\{1\}=P\sqcup P^{-1}$. By (IP), every vertex of $C$ therefore has an outlabel in $P$. Starting at a vertex of $C$ and following edges with labels in $P$, we return, since $C$ is finite, to a vertex already visited; this gives a closed path in $C$ whose label $t_1\cdots t_k$, with $k\ge1$, satisfies $t_i\in P$ for all $i$. Since $P$ is a semigroup, $t_1\cdots t_k\in P$; but the label of a closed path is trivial in $G_\Phi$, and $1\notin P$, a contradiction.
\end{proof}

\begin{example}[Inverse-pair links]\label{ex:lo}
Let $m=3$ and $S=\{a,b,c\}$, and let $\pi$ be uniform on the twelve links $\{s,\inv s,t\}$ with $s\in S$ and $t\in T\setminus\{s,\inv s\}$. Every link satisfies (IP) of Lemma~\ref{lem:iplinks}. Each letter $t\in T$ lies in six of the links: the four containing $\{t,\inv t\}$, and $\{s,\inv s,t\}$ for the two $s\in S$ with $t\notin\{s,\inv s\}$. So $p_t(\pi)=\frac12$ for every $t\in T$, and \hyperlink{H1}{(H1)} holds; \hyperlink{H2}{(H2)} holds since every link has three letters. For $u\in T$, the letters $\inv u$ and $u$ lie in four common links, and $\inv u$ and $t$, for $t\in T\setminus\{u,\inv u\}$, lie in two, $\{u,\inv u,t\}$ and $\{t,\inv t,\inv u\}$; so $w(u,u)=\frac23$ and $w(u,t)=\frac13$. Every row of $M_\pi$ thus has one entry $\frac49$, four entries $\frac19$ and one entry $0$. Hence $M_\pi\one=\frac89\one$ and $\rho(M_\pi)=\frac89$, which is \hyperlink{H3}{(H3)}.

Let $0<c<c_*(\pi)$. By \hyperlink{thmA}{Theorem~A}, w.o.p.\ as $n\to\infty$, $G_\Phi$ is torsion-free and non-elementary hyperbolic, $X_\Phi$ is aspherical, hence a finite two-dimensional $K(G_\Phi,1)$, and every letter is nontrivial in $G_\Phi$ (part~(2), since $\varepsilon_1L\ge1$ for large $n$). Then $G_\Phi$ is not left-orderable, by Lemma~\ref{lem:iplinks} applied to any component of $\Gamma_\Phi$. The links are not pairwise intersecting, since $\{a,\inv a,b\}$ and $\{c,\inv c,\inv b\}$ are disjoint. Each inverse pair is disjoint from some link, so no letter can play the role of $a$ in (RS1). We do not know whether these groups have the unique product property.
\end{example}

\subsection{Direct finiteness}\label{ss:df}

The constructions of~\cite{OAI2}, over $\F_2$, and of~\cite{BLMM26}, over $\F_p$ for every odd prime $p$, give groups whose group algebras are not directly finite: they contain elements $\alpha$ and $\beta$ with $\alpha\beta=1\ne\beta\alpha$. Jaikin-Zapirain~\cite[Theorem~1.1]{JZ26} constructed, for every prime~$p$, a hyperbolic group $G_p$ such that $\F_p[G_p]$ is not directly finite. We treat all primes at once. Proposition~\ref{prop:certificate} is a criterion for the existence of such elements; it extends the cancellation of Example~\ref{ex:openai-group}, with the signs of Example~\ref{ex:ivanov} when $p$ is odd. Corollary~\ref{cor:allp} combines it with Proposition~\ref{prop:perturb}, and Examples~\ref{ex:oai2} and~\ref{ex:blmm} check its hypotheses for the two constructions.

\subsubsection{Bounded perturbations}\label{ss:perturb}

These constructions use the model of Definition~\ref{def:graph} with a few changes: a root carries an exceptional link, and the numbers of vertices with given links are off by bounded amounts. The next definition allows such changes up to a fixed tolerance $C$ in the numbers of vertices assigned given links, and Proposition~\ref{prop:perturb} shows that they are negligible in the random model: \hyperlink{thmA}{Theorem~A} survives them.

\begin{definition}[Bounded perturbations]\label{def:perturb}
Consider the bipartite link partition system (Example~\ref{ex:bipartite}) of a model with parts $V^{(1)},\dots,V^{(N)}$, link distributions $\pi_1,\dots,\pi_N$ and proportions $\chi_1,\dots,\chi_N$ (Definition~\ref{def:graph}), except that $n$ need not be admissible, the parts and halves may have any sizes, and the link assignment $\tau_n$ may be any map from $V_n$ to the subsets of $T$. Put $n_i\coloneqq \chi_in$ if $V^{(i)}$ is not bipartite and $n_i\coloneqq \chi_in/2$ if it is; in the model, $n_i$ is the size of $V^{(i)}$, or of each of its halves, and $n_i\pi_i(\tau)$ of these vertices are assigned the link $\tau$, for each $\tau\subseteq T$. These data form a \emph{bounded perturbation} of $(\pi_i,\chi_i)_{i\le N}$ with \emph{tolerance} $C\ge0$ if, for all $n$:
\begin{enumerate}[(P1)]
\item paired blocks of the bipartite link partition system have the same size;
\item for every link $\tau\subseteq T$ and every $U$ that is either a part $V^{(i)}$ that is not bipartite or a half of a bipartite part $V^{(i)}$,
\[
\bigl|\,|\{x\in U:\tau_n(x)=\tau\}|-n_i\pi_i(\tau)\bigr|\le C;
\]
\item $|\tau_n(x)|\ge3$ for all $x\in V_n$.
\end{enumerate}
A \emph{configuration} is a family $\Phi=(\phi_s)_{s\in S}$ of bijections $\phi_s\colon V_s\to V_{s^{-1}}$ that respects the bipartite link partition system; such families exist by~(P1). The graph $\Gamma_\Phi$, the group $G_\Phi$ and the complex $X_\Phi$ are defined as in Definitions~\ref{def:graph} and~\ref{def:group}.
\end{definition}

\begin{figure}[H]
\centering
\includegraphics{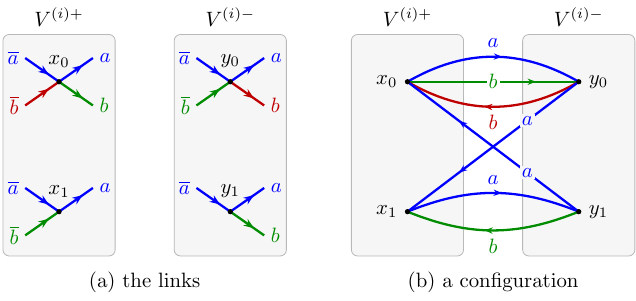}
\caption{(a)~Links of a bipartite part for $S=\{a,b\}$, perturbed with tolerance~$1$ (red); (b)~a configuration that respects the bipartite link partition system.}\label{fig:perturb}
\end{figure}

Thus a bounded perturbation is the model of Definition~\ref{def:graph} and Example~\ref{ex:bipartite} with a tolerance in the proportion of vertices assigned a given link: (P1) keeps the balance that configurations need, (P2) lets each such proportion be off by at most $C/n$, and (P3) is \hyperlink{H2}{(H2)} for all links, including those outside the supports of the $\pi_i$, about which \hyperlink{H2}{(H2)} says nothing. Under \hyperlink{H2}{(H2)}, the link assignments of Definition~\ref{def:graph} and Example~\ref{ex:bipartite} are bounded perturbations with tolerance $0$. Making at most $C$ changes to such an assignment, each of which adds or removes a vertex or changes the link of a vertex, so that (P1) and (P3) still hold, gives a bounded perturbation with tolerance $C$, since each change alters each difference in~(P2) by at most $1$; the new links need not have positive probability. Figure~\ref{fig:perturb} shows a toy example.

\begin{proposition}[Theorem~A under bounded perturbations]\label{prop:perturb}
Assume that $\pi_1,\dots,\pi_N$ satisfy \textup{\hyperlink{H1}{(H1)}--\hyperlink{H3}{(H3)}}, and fix a bounded perturbation of $(\pi_i,\chi_i)_{i\le N}$ with tolerance $C$. Let $0<c<c_*$, where $c_*$ is defined by~\eqref{eq:cstar} with $\pmin$ the least value of $|Q|/n$ in the model over all blocks $Q$, and with $\dmax\coloneqq\max_{n,x}|\tau_n(x)|$. Let $L_n$ be integers with $c\log n-C_0\le L_n\le c\log n$ for a constant $C_0\ge0$. For each $n$ fix a root $x_0\in V_n$, and let $\nu_n^c$ be the uniform probability measure on the configurations $\Phi$ with $\girth(\Gamma_\Phi)\ge L_n$. Then such configurations exist for all large $n$, and there is $\varepsilon_1>0$ such that, with $\nu_n^c$-probability tending to $1$ as $n\to\infty$, properties~\textup{(1)}--\textup{(4)} of \hyperlink{thmA}{Theorem~A} hold for the root~$x_0$, with $L_n$ in place of $\lfloor c\log n\rfloor$ in~\textup{(2)}.
\end{proposition}

\begin{proof}
\emph{Blocks.} Since $c_*$ increases continuously with $\pmin$, there is $0<p_0<\pmin$ such that $c<c_*$ also with $p_0$ in place of $\pmin$. Summing~(P2) over the links that contain a given letter $a$, or given letters $a\ne b$, shows that every block $Q$ of $V_a$ in a part $V^{(i)}$ satisfies
\begin{equation}\label{eq:pertcounts}
\bigl|\,|Q|-n_ip_a(\pi_i)\bigr|\le2^{|T|}C\qquad\text{and}\qquad\bigl|\,|Q\cap V_b|-n_ip_{a,b}(\pi_i)\bigr|\le2^{|T|}C.
\end{equation}
So every block has at least $\pmin n-2^{|T|}C\ge p_0n$ vertices for large $n$. The blocks form a link partition system as in Definition~\ref{def:blocks}, except for the condition on link proportions, and the configurations are those that respect it.

\emph{Enlarged turn matrices.} Write $w_i\coloneqq w_{\pi_i}$. By \hyperlink{H3}{(H3)} and Lemma~\ref{lem:identities}(1), $\rho(M_{\pi_i})<1$; so, by Lemma~\ref{lem:H3forms}((1)$\implies$(3)), there are $\phi_i\colon T\to(0,\infty)$ and $\rho_i<1$ with $M_{\pi_i}\phi_i\le\rho_i\phi_i$. Fix $0<w_0\le1$ such that $\rho_i+w_0^2|T|\max\phi_i/\min\phi_i<1$ for all $i$, and let $W'_i=(w'_i(a,b))$ be the matrix $W_{\pi_i}$ with every entry $w_i(a,b)=0$ with $b\ne\inv a$ replaced by $w_0$. Then:
\begin{enumerate}[(i)]
\item $0\le W'_i\le1$ entrywise, $w'_i(a,\inv a)=0$ for all $a$, and $w'_i(a,b)\ge\min\{\wmin,w_0\}$ for all $b\ne\inv a$;
\item $\rho(W'_i\circ W'_i)<1$. Indeed, $W'_i\circ W'_i$ is $M_{\pi_i}$ plus $w_0^2$ times the indicator matrix of the replaced entries, so
\[
(W'_i\circ W'_i)\phi_i\le\rho_i\phi_i+w_0^2|T|(\max\phi_i)\one\le\Bigl(\rho_i+w_0^2|T|\frac{\max\phi_i}{\min\phi_i}\Bigr)\phi_i,
\]
and Lemma~\ref{lem:H3forms}((3)$\implies$(1)) applies.
\end{enumerate}

\emph{The kernel.} Let $\kappa_n$ be the block kernel (Definition~\ref{def:blocks}). Its weights are at most $1/(p_0n)$, so it satisfies \hyperlink{R1}{(R1)} with the constant $p_0/4$. We show \hyperlink{R2}{(R2)} with $W'_i$ in place of $W_{\pi_i}$ and with $\eta_n\coloneqq1+2^{|T|+1}C/(p_0n\min\{\wmin,w_0\})$, which tends to $1$. Let $x\in V^{(i)}$, let $a\in\tau_n(x)$ (otherwise $\kappa_n(x,a,\cdot)=0$), and let $b\ne\inv a$. As in the proof of Proposition~\ref{prop:blocks}, the vertices $y$ with $\kappa_n(x,a,y)>0$ form one block $Q$ of $V_{\inv a}$, contained in $V^{(i)}$, and each of them has weight $1/|Q|$. So $\sum_{y\in V_b}\kappa_n(x,a,y)=|Q\cap V_b|/|Q|$. Since $p_{\inv a,b}(\pi_i)=p_{\inv a}(\pi_i)\,w_i(a,b)$ (Definition~\ref{def:turn}), \eqref{eq:pertcounts} for $Q$ and the bound $w_i(a,b)\le1$ give
\begin{equation}\label{eq:pertQ}
|Q\cap V_b|\le(|Q|+2^{|T|}C)\,w_i(a,b)+2^{|T|}C\le|Q|\,w_i(a,b)+2^{|T|+1}C.
\end{equation}

\textbf{Case: $w_i(a,b)>0$.} By~\eqref{eq:pertQ}, the sum is at most $w_i(a,b)+2^{|T|+1}C/(p_0n)\le\eta_nw_i(a,b)=\eta_nw'_i(a,b)$, since $w_i(a,b)\ge\wmin$.

\textbf{Case: $w_i(a,b)=0$.} By~\eqref{eq:pertQ}, the sum is at most $2^{|T|+1}C/(p_0n)\le\eta_nw_0=\eta_nw'_i(a,b)$.

\emph{Switching.} The proofs of Proposition~\ref{prop:blocks}(a) and of \hyperlink{M1}{(M1)} and \hyperlink{M2}{(M2)} in Proposition~\ref{prop:blocks}(b) use only that the blocks have at least $p_0n$ vertices, that degrees are at most $\dmax$, and that $c<c_*$ with $p_0$ in place of $\pmin$; they do not use the link proportions. So configurations with $\girth(\Gamma_\Phi)\ge L_n$ exist for all large $n$, and $\nu_n^c$ satisfies \hyperlink{M1}{(M1)} and \hyperlink{M2}{(M2)} for $\kappa_n$ with the constant $p_0/4$.

\emph{Conclusion.} The proof of \hyperlink{thmB}{Theorem~B} uses the link assignment and the link distributions only through the following: \hyperlink{R1}{(R1)}, \hyperlink{R2}{(R2)}, \hyperlink{M1}{(M1)} and \hyperlink{M2}{(M2)}; the bound $|\tau_n(x)|\ge3$ for all $x$, which is \hyperlink{H2}{(H2)} there; and, in Section~\ref{sec:local}, the bound $w_i\le1$ (Lemma~\ref{lem:identities}(3)), the least positive entry $\wmin$, the positivity of $w_i(a,b)$ at the turns of paths in $\Gamma_\Phi$ (proof of Theorem~\ref{thm:local}), and the decay~\eqref{eq:decay}, which follows from \hyperlink{H3}{(H3)} by Lemmas~\ref{lem:identities}(1) and~\ref{lem:H3forms}, with the identity of Lemma~\ref{lem:identities}(2), which holds for every nonnegative matrix in place of $W_\pi$ since it only expands a matrix product. By~(i) and~(ii), by the bounds on $\kappa_n$ and $\nu_n^c$ above and by~(P3), all of these hold with $W'_i$ in place of $W_{\pi_i}$, with $\min\{\wmin,w_0\}$ in place of $\wmin$, and with the $\delta$ given by~(ii) and Lemma~\ref{lem:H3forms}. So the proof of \hyperlink{thmB}{Theorem~B} gives the conclusions.
\end{proof}

\subsubsection{Counterexamples in every positive characteristic}\label{ss:dfcrit}

\begin{proposition}[Direct finiteness counterexample criterion]\label{prop:certificate}
Let $p$ be a prime, and let $\Phi$ be a configuration, as in Definition~\ref{def:graph} or~\ref{def:perturb}, such that $\Gamma_\Phi$ has no loops. Let $A'$ and $B'$ be the vertex sets of two different components of $\Gamma_\Phi$, and let $x_A\in A'$ and $x_B\in B'$. If $p$ is odd, assume that $A'$ is split into sets $A'^+\ni x_A$ and $A'^-$ such that every edge of $\Gamma_\Phi$ in $A'$ joins $A'^+$ to $A'^-$, and put $\sigma(x)\coloneqq\pm1$ for $x\in A'^\pm$; if $p=2$, put $\sigma\coloneqq1$. Assume that
\begin{enumerate}[(a)]
\item $|\tau_n(x)\cap\tau_n(x')|\equiv1\pmod p$ for all $x\in A'$ and $x'\in A'\cup B'$ with $(x,x')\ne(x_A,x_A)$;
\item $|\tau_n(x_A)|\equiv0\pmod p$;
\item the label of every path in $\Gamma_\Phi$ from $x_B$ to a different vertex is nontrivial in $G_\Phi$.
\end{enumerate}
For $x\in A'$ and $y\in B'$ let $g_x,h_y\in G_\Phi$ be the labels of paths from $x_A$ to $x$ and from $x_B$ to $y$, as in Example~\ref{ex:openai-group}. Then the elements
\[
\alpha\coloneqq\sum_{x\in A'}\sigma(x)g_x,\qquad\beta\coloneqq\sum_{x\in A'}g_x^{-1},\qquad\gamma\coloneqq\sum_{y\in B'}h_y^{-1}
\]
of $\F_p[G_\Phi]$ satisfy $\alpha\beta=1$, $\alpha\gamma=0$ and $\gamma\ne0$. Hence $\beta\alpha\ne1$, and the group algebra of $G_\Phi$ over every field of characteristic $p$ is not directly finite.
\end{proposition}

\begin{proof}
For $y\in A'$ put $h_y\coloneqq g_y$, so that, for every $y\in A'\cup B'$, $h_y$ is the label of a path to $y$ from $x_A$ or from $x_B$. Let $Y$ be $A'$ or $B'$, and let $\Lambda_Y$ be the multigraph on $A'\times Y$ defined as $\Lambda$ in Example~\ref{ex:openai-group}: it has one edge joining $(x,y)$ and $(x',y')$ for each pair consisting of an edge of $\Gamma_\Phi$ from $x$ to $x'$ and an edge from $y$ to $y'$ with the same label~$a$. For such an edge, $g_{x'}h_{y'}^{-1}=g_xa\,(h_ya)^{-1}=g_xh_y^{-1}$; so $g_xh_y^{-1}$ takes one value $g_{\Lambda'}$ on each component $\Lambda'$ of $\Lambda_Y$. The vertex $(x,y)$ has degree $|\tau_n(x)\cap\tau_n(y)|$, and $\Lambda_Y$ has no loops, since $\Gamma_\Phi$ has none. Put $\sigma(x,y)\coloneqq\sigma(x)$. Counting each edge from its two ends gives, for every component $\Lambda'$,
\begin{equation}\label{eq:handshake}
\sum_{u\in\Lambda'}\sigma(u)\deg(u)=\sum_{\{u,u'\}}\bigl(\sigma(u)+\sigma(u')\bigr)\equiv0\pmod p,
\end{equation}
where the second sum is over the edges $\{u,u'\}$ of $\Lambda'$. Indeed, if $p$ is odd, then $\sigma(u')=-\sigma(u)$ for every edge, since the first coordinates of $u$ and $u'$ are joined by an edge of $\Gamma_\Phi$ in $A'$; if $p=2$, then every term is $2$.

Take $Y=A'$. By~(a) and~(b), every vertex of $\Lambda_{A'}$ has degree congruent to $1$ modulo $p$, except $u_0\coloneqq(x_A,x_A)$, whose degree is congruent to $0$. So~\eqref{eq:handshake} gives $\sum_{u\in\Lambda'}\sigma(u)\equiv0$ if $u_0\notin\Lambda'$, and $\sum_{u\in\Lambda'}\sigma(u)\equiv\sigma(u_0)=1$ if $u_0\in\Lambda'$, in which case $g_{\Lambda'}=g_{x_A}g_{x_A}^{-1}=1$. Hence, in $\F_p[G_\Phi]$,
\[
\alpha\beta=\sum_{(x,x')\in A'\times A'}\sigma(x)\,g_xg_{x'}^{-1}=\sum_{\Lambda'}g_{\Lambda'}\sum_{u\in\Lambda'}\sigma(u)=1.
\]

Take $Y=B'$. By~(a), every vertex of $\Lambda_{B'}$ has degree congruent to $1$ modulo $p$, so~\eqref{eq:handshake} gives $\sum_{u\in\Lambda'}\sigma(u)\equiv0$ for every component $\Lambda'$. Hence
\[
\alpha\gamma=\sum_{(x,y)\in A'\times B'}\sigma(x)\,g_xh_y^{-1}=\sum_{\Lambda'}g_{\Lambda'}\sum_{u\in\Lambda'}\sigma(u)=0.
\]

By~(c), $h_y\ne1$ for $y\in B'-\{x_B\}$, while $h_{x_B}=1$; so the coefficient of $1$ in $\gamma$ is $1$, and $\gamma\ne0$. If $\beta\alpha=1$, then $\gamma=(\beta\alpha)\gamma=\beta(\alpha\gamma)=0$, a contradiction. Finally, $\F_p[G_\Phi]$ is a subring of the group algebra of $G_\Phi$ over every field of characteristic $p$.
\end{proof}

For $p=2$, Proposition~\ref{prop:certificate} is the parity criterion of~\cite[Proposition~2.1]{OAI2}, and for odd $p$ it is the certificate of~\cite[Lemma~3]{BLMM26}. The identities $\alpha\beta=1$ and $\alpha\gamma=0$ do not use~(c); only $\gamma\ne0$ needs root separation, which Proposition~\ref{prop:perturb} provides.

Group algebras of sofic groups over fields are directly finite~\cite[Corollary~4.7]{ES04}, and residually finite groups are sofic~\cite[\S4.G]{Gro99}. The first non-sofic group was constructed in~\cite{OAI3}, and the first torsion-free hyperbolic group that is not residually finite in~\cite{OAI4}. Sandhu and Thom~\cite{ST26} also constructed a torsion-free hyperbolic group that is not sofic. Mghirbi and Douglas~\cite{MD26} proved that the groups of~\cite{OAI1} and~\cite{OAI2} are hyperbolic with probability tending to~$1$, and that, for every prime~$p$, there is a torsion-free hyperbolic group with a finite two-dimensional classifying space whose group algebra over $\F_p$ is not directly finite. The next corollary applies to the constructions of~\cite{OAI2} and~\cite{BLMM26}.

\begin{corollary}[Failure of direct finiteness in characteristic~$p$]\label{cor:allp}
Let $p$ be a prime, let $\pi_1$ and $\pi_2$ satisfy \textup{\hyperlink{H1}{(H1)}--\hyperlink{H3}{(H3)}}, and fix a bounded perturbation of $(\pi_i,\chi_i)_{i\le2}$ with parts $A\coloneqq V^{(1)}$ and $B\coloneqq V^{(2)}$, where $A$ is bipartite, with halves $A^+$ and $A^-$, if $p$ is odd. For each $n$ fix roots $x_A\in A$, in $A^+$ if $p$ is odd, and $x_B\in B$, and assume that~\textup{(a)} and~\textup{(b)} of Proposition~\ref{prop:certificate} hold with $A$ and $B$ in place of $A'$ and $B'$. Let $c$ and $\nu_n^c$ be as in Proposition~\ref{prop:perturb}. Then, with $\nu_n^c$-probability tending to $1$:
\begin{enumerate}[(1)]
\item $G_\Phi$ is torsion-free and non-elementary hyperbolic, and $X_\Phi$ is a finite two-dimensional $K(G_\Phi,1)$;
\item the group algebra of $G_\Phi$ over every field of characteristic $p$ is not directly finite;
\item $G_\Phi$ is neither sofic nor residually finite.
\end{enumerate}
\end{corollary}

\begin{proof}
By Proposition~\ref{prop:perturb}, applied with $x_0=x_B$, with $\nu_n^c$-probability tending to $1$ assertion~(1) holds and the label of every path in $\Gamma_\Phi$ from $x_B$ to a different vertex is nontrivial in $G_\Phi$. Assume this, and let $n$ be so large that $L_n\ge3$; then $\Gamma_\Phi$ has no loops. Let $A'$ and $B'$ be the vertex sets of the components of $\Gamma_\Phi$ containing $x_A$ and $x_B$; they are different, since no edge joins $A$ and $B$. If $p$ is odd, every edge of $\Gamma_\Phi$ in $A$ joins $A^+$ to $A^-$, since $\Phi$ respects the bipartite link partition system; put $A'^\pm\coloneqq A'\cap A^\pm$. So Proposition~\ref{prop:certificate} applies, and gives~(2). By~(2), $G_\Phi$ is not sofic~\cite[Corollary~4.7]{ES04}, and hence not residually finite.
\end{proof}

Some perturbation is needed for~(a) and~(b): if the links of $A$ had the exact counts of Definition~\ref{def:graph}, then the link of $x_A$ would have positive $\pi_1$-probability, so for large $n$ it would also be the link of some $x\in A-\{x_A\}$, and $|\tau_n(x_A)\cap\tau_n(x)|=|\tau_n(x_A)|\equiv0\pmod p$ would contradict~(a).

\begin{example}[Failure of direct finiteness over $\F_2$~\cite{OAI2}]\label{ex:oai2}
Let $q=128$, $v=q^2+q+1$ and $f=(q+1)/v$. In~\cite[\S3.1]{OAI2}, $T$ consists of the $v$ points of the projective plane over $\F_q$ and seven extra letters, identified with the points of the Fano plane and each paired by the involution with a distinct ordinary point. Let $\mathcal D$ be the set of complements of the seven Fano lines: its members have four letters, each extra letter lies in four of them, and each pair of extra letters in two. Let $\pi_{\mathrm{DF}}$ be the link distribution under which a link is a uniformly chosen line together with, independently of the line, the letters of one $D\in\mathcal D$, each $D$ with probability $f/4$, and no extra letter with probability $1-7f/4$. Every letter lies in a proportion $f$ of the links, so \hyperlink{H1}{(H1)} holds, and \hyperlink{H2}{(H2)} holds with $\dmin=q+1$. The turn probability $w(a,b)$ equals $1/(q+1)$ if $\inv a$ and $b$ are both ordinary, $f$ if exactly one of them is extra, and $\frac12$ if both are extra~\cite[(3.5)]{OAI2}. Let $\phi(a)=4$ if $\inv a$ is extra and $\phi(a)=1$ otherwise. Then
\[
(M_{\pi_{\mathrm{DF}}}\phi)(a)\le\frac q{q+1}+7f^2+\frac{21}{(q+1)^2}<1\quad\text{or}\quad(M_{\pi_{\mathrm{DF}}}\phi)(a)\le\frac32+(v+21)f^2<4,
\]
according as $\inv a$ is ordinary or extra~\cite[Lemma~3.2]{OAI2}. So \hyperlink{H3}{(H3)} holds by Lemma~\ref{lem:H3forms}(3), and \hyperlink{thmA}{Theorem~A} applies to $\pi_{\mathrm{DF}}$; numerically $\rho(M_{\pi_{\mathrm{DF}}})\approx0.9933$.

In~\cite[\S3.1]{OAI2}, $m\equiv1\pmod4$, and the graphs $\Gamma_A$ and $\Gamma_B$ have $vm$ and $v(m-1)$ vertices, split into $v$ classes of $m$ and of $m-1$ vertices indexed by the lines. Every vertex carries the line of its class. The root $x_A\in A$ carries in addition all seven extra letters, and each $D\in\mathcal D$ is added at $((q+1)m-1)/4$ vertices of $A$ and at $(q+1)(m-1)/4$ vertices of $B$, with numbers in the line classes differing by at most one; the other vertices carry no extra letter. On $n\coloneqq v(2m-1)$ vertices, with the parts $A$ and $B$, neither of them bipartite, $\pi_1=\pi_2=\pi_{\mathrm{DF}}$ and $\chi_1=\chi_2=\frac12$, these links form a bounded perturbation (Definition~\ref{def:perturb}). Indeed, every letter lies in the links of $(q+1)m$ vertices of $A$ and of $(q+1)(m-1)$ vertices of $B$~\cite[Proposition~3.1]{OAI2}, which gives~(P1). For each link $\tau$, the number of vertices of $A$, or of $B$, assigned $\tau$ differs by at most a constant from its value $\frac12n\,\pi_{\mathrm{DF}}(\tau)$ in the model, since each $D$ is spread over the line classes up to one vertex and the root is the only vertex whose link has probability $0$; this is~(P2). Degrees lie between $129$ and $136$~\cite[(3.4)]{OAI2}. Moreover, $|\tau_n(x)\cap\tau_n(x')|$ is odd for all $x\in A$ and $x'\in A\cup B$ with $(x,x')\ne(x_A,x_A)$, while $|\tau_n(x_A)|=136$~\cite[Proposition~3.1]{OAI2}; these are~(a) and~(b) of Proposition~\ref{prop:certificate} in characteristic~$2$.

The matchings are uniform bijections $A_t\to A_{\inv t}$ and $B_t\to B_{\inv t}$, where $A_t$ and $B_t$ are the sets of vertices with outlabel $t$ in $A$ and in $B$, conditioned on girth at least $L=\lfloor c_0\log(vm)\rfloor$~\cite[\S3.3]{OAI2}; so their law is $\nu_n^c$, and $c_0\log n-2\le L\le c_0\log n$. Here $\pmin=f/2$ and $\dmax=136$, so $c_*=1/\log(4|T|/f)>\frac1{16}$ in Proposition~\ref{prop:perturb}, and every $0<c_0<c_*$ satisfies~\cite[(3.9)]{OAI2}. For such $c_0$, Corollary~\ref{cor:allp} applies in characteristic~$2$, with $x_B\in B$ the root of $\Gamma_B$ in~\cite{OAI2}: with probability tending to $1$, the group $G\coloneqq G_\Phi$ is torsion-free and non-elementary hyperbolic, $X_\Phi$ is a finite two-dimensional $K(G,1)$, $\F_2[G]$ is not directly finite, and $G$ is neither sofic nor residually finite. Except for hyperbolicity, these properties are established in~\cite{OAI2}; hyperbolicity is also proved in~\cite[\S5]{MD26}.
\end{example}

\begin{example}[Failure of direct finiteness in odd characteristic~\cite{BLMM26}]\label{ex:blmm}
Let $p$ be an odd prime and $q=p^e\ge100p^4$. In~\cite[\S3]{BLMM26}, $T$ consists of the $q^2+q+1$ points of the projective plane over $\F_q$ and $p$ extra letters $e_0,\dots,e_{p-1}$; a line $\ell_\infty$, distinct points $o_1,o_2\in\ell_\infty$ and a point $z\notin\ell_\infty$ are fixed. The normal links are the lines $\ell\ne\ell_\infty$, together with all $p$ extra letters if $\ell$ passes through $o_1$ or $o_2$. Each point $P\in\ell_\infty$ has a weight $\omega_P\in\{\frac{p+3}{2p+4},\frac{p+3}{p+2},1\}$, with $\omega_{o_1}=\omega_{o_2}=\frac{p+3}{2p+4}$~\cite[(13)]{BLMM26}, $\sum_{P\in\ell_\infty}\omega_P=q$ and $\sum_{P\in\ell_\infty}\omega_P^2=q-(p+3)/(p+2)^2$~\cite[(14)]{BLMM26}. Let $\pi_{\mathrm{DF}_{\mathrm{odd}}}$ give the normal link of each line $\ell\ne\ell_\infty$ the probability $\omega_P/q^2$, where $P=\ell\cap\ell_\infty$. Then a point $P\in\ell_\infty$ lies in a proportion $\omega_P/q$ of the links, a point not on $\ell_\infty$ in a proportion $1/q$, and an extra letter in a proportion $(p+3)/((p+2)q)$. The involution of~\cite[\S4.5]{BLMM26} pairs letters with equal proportions, so $\pi_{\mathrm{DF}_{\mathrm{odd}}}$ satisfies \hyperlink{H1}{(H1)}, and \hyperlink{H2}{(H2)} holds with $\dmin=q+1$. The turn probabilities are computed in~\cite[\S5.1]{BLMM26}, and~\cite[(19)]{BLMM26} gives a positive $\phi$ with $M_{\pi_{\mathrm{DF}_{\mathrm{odd}}}}\phi\le\rho_0\phi$ for some $\rho_0<1$. So \hyperlink{H3}{(H3)} holds by Lemma~\ref{lem:H3forms}(3), and \hyperlink{thmA}{Theorem~A} applies to $\pi_{\mathrm{DF}_{\mathrm{odd}}}$.

In~\cite[\S\S4.2--4.6]{BLMM26}, for a multiplicity parameter $H$, the graph $\Gamma_B$ and one half $A^-$ of the vertex set $A=A^+\sqcup A^-$ of the bipartite graph $\Gamma_A$ have $2q^2(p+2)H$ vertices each, and $A^+$ has one more, the root $x_A$, whose link $(\ell_\infty-\{o_1,o_2\})\cup\{e_0\}$ has size $q$. The other vertices of $A^+$, of $A^-$ and of $B$ carry the normal links in numbers proportional to their $\pi_{\mathrm{DF}_{\mathrm{odd}}}$-probabilities, corrected in $A^\pm$ by bounded integers at the lines through $z$~\cite[(10)]{BLMM26}, so that paired blocks have equal sizes. On $n\coloneqq6q^2(p+2)H+1$ vertices, with the bipartite part $A$, the part $B$, $\pi_1=\pi_2=\pi_{\mathrm{DF}_{\mathrm{odd}}}$, $\chi_1=\frac23$ and $\chi_2=\frac13$, these links form a bounded perturbation. Indeed, (P1) was just noted, and~(P3) holds since degrees lie between $q$ and $q+p+1$~\cite[\S3]{BLMM26}. For~(P2), each of $A^+-\{x_A\}$, $A^-$ and $B$ has $2q^2(p+2)H=\frac13(n-1)$ vertices and carries the normal links in numbers proportional to their probabilities up to the bounded corrections, while $n_1=n_2=\frac13n$; with the root, which changes one count by $1$, this gives~(P2). Every turn at $x_A$ has turn probability $0$, since no normal link contains two points of $\ell_\infty$, or a point of $\ell_\infty-\{o_1,o_2\}$ together with $e_0$~\cite[\S6.3]{BLMM26}; Definition~\ref{def:perturb} allows this. Moreover, $|\tau_n(x)\cap\tau_n(x')|\equiv1\pmod p$ for all $x\in A$ and $x'\in A\cup B$ with $(x,x')\ne(x_A,x_A)$, while $|\tau_n(x_A)|=q\equiv0$~\cite[\S3]{BLMM26}; these are~(a) and~(b) of Proposition~\ref{prop:certificate}.

The matchings are uniform bijections $A^+_t\to A^-_{\inv t}$, $A^-_t\to A^+_{\inv t}$ and $B_t\to B_{\inv t}$, as for bipartite configurations (Example~\ref{ex:bipartite}), conditioned on girth at least $\lfloor c_0\log H\rfloor$~\cite[\S\S4.6 and~6.4]{BLMM26}; so their law is $\nu_n^c$, and $c_0\log n-C_0\le\lfloor c_0\log H\rfloor\le c_0\log n$ for a constant $C_0$. Here $\pmin=\frac{p+3}{6(p+2)q}$ and $\dmax=q+p+1$ in Proposition~\ref{prop:perturb}. Let $x_B\in B$ be the root of $\Gamma_B$, fixed before the matchings are chosen. If $0<c_0<c_*$, Corollary~\ref{cor:allp} applies: with probability tending to $1$, the group $G_p\coloneqq G_\Phi$ is torsion-free and non-elementary hyperbolic, $X_\Phi$ is a finite two-dimensional $K(G_p,1)$, $\F_p[G_p]$ is not directly finite, and $G_p$ is neither sofic nor residually finite. In~\cite{BLMM26}, direct finiteness fails by the certificate~\cite[Lemma~3]{BLMM26}, with root separation at $x_B$~\cite[Lemma~6]{BLMM26}; torsion-freeness, asphericity and hyperbolicity are not claimed there. In particular, the matching chosen in~\cite[\S7.1]{BLMM26} can be taken so that $G_p$ is also torsion-free and hyperbolic.
\end{example}

\begin{proof}[Proof of \hyperlink{thmC}{Theorem~C}]
Part~(1) is proved in Example~\ref{ex:openai-group} for $p=2$ and in Example~\ref{ex:ivanov} for odd~$p$. Part~(2) follows from Corollary~\ref{cor:allp}, whose hypotheses are checked in Example~\ref{ex:oai2} for $p=2$ and in Example~\ref{ex:blmm} for odd~$p$.
\end{proof}

\section{Open questions}\label{sec:scope}

We list some open questions about the model.

\begin{question}
Does Kaplansky's zero divisor conjecture hold in characteristic zero? In particular, do $\Z[G_\Phi]$ and $\mathbb{C}[G_\Phi]$ have no zero divisors whenever $G_\Phi$ is torsion-free?
\end{question}

The cancellation arguments of Section~\ref{sec:examples} do not extend to characteristic zero, as Ivanov observed~\cite[\S8.2]{Iva26}. Over $\Z$, the computation of Example~\ref{ex:ivanov} gives
\[
\sum_{x\in A',\,y\in B'}|\tau_n(x)\cap\tau_n(y)|\,\sigma(x)g_xh_y^{-1}=0,
\]
so a characteristic-zero version would need links with constant cross-intersections, $|\tau_n(x)\cap\tau_n(y)|=d$ for all $x\in A$ and $y\in B$; this would give $d\,\alpha\beta=0$, and hence zero divisors in $\Z[G_\Phi]$ and in $\mathbb{C}[G_\Phi]$. Such links violate \hyperlink{H3}{(H3)} at least when all links of $B$ are equal: then they all equal $T$ by \hyperlink{H1}{(H1)}, so $w(a,b)=1$ for all $b\ne\inv a$, and $\rho(M_\pi)=2m-1>1$, since $M_\pi$ then has constant row sums $2m-1$. In characteristic $p$, congruences replace equality: two lines of the projective plane over $\F_q$, with $q$ a power of $p$, meet in $1$ or $q+1\equiv1\pmod p$ points.

\begin{question}
Can one compute an explicit finite presentation of one of the groups of Section~\ref{sec:examples}, that is, find an explicit configuration $\Phi$ for which the properties used there can be verified?
\end{question}

This may be beyond current means. The constructions are probabilistic and work only for large $n$, and their constants are large: in Example~\ref{ex:openai-group}, $|T|=16516$, and $L_n\ge3$ already requires $n'\ge\eu^{300}$. Moreover, by the Adian--Rabin theorem~\cite{Adi55,Rab58}, no algorithm decides whether a finitely presented group is infinite, or torsion-free; so these properties of an explicit presentation would have to be certified, for instance through the isoperimetric inequalities of Sections~\ref{sec:local} and~\ref{sec:global}.

\appendix

\section{Parts are almost always connected}\label{app:connected}

This appendix is not needed for the proofs of \hyperlink{thmA}{Theorem~A} and \hyperlink{thmB}{Theorem~B}; only Example~\ref{ex:openai-group} uses it. As in Sections~\ref{sec:estimates}--\ref{sec:proofs}, we assume \hyperlink{H1}{(H1)} and \hyperlink{H2}{(H2)} and fix $0<c<c_*(\boldsymbol\pi)$.

Since configurations respect the parts, the subgraph $\Gamma^{(i)}_\Phi$ spanned by a part $V^{(i)}$ is a union of components of $\Gamma_\Phi$. Lemma~\ref{lem:connected} shows that it is connected w.o.p.\ as $n\to\infty$ if $\pi_i$ is indecomposable in the following sense.

\begin{definition}[Indecomposable link distributions]\label{def:indecomposable}
A link distribution $\pi$ is \emph{decomposable} if there is a partition $T=T_1\sqcup T_2$ into nonempty sets closed under inversion such that every link in $\supp\pi$ lies in $T_1$ or in $T_2$. It is \emph{indecomposable} if it is not decomposable.
\end{definition}

The condition is necessary. If $\pi_i$ is decomposable, with $T_1$ and $T_2$ as in the definition, then for every $\Phi\in\Omega_n$ the vertices of $V^{(i)}$ whose links lie in $T_1$ form a union of components of $\Gamma^{(i)}_\Phi$, since an edge labeled $a\in T_1$ ends at a vertex whose link contains $\inv a\in T_1$; this union is nonempty and is not all of $V^{(i)}$, since $\pi_i$ uses every letter.

\begin{lemma}[Connectivity]\label{lem:connected}
If every $\pi_i$ is indecomposable, then w.o.p.\ as $n\to\infty$, the graph $\Gamma^{(i)}_\Phi$ is connected for every $i\le N$.
\end{lemma}

\begin{proof}
\emph{Closed sets.} Call $U\subseteq V^{(i)}$ \emph{closed} in $\Phi$ if $\phi_s(U\cap V_s)=U\cap V_{s^{-1}}$ for all $s\in S$; the closed sets are the unions of components of $\Gamma^{(i)}_\Phi$. Let $C$ be as in Lemma~\ref{lem:expansion}. By part~(a) of that lemma, w.o.p.\ as $n\to\infty$, every component of $\Gamma_\Phi$ has more than $n/C$ vertices, since its vertex set $U$ satisfies $\bd U=\emptyset$. If moreover $\Gamma^{(i)}_\Phi$ is disconnected, then the vertex set $U$ of a component of $\Gamma^{(i)}_\Phi$ is closed and satisfies $n/C<|U|\le|V^{(i)}|/2$ if we assume that $U$ is a smallest component of $\Gamma^{(i)}_\Phi$. So it suffices to show, for each $i$, that the $\mu_n$-probability that such a closed set exists tends to $0$.

\emph{A balanced letter.} Let $\pi_{\min}>0$ be the least of the numbers $\chi_i\pi_i(\tau)$ with $i\le N$ and $\tau\in\supp\pi_i$, and put $\theta\coloneqq\min\{\pi_{\min}/2,\,3/(C|T|)\}$. Fix $i$. For $a\in T$ put $n_a\coloneqq|V^{(i)}_a|$, so that $n_{\inv a}=n_a$ by balance, and $n_a\ge\pi_{\min}n$, since $\pi_i$ uses every letter. Let $U\subseteq V^{(i)}$ satisfy $n/C<|U|\le|V^{(i)}|/2$ and $|U\cap V_{s^{-1}}|=|U\cap V_s|$ for all $s\in S$; every closed set does, since $\phi_s$ is injective. Put $U'\coloneqq V^{(i)}-U$, so that $|U'|\ge|U|>n/C$. We show that some $s\in S$ satisfies $\theta n\le|U\cap V_s|\le n_s-\theta n$. Suppose not. Then every $a\in T$ lies in $T_1\coloneqq\{a:|U'\cap V_a|<\theta n\}$ or in $T_2\coloneqq\{a:|U\cap V_a|<\theta n\}$, and these sets are closed under inversion. They are disjoint, since a letter in both would have $n_a<2\theta n\le\pi_{\min}n$.

\textbf{Case: $T_1$ and $T_2$ are nonempty.} Since $\pi_i$ is indecomposable, some $\tau\in\supp\pi_i$ contains letters $a\in T_1$ and $b\in T_2$. Each of the $\chi_in\pi_i(\tau)\ge\pi_{\min}n$ vertices of $V^{(i)}$ with link $\tau$ lies in $U'\cap V_a$ or in $U\cap V_b$, so $\pi_{\min}n\le|U'\cap V_a|+|U\cap V_b|<2\theta n\le\pi_{\min}n$, a contradiction.

\textbf{Case: $T_1$ or $T_2$ is empty.} If $T_2=\emptyset$, then $T_1=T$, and so $\sum_{a\in T}|U'\cap V_a|<|T|\theta n\le3n/C$. But every vertex has at least $3$ letters by \hyperlink{H2}{(H2)}, so this sum is at least $3|U'|>3n/C$, a contradiction. If $T_1=\emptyset$, the same argument gives a contradiction by symmetry, since interchanging $U$ and $U'$ interchanges $T_1$ and $T_2$, and $|U|>n/C$.

\emph{The uniform measure.} For $0\le z\le1$ let $H(z)\coloneqq-z\log z-(1-z)\log(1-z)$, with $0\log0=0$; it is concave, symmetric about $\frac12$ and increasing on $[0,\frac12]$. For integers $r\ge1$ and $0\le k\le r$, the term $\binom rkz^k(1-z)^{r-k}=\binom rk\eu^{-rH(z)}$ with $z=k/r$ is the largest of the $r+1$ terms of the binomial expansion of $(z+1-z)^r$. These terms are nonnegative and sum to $1$, so the largest of them is at least $1/(r+1)$ and at most $1$; multiplying by $\eu^{rH(z)}$ gives
\begin{equation}\label{eq:binent}
\frac{\eu^{rH(k/r)}}{r+1}\le\binom rk\le\eu^{rH(k/r)}.
\end{equation}
Under $\tP$ the restrictions of the bijections $\phi_s$ to $V^{(i)}_s$ are independent and uniform, so, by~\eqref{eq:binent}, a set $U$ as above is closed with $\tP$-probability
\[
\prod_{s\in S}\binom{n_s}{|U\cap V_s|}^{-1}\le(n+1)^m\exp\Bigl(-\sum_{s\in S}n_sH(|U\cap V_s|/n_s)\Bigr).
\]
For $\tau\in\supp\pi_i$ let $n_\tau\coloneqq \chi_in\pi_i(\tau)$ be the number of vertices of $V^{(i)}$ with link $\tau$, and $u_\tau$ the number of them in $U$. The numbers $u_\tau$ determine the numbers $|U\cap V_a|=\sum_{\tau\ni a}u_\tau$, and, by~\eqref{eq:binent}, at most
\[
\prod_\tau\binom{n_\tau}{u_\tau}\le\exp\Bigl(\sum_\tau n_\tau H(u_\tau/n_\tau)\Bigr)
\]
sets $U$ have the same numbers $u_\tau$. Since $n_a=\sum_{\tau\ni a}n_\tau$, concavity of $H$ gives $n_aH(|U\cap V_a|/n_a)\ge\sum_{\tau\ni a}n_\tau H(u_\tau/n_\tau)$. Summing over $a\in T$, and using $|U\cap V_{s^{-1}}|=|U\cap V_s|$, $n_{s^{-1}}=n_s$ and $|\tau|\ge3$, we obtain
\[
2\sum_{s\in S}n_sH(|U\cap V_s|/n_s)\ge3\sum_\tau n_\tau H(u_\tau/n_\tau).
\]
Moreover, the term of the sum over $S$ for the balanced letter $s$ satisfies $n_sH(|U\cap V_s|/n_s)\ge\pi_{\min}nH(\theta)$, since $\theta\le\theta n/n_s\le|U\cap V_s|/n_s\le1-\theta n/n_s$ and $\theta n/n_s\le\frac12$. So the sets $U$ with given numbers $u_\tau$ are closed with total $\tP$-probability at most
\begin{align*}
&(n+1)^m\exp\Bigl(\sum_\tau n_\tau H(u_\tau/n_\tau)-\sum_{s\in S}n_sH(|U\cap V_s|/n_s)\Bigr)\\
&\qquad\le(n+1)^m\exp\Bigl(-\frac13\sum_{s\in S}n_sH(|U\cap V_s|/n_s)\Bigr)\le(n+1)^m\eu^{-\pi_{\min}nH(\theta)/3}.
\end{align*}
Summing over the at most $(n+1)^{2^{|T|}}$ choices of these numbers, some such $U$ is closed with $\tP$-probability at most $(n+1)^{2^{|T|}+m}\eu^{-\pi_{\min}nH(\theta)/3}$.

Since $\mu_n$ is $\tP$ conditioned on $\Omega_n^c$, and $\tP(\Omega_n^c)\ge\eu^{-o(n)}$ by Lemma~\ref{lem:girth-exists}, the $\mu_n$-probability that some closed set $U\subseteq V^{(i)}$ satisfies $n/C<|U|\le|V^{(i)}|/2$ is at most $(n+1)^{2^{|T|}+m}\eu^{-\pi_{\min}nH(\theta)/3+o(n)}$, which tends to $0$.
\end{proof}

\section*{Use of AI tools}

Anthropic's Claude models (Opus~5.5 and Fable) and OpenAI's GPT\nobreakdash-6 models were used for mathematical exploration. The Claude models were also used for checking calculations and arguments, for literature searches, for drafting and revising the manuscript, and for writing the TikZ code of the figures. The authors have verified all statements and proofs and are responsible for them, for the citations and for the final presentation. The AI-assisted checks are not a formal verification of the results. The AI-generated manuscripts used as mathematical inputs are cited in the references.

\end{document}